\documentclass[12pt]{amsart}
\usepackage{amsmath,amsfonts,amsthm,amssymb,nicefrac}
\usepackage{graphicx,color,url}
\usepackage{xcolor}
\definecolor{MDEBlue}{HTML}{7CA8FF}
\definecolor{MDECoral}{HTML}{FF796D}
\definecolor{MDEGold}{HTML}{F9D330}
\definecolor{MDEBlueInk}{HTML}{2454A4}
\definecolor{MDECoralInk}{HTML}{B63D36}
\definecolor{MDEGoldInk}{HTML}{896700}
\definecolor{MDENeutralInk}{HTML}{10131A}
\IfFileExists{accents.sty}{\usepackage{accents}}{}

\usepackage{enumerate,needspace}
\usepackage{comment}
\usepackage{wrapfig}
\usepackage{mdframed}
\usepackage{mathtools}
\mathtoolsset{showonlyrefs}
\usepackage{hyperref,tikz,float}
\usetikzlibrary{arrows.meta,calc}
\newtheorem{theorem}{Theorem}
\newtheorem{lemma}[theorem]{Lemma}
\newtheorem{claim}[theorem]{Claim}
\newtheorem{corollary}[theorem]{Corollary}
\newtheorem{proposition}[theorem]{Proposition}
\theoremstyle{definition}

\newtheorem{example}[theorem]{Example}
\newtheorem{definition}[theorem]{Definition}

\numberwithin{equation}{section}
\numberwithin{theorem}{section}
\allowdisplaybreaks
\newcounter{stepctr}
{\end{list}}

\def\XXint#1#2#3{{\setbox0=\hbox{$#1{#2#3}{\int}$}
 \vcenter{\hbox{$#2#3$}}\kern-.5\wd0}}

\DeclareMathOperator{\tr}{tr}

\DeclareMathOperator{\vol}{vol}

\newcommand{\e}{\varepsilon}

\makeatletter
\IfFileExists{MnSymbolE12.tfm}{%
\DeclareFontFamily{OMX}{MnSymbolE}{}
\DeclareSymbolFont{MnLargeSymbols}{OMX}{MnSymbolE}{m}{n}
\SetSymbolFont{MnLargeSymbols}{bold}{OMX}{MnSymbolE}{b}{n}
\DeclareFontShape{OMX}{MnSymbolE}{m}{n}{
 <-6> MnSymbolE5
 <6-7> MnSymbolE6
 <7-8> MnSymbolE7
 <8-9> MnSymbolE8
 <9-10> MnSymbolE9
 <10-12> MnSymbolE10
 <12-> MnSymbolE12
}{}
\DeclareFontShape{OMX}{MnSymbolE}{b}{n}{
 <-6> MnSymbolE-Bold5
 <6-7> MnSymbolE-Bold6
 <7-8> MnSymbolE-Bold7
 <8-9> MnSymbolE-Bold8
 <9-10> MnSymbolE-Bold9
 <10-12> MnSymbolE-Bold10
 <12-> MnSymbolE-Bold12
}{}
\let\llangle\@undefined
\let\rrangle\@undefined
\DeclareMathDelimiter{\llangle}{\mathopen}%
 {MnLargeSymbols}{'164}{MnLargeSymbols}{'164}
\DeclareMathDelimiter{\rrangle}{\mathclose}%
 {MnLargeSymbols}{'171}{MnLargeSymbols}{'171}
}{%
\providecommand{\llangle}{\mathopen{\langle\!\langle}}
\providecommand{\rrangle}{\mathclose{\rangle\!\rangle}}
}
\makeatother
\makeatletter
\renewcommand{\subsection}{\@startsection{subsection}{2}%
 \z@{.65\linespacing\@plus.5\linespacing}{.22\linespacing}%
 {\normalfont\bfseries}}
\makeatother
\hypersetup{
 hidelinks,
 bookmarksdepth=2,
 pdftitle={Existence and generic density of minimal surfaces in high codimension},
 pdfauthor={Huy The Nguyen},
 pdfsubject={Minimal surfaces and min--max theory}
}
\author{Huy The Nguyen}
\address{School of Mathematical Sciences\\Queen Mary University of London\\Mile End Road\\London E1 4NS}
\email{h.nguyen@qmul.ac.uk}
\title[Minimal surfaces in high codimension]{Existence and generic density of minimal surfaces in high codimension}
\begin{document}

\begin{abstract}
We show that every closed Riemannian manifold of dimension $n\ge4$ admits at least two closed branched minimal immersions with distinct images. Furthermore, in every prescribed conformal class, a comeagre set of smooth metrics admits infinitely many geometrically distinct closed minimal surfaces with dense union. These surfaces are embedded in dimensions five and above. In dimension four each is embedded except at finitely many transverse double points.
\end{abstract}
\maketitle
\tableofcontents

\section{Introduction}

We investigate the number of distinct images of closed two-dimensional minimal immersions in a closed Riemannian manifold $(M,g)$. For a map $u:S\to M$ from a closed surface with metric $\gamma$, the Dirichlet energy is
	\begin{equation*}
	E_g(\gamma,u)=\tfrac12\int_S|du|^2_{\gamma,g}\mathrm d\operatorname{vol}_\gamma.
	\end{equation*}
A conformal parametrisation of a minimal surface is a critical point of $E_g$ when both the map and the conformal structure of the domain vary. At a critical point the map is harmonic and weakly conformal. Unless the map is constant, it is a minimal immersion away from isolated branch points. Cheng and Zhou proved the existence of a closed branched minimal immersion for every metric in dimensions four and five \cite[Theorems~1.3 and~1.4 and Remark~1.5]{CZ}. Our first result concerns distinct images rather than distinct parametrisations.

\begin{theorem}[Two distinct minimal surfaces]\label{th:existence}
Let $(M,g)$ be a closed Riemannian manifold of dimension $n\ge4$. Then $(M,g)$ admits at least two closed branched minimal immersions with distinct images.
\end{theorem}

For three-dimensional manifolds, Yau's conjecture \cite{Yau} asks for infinitely many closed immersed minimal surfaces. The hypersurface problem was resolved by Song \cite{Song} in ambient dimensions $3\leq n\leq7$, building on the work of Marques and Neves \cite{MN}. Irie, Marques and Neves \cite{IMN} proved that the union of closed embedded minimal hypersurfaces in these dimensions is dense for generic metrics. Using a doubling construction, Chu and Stern \cite[Corollary~1.2]{ChuStern} obtain infinitely many embedded minimal surfaces of bounded area and unbounded genus for generic metrics on closed three-manifolds. We also refer to Zhou's work on multiplicity one \cite{ZhouMultiplicity} and Li's generic existence theorem in higher ambient dimensions \cite{LiGeneric}. When $n\geq4$, a two-dimensional minimal surface has codimension greater than one. We prove a density theorem in this setting in every prescribed conformal class.

\Needspace{9\baselineskip}
\begin{theorem}[Infinitely many minimal surfaces] \label{th:density}
Let $M$ be a closed smooth manifold of dimension $n\ge4$ and let $g$ be a smooth metric on $M$.

Then for a comeagre set of $\rho\in C^\infty(M)$, the metric $e^{2\rho}g$ admits infinitely many geometrically distinct closed minimal surfaces whose union is dense in $M$. These surfaces are embedded when $n\ge5$. When $n=4$, each is embedded except at finitely many transverse double points.
\end{theorem}

Comeagreness is taken in the $C^\infty$ topology on the space of conformal factors, or equivalently in the relative $C^\infty$ topology on the prescribed class. Theorem \ref{th:density} does not give infinitely many distinct images for an arbitrary fixed metric. Theorem \ref{th:existence} gives two.

There are two difficulties in extending the hypersurface argument to high codimension. Almgren's min--max theory produces stationary integral varifolds in any codimension \cite{Alm,AlmVar}. In the hypersurface setting, the replacement argument of Pitts and the estimates of Schoen and Simon give the required regularity \cite{Pitts,SS}; corresponding regularity for high-codimension min--max varifolds is open. Even two-dimensional area-minimising integral currents can have genuine branch points \cite{Chang,DLSS}. We use parametrised surfaces so that conformal harmonic map theory, rather than a regularity theorem for high-codimension min--max varifolds, can be applied.

The parametrised approach goes back to Douglas and Rad\'o \cite{Douglas,Rado}. Sacks and Uhlenbeck \cite[Theorem~5.8]{SU} obtain branched minimal two-spheres from the higher homotopy groups of the target. For an incompressible surface, Schoen and Yau \cite{SY} and Sacks and Uhlenbeck \cite{SU2} minimise energy over maps and conformal structures to obtain a minimal representative. Rivi\`ere \cite{RiviereViscosity} introduced a viscosity method for min--max families of immersions of a fixed closed surface, further developed by Pigati and Rivi\`ere \cite{PR}. Rivi\`ere \cite{RiviereHierarchy} proposed a min--max hierarchy in arbitrary codimension and identified sublinear growth of its widths as a route to proving the existence of infinitely many closed minimal surfaces. To obtain distinct images by a width argument we need families that detect arbitrarily high cup powers and can change topology. The width must count parametrised area, even where coinciding sheets cancel as mod-two cycles.

There is a second problem. A single image of area $A$ can contribute $A,2A,3A,\ldots$ to the width spectrum through covers. If there are $P$ distinct widths and all are of this form, the last must be at least $PA$. A bound of order $P^{(n-2)/n}$ contradicts this for large $P$. But this reasoning requires a full area identity, not merely the existence of a minimal surface of area at most the width. Moreover, when widths coincide, we need to locate one of their realising surfaces away from the images already obtained.

\begin{theorem}[Sharp width bounds and realisation]\label{th:real}
Let $M$ be a closed, connected, oriented smooth manifold of dimension $n\ge4$.

Then for each $P\ge1$ there are metric-independent competitor classes, constructed in Sections \ref{sec:fold} and \ref{sec:width}, whose widths $b_{k,P}(g)$ (Definition \ref{def:width}) have the following properties for every smooth metric $g$ on $M$.
\begin{itemize}
\item There are constants $c_g,C_g>0$, independent of $k,P$, such that the widths are nondecreasing in $k$ and
	\begin{equation}\label{eqn_block}
	c_g k^{(n-2)/n}\leq b_{k,P}(g)\leq b_{P,P}(g)\leq C_g P^{(n-2)/n} \qquad(1\leq k\leq P).
	\end{equation}
In particular $b_{P,P}(g)$ has order $P^{(n-2)/n}$.
\item For each $k,P$ there are finitely many closed branched minimal immersions $w_l:\Sigma_l\to M$ from connected Riemann surfaces such that
	\begin{equation}\label{eqn_identity}
	b_{k,P}(g)=\sum_l\operatorname{Area}_g(w_l), \qquad \sum_l\operatorname{genus}(\Sigma_l)\leq G_P.
	\end{equation}
The genus bound $G_P$ is independent of $g$ and $k$.
\end{itemize}
\end{theorem}

The main construction of this paper is a metric-independent family of parametrised surfaces of varying topological type which retains the cohomological information of Guth's sweepouts \cite{Guth} and the area scale $P^{(n-2)/n}$. We minimise parametrised area in restricted and deformed families, and realise the resulting widths by conformal harmonic maps with bounded total genus. The energy identity is established directly on the punctured min--max domains, including the energy escaping through marked cusps. It gives more than the numerical area sum: for each continuous weight $\chi$ the localised area converges to the corresponding sum on the realising maps. This is the ingredient needed to use coincident widths to force a surface through a prescribed ball.

For the density theorem we also need generic regularity within a conformal class. Rather than varying all components of the ambient metric, we vary $g$ by $e^{2t\phi}g$. On an isolated embedded patch, the value and normal derivative of $\phi$ can be prescribed independently. In particular we may keep the metric on the surface fixed to first order while changing the normal derivative. This gives the transversality for the conformal-factor problem, including the normal jet conditions at branch points. The resulting density statement is relative to each conformal class, and the dimension restriction for embeddedness comes from the dimension of the double-point locus.

\noindent\textbf{Acknowledgements.} The author was financially supported by the EPSRC through the grant \emph{Geometric Flows and the Dynamics of Phase Transitions} (EP/Y017862/1).

\noindent\textbf{AI Usage Statement.} LLMs were used to assist with mathematical exploration, the preparation and revision of the manuscript, the checking of intermediate arguments, and the identification of possible errors and typographical mistakes.

\section{Proof overview}

The argument has two parts. We construct widths with sublinear growth and recover them as exact sums of areas of surfaces. We then use a localised version of the area identity, together with conformal perturbations, to turn information about widths into information about distinct images. We describe the argument on a connected oriented target; in the nonorientable case the widths are taken on the orientation double cover and the maps projected to $M$.

\subsection{The upper area bound}

Put $r=n-2$. In the construction of Guth \cite[Introduction and \S~6]{Guth}, high cup powers are detected by the zero sets of polynomials. Here we retain the parametrisation of the two-dimensional fibres. Fold a triangulation of $M$ onto one simplex and use $r$ equations linear in the projective parameter $[a]\in X_P=\mathbb{RP}^{rP}$.

In a simplex of diameter $ l$, where the linear part has rank $r$ with controlled inverse on its image, these equations give a graph over a two-plane. The resulting bound is of order $ l^2$ for the area of that piece. At the initial mesh size $ l$ of order $P^{-1/n}$ there are $O(P)$ simplices, so the scale of the estimate is
	\begin{equation*}
	 P l^2=P^{(n-2)/n}.
	\end{equation*}
This estimate counts the area of every sheet; cancellation of coincident sheets would give a bound for the mass of the cycle but not for the parametrised area.

The obstruction is rank loss of the linear part of the $r$ equations. In the space of $r$ by $n$ matrices, rank at most $r-1$ has codimension $n-r+1=3$. The choice of coefficients controls the number of exceptional simplices for each parameter. We refine only where the graph estimate fails. At each scale there are $O(P)$ simplices to account for and halving the mesh divides the area bound by four. Thus the sum of graph estimates is bounded by a constant times
	\begin{equation*}
	 P^{(n-2)/n}\sum_{j\geq0}4^{-j}.
	\end{equation*}
At the final scale the degree bound and Crofton's formula control the remaining pieces. The same polynomial bound gives a local estimate for area in small balls. This is needed at singular parameters: a fibre may change topology, but no positive amount of area can remain at a mark that is filled as a puncture. Lemmas \ref{lem_seven-area} and \ref{lem_marks} give the area bound, the uniform topology bound and the regular fibre charts.

\subsection{Detection of cup powers}

The parameter space has the cohomology generator $t\in H^1(X_P;\mathbb Z_2)$, but we need a class of degree $r=n-2$ detected by the surface family, not merely a large parameter space. Consider a box $D^2\times D^r$ swept out by the disks $D^2\times\{y\}$. Collapsing outside a ball in the box gives a family of two-cycles in $S^n$, with the zero cycle on the parameter boundary. The filling associated to a parameter cell is its product with $D^2$. The sum of the top-dimensional fillings sweeps out $S^n$ once. Lemma \ref{lem_cup-detection} realises this model on a linear projective subspace and proves
	\begin{equation*}
	 h=T^*\lambda_M=t^r,\qquad h^P=t^{rP}\ne0.
	\end{equation*}
Here $T$ is the mod-two cycle map of the filled fibres and $\lambda_M$ the sweepout class.

We use the cycle map to detect cohomology but the parametrised map to measure area. For $1\leq k\leq P$ the width is given by
	\begin{equation*}
	 b_{k,P}(g)=\inf_{\substack{F\in\mathcal F_P,\ Y\subset X_P\\h^k|_Y\ne0}} \max_{y\in Y} A_g(F_y).
	\end{equation*}
The deformations $\mathcal F_P$ are supported in compact subsets of the regular fibre family. Restrictions to subdivided parameter subcomplexes $Y$ allow us to retain a cup power while discarding slices with undesirable geometric properties. The seed family gives the upper bound. For the lower bound a degree-one collapse $c:M\to S^n$ carries $h$ to the sphere's sweepout class. For each competitor the spherical width and the area formula give
	\begin{equation*}
	 c_n k^{r/n}\leq\sup_{y\in Y}\mathbf M(c_\#T^F_y) \leq\operatorname{Lip}_g(c)^2\max_{y\in Y}A_g(F_y).
	\end{equation*}
This gives the two-sided bounds of Proposition \ref{prop:width-bounds}. The competitor classes are independent of $g$, so comparison of area densities gives continuity of each width in the metric.

\subsection{The selection of a min--max sequence}

Harmonic replacement decreases energy, whereas the width is defined by area. Consider first the map $(x,y)\mapsto(2x,y)$ with the Euclidean target. Its area density is $2$ and its Euclidean energy density is $5/2$. In the domain metric $2\,dx^2+\tfrac12\,dy^2$ both densities are $2$. More generally, if the singular values of $du$ in a domain metric are $\sigma_1,\sigma_2$, then
	\begin{equation*}
	 \tfrac12(\sigma_1^2+\sigma_2^2)-\sigma_1\sigma_2 =\tfrac12(\sigma_1-\sigma_2)^2.
	\end{equation*}
We choose the conformal structures to make this excess small; at rank one we stretch in the direction of the surviving derivative. Lemma \ref{lem_prep} makes the conformal preparation continuous on the regular family, including the regions near topology changes.

We use the harmonic replacement of Colding and Minicozzi \cite[\S~3 and Appendix~B]{CM} and its extension to varying conformal structures by Zhou \cite[\S\S~3--5]{ZhouGenus}. Section~\ref{sec:replace} constructs the multiparameter deformation directly on the varying fibres. The topology of the entire fibre may change, but each replacement disk is contained in a compact regular subsurface that can be transported to neighbouring fibres (Lemma \ref{lem_transport}). If the disk has small energy, convexity gives
	\begin{equation*}
	 \int |du-dH_Bu|^2\leq4D_B(u),\qquad D_B(u)=E(u)-E(H_Bu).
	\end{equation*}
There is a difficulty when replacements chosen at different parameters overlap: the trace for a later disk may already have changed. Let $\Delta$ be the total energy drop after successive replacements. At most $L=\dim X_P+1$ parameter neighbourhoods overlap; we test the original map on disks shrunk by $s=2^{-L}$ to allow one halving at each earlier replacement. Lemma \ref{lem_comparison} gives, for each collection used with full radius,
	\begin{equation*}
	 D_{s\mathcal B}(u)\leq\Delta+C_{g,L}\sqrt{\Delta}.
	\end{equation*}
This is a bound on the test of the original map, not on a map after its traces have changed. If that test drop is bounded below by $\eta/2$, the total drop cannot tend to zero. Choosing the initial energy--area excess smaller than this uniform gain would give an admissible deformation with maximal area below the width if all near-width slices had definite drop. Thus Lemma \ref{lem_select} selects slices $u_j$ from the original families with the three properties in \eqref{eqn_good}:
	\begin{equation*}
	\begin{aligned}
		A_g(u_j)&\longrightarrow b_{k,P}(g),\\
		E(u_j)-A_g(u_j)&\longrightarrow0,\qquad d(u_j)\longrightarrow0,
	\end{aligned}
	\end{equation*}
where $d(u_j)$ is the supremum of the small-disk replacement drops at the chosen shrink factor.

\Needspace{8\baselineskip}
\subsection{Width realisation}

The selected slices need not converge strongly on their whole domains even if the domains are fixed. In stereographic coordinates on the round sphere, the maps $z\mapsto jz$ have area $4\pi$, yet converge to a constant away from zero. Rescaling recovers the missing sphere. In the cusp coordinate $s=-\log|z|$ the energy concentrates around $s=\log j$; translation, rather than convergence on compact subsets, detects it.

We apply the disk test directly to the original punctured surfaces, after omitting components whose energies vanish. On every retained component choose the disk energy threshold below both the small-energy threshold and one eighth of its positive limiting $\mathcal E=2E$. Then the absolute and component-relative disk bounds in Section \ref{sec:replace} hold, and the replacement drop tends uniformly to zero. The same estimate can be used after rescaling a point concentration or translating a conformal cylinder (Appendix \ref{app:energy}). The normalisation of the limiting domains accounts for the nondegenerating parts; nonconstant spheres account for concentrations at points and on collars and cusps.

It remains to exclude energy spread diffusely down a long cylinder. If there is a residual cylinder with limiting energy $c>0$, we cut to a smaller cylinder of fixed positive energy below the small-energy threshold. The absolute replacement error is now small relative to this energy. Write its coordinates as $(s,\theta)$. Almost conformality gives
	\begin{equation*}
	 \tfrac12\int (|\partial_s u_j|-|\partial_\theta u_j|)^2 \leq E(u_j)-A_g(u_j)\longrightarrow0.
	\end{equation*}
The axial and angular energies must therefore both tend to $c$. On the other hand the cylinder estimate in Lemma \ref{lem_appendix-neck} gives
	\begin{equation*}
	 \int|\partial_\theta u_j|^2\leq14\delta c+o(1).
	\end{equation*}
We choose the small replacement tolerance so that $14\delta<1$. These estimates contradict one another. Hence energy on diffuse necks tends to zero.

At a marked cusp convergence on compact annuli alone supplies only an inner cut. For each map, choose an outer cut after which the remaining energy tends to zero, and retain the cylinder between the cuts. Claim \ref{clm:app-collar} extracts translated bubbles on that cylinder. The cuts account for all energy without capping the original slices or adding handles. The total genus of the filled normalisation is less than or equal to that of the original domains, and the bubbles are spheres.

This allows us to obtain the full area identity \eqref{eqn_identity}. Strong local $W^{1,2}$ convergence on disjoint representatives of all component and bubble charts, together with the energy identity on the complement, also gives
	\begin{equation*}
	 \lim_{j\to\infty}\int\chi(u_j)\,\mathrm d A_g(u_j) =\sum_l\int\chi(w_l)\,\mathrm d A_g(w_l)
	\end{equation*}
for every continuous $\chi$. This is \eqref{eqn_weighted-realisation}. The numerical identity gives the total area with multiplicity; the weighted identity tells us where that area lies. We need the latter to obtain new images from the same width.

\subsection{Coincident widths and two distinct images}

Suppose there is only one minimal image $S$ of area $A$. Every realising component covers a prime parametrisation of $S$, possibly with nonorientable prime domain. Lemma \ref{lem_prime-image-area} gives $\operatorname{Area}_g(w)=dA$ for some positive integer $d$. Thus every width is a positive integral multiple of $A$. If all $P$ widths were distinct, $b_{P,P}(g)\geq PA$, contradicting the sublinear bound for large $P$. Hence some consecutive widths coincide.

We must find a realising surface of this repeated width that does not cover $S$. Take a nonempty open set $U$ disjoint from $S$ (or its preimage on the orientation cover) and a ball $B\Subset U$. Take a cutoff $\chi$ supported in $U$ and equal to one on $B$, and set $I(y)=\int\chi(F_y)\,\mathrm d A_g(F_y)$. A degree-one collapse $c$ constant off $B$ satisfies
	\begin{equation*}
	 \mathbf M(c_\#T^F_y)\leq L_c^2 I(y)\quad\text{and}\quad L_c=\operatorname{Lip}_g(c).
	\end{equation*}
Consequently $h$ vanishes on the low-area subcomplex $Y_0$ where the collapsed masses lie below the first spherical width $w_1(S^n)$. Choose the high-area subcomplex $Y_1$ so that it covers $Y$ together with $Y_0$ and
	\begin{equation*}
	 I(y)>w_1(S^n)/(4L_c^2)\qquad(y\in Y_1).
	\end{equation*}
 If $h^{k-1}|_{Y_1}=0$, the relative cup product lifts $h^k=h\smile h^{k-1}$ to
	\begin{equation*}
	 H^{rk}(Y,Y_0\cup Y_1;\mathbb Z_2)=0,
	\end{equation*}
a contradiction. Thus $h^{k-1}|_{Y_1}\ne0$ (Lemma \ref{lem_local-cup}). Only the preceding cup power is needed; we do not assert that the higher power vanishes there.

If $b_{k-1,P}(g)=b_{k,P}(g)=b$, restricting competitors approaching $b_{k,P}$ to $Y_1$ gives competitors approaching $b_{k-1,P}$. Now every selected slice has a definite amount of $\chi$-weighted area. The weighted identity passes this to the realisation of $b$, so at least one component meets $U$ (Proposition \ref{prop:coincide}, following Marques and Neves \cite[\S\S~6--7]{MN}). Its image differs from $S$. This proves Theorem \ref{th:existence}; orientation covers are used as described at the start of this section.

\subsection{The area spectrum and generic density}

With finitely many areas in irrational ratios, sums of integral multiples need not have a uniform gap. This counting argument therefore does not establish the existence of infinitely many distinct minimal surfaces for every fixed metric. Instead we use a conformal enlargement of the metric in a ball to give the localised slices a definite area gain.

Let $g_1=e^\phi g_0$, $\phi\geq0$ supported in an open ball $U$ and positive on a smaller ball. On the high-area subfamily the two-dimensional area scaling gives
	\begin{equation*}
	 A_{g_1}(F_y)-A_{g_0}(F_y) =\int(1-e^{-\phi(F_y)})\,\mathrm d A_{g_1}(F_y)\geq\beta>0.
	\end{equation*}
Here the lower bound from Lemma \ref{lem_local-cup} and a positive lower bound for $\phi$ on the support of the local cutoff give $\beta$ independent of $P$. Hence Proposition \ref{prop:bump} gives
	\begin{equation*}
	 b_{k,P}(g_1)\geq b_{k-1,P}(g_0)+\beta.
	\end{equation*}
The sublinear growth gives
	\begin{equation*}
	 \min_{2\leq k\leq P}\bigl(b_{k,P}(g_0)-b_{k-1,P}(g_0)\bigr) \leq \frac{b_{P,P}(g_0)}{P-1}=O(P^{-2/n}).
	\end{equation*}
For large $P$ some gap is smaller than the gain, so the corresponding width strictly increases.

For the metric path argument of Irie, Marques and Neves \cite{IMN}, we need regularity of the realising prime maps for generic conformal factors. We use two facts. First, on an isolated regular sheet of $f$ any prescribed normal field can be obtained from the normal derivative of a function $\phi$ with $\phi\circ f=0$. For an immersion the conformal variation of its mean curvature (trace convention) is
	\begin{equation*}
	 H_{e^{2t\phi}g}(f)=e^{-2t\phi\circ f} \bigl(H_g(f)-2t((\nabla_g\phi)\circ f)^\perp\bigr).
	\end{equation*}
Thus these scalar variations span the normal cokernel of the Jacobi operator. For branch exclusion the mixed energy derivative against a potential cokernel field $Y$ gives
	\begin{equation*}
	 \int_S|df|^2\,d\phi(Y)\,\mathrm d A_\gamma=0.
	\end{equation*}
Arbitrary normal derivatives on isolated patches force $Y$ to be tangent on the regular set.

Second, for total branch order $b>0$, the tangential Jacobi fields modulo the conformal automorphisms have dimension at most $2b$. Imposing the vanishing normal jets at moving marks gives $2(n-2)b$ real equations. The principal-symbol argument eliminates their adjoint multipliers. Thus the Fredholm projection to conformal factors has index at most
	\begin{equation*}
	 \dim G+2b-2(n-2)b=\dim G-2(n-3)b<\dim G ,
	\end{equation*}
where $G$ is the conformal automorphism group of the domain in the slice. Every genuine branched solution carries its automorphism directions in the kernel of this projection, and so is critical. Proposition \ref{prop:exclude-branch} makes the critical values meagre in the smooth factor space; the nonorientable case uses descending equations on the domain orientation cover. With branch points excluded, Lemma \ref{lem_smooth-metrics} gives prime nondegeneracy and self-transversality within the conformal class. Related transversality results are due to Moore \cite{Moore,MooreSelf} and White \cite{WhiteSpace,WhiteBumpy}, \cite[Theorem~17]{White}.

Choose a path of conformal factors with regular metrics at every rational time and a strict endpoint increase of one fixed width. Suppose no regular prime image meets $U$ along the path. At each rational time the full area realisation then consists of maps which remain minimal in the initial metric, since the metrics agree near their images. At a regular initial metric the prime maps are isolated modulo reparametrisation for each domain type. There are countably many prime areas, and hence countably many finite sums of integral multiples of them. Denote the set of area sums by $\mathcal A(g_0)$. At rational times the full width lies in $\mathcal A(g_0)$. The realising domains have bounded total area and genus with $k,P$ fixed. Claim \ref{clm:bounded-area-limits} uses the energy identity on exact conformal harmonic maps in $g_0$ to keep limits of those sums in the same spectrum. By continuity the entire width image lies in $\mathcal A(g_0)$:
	\begin{equation*}
	 \{b_{k,P}(g_t):0\leq t\leq1\}\subset\mathcal A(g_0).
	\end{equation*}
For a nonorientable target the widths in this display are computed on the orientation cover. A continuous image of an interval that is countable is a point. This contradicts the strict width increase.

Nondegeneracy gives openness of the existence of a prime immersion meeting $U$, and this argument gives density in the prescribed conformal class. A countable basis of balls gives dense union. In dimension $n\geq5$ the ordered double-point locus of a self-transverse immersion has expected dimension $4-n<0$ and is empty. In dimension four it is discrete and compact off the diagonal, hence finite; triple points have expected dimension $6-2n<0$. These are the embeddedness and intersection conclusions of Theorem \ref{th:density}.

\section{Sweepouts on nested triangulations}\label{sec:fold}

We adapt Guth's polynomial sweepouts \cite[Introduction and \S~6]{Guth} to construct the families used to define the area widths in Section \ref{sec:width}.

In dimension four, Guth's complex hypersurface family \cite[\S~6, Example~4]{Guth} gives us the model. The projective space of complex plane curves of degree $d$ has complex dimension $\binom{d+2}{2}-1$, hence $d=O(\sqrt P)$ suffices for a projective $P$-plane of curves. On a fixed ball in $\mathbb C^2$, the area of each curve is the sum of its two coordinate projection areas counted with multiplicity, which is $O(d)=O(\sqrt P)$ since almost every fibre of either projection meets the curve at most $d$ times.

\Needspace{19\baselineskip}
\begin{theorem}[Parametrised sweepouts detecting cup powers]\label{th:parametric-sweepouts}
Let $M^n$ be a closed, connected, oriented smooth manifold with $n\ge4$, put $r=n-2$, and let $P\ge1$ be an integer.

Then there is a metric-independent family of parametrised surfaces $F^0_{[a]}$ in $M$, indexed by $X_P=\mathbb{RP}^{rP}$, with the following properties.
\begin{itemize}
\item The regular part of the family projects by a smooth submersion onto its image, with a conformal structure along the fibres. The maps vary continuously in $C^0\cap W^{1,2}$ on compact regular fibre charts.
\item Each fibre has finitely many marks and its ends fill as conformal punctures. The numbers of components, handles and ends are bounded in terms of $P$ and the chosen triangulation.
\item The mod-two cycles $T_{[a]}$ induced by the filled fibres form a flat-continuous map $T:X_P\to\mathcal{Z}_2(M;\mathbb{Z}_2)$.
\item \textnormal{Cup-power detection.} For the mod-two sweepout class $\lambda_M$,
	\begin{equation*}
	(T^*\lambda_M)^P\ne 0 \quad\text{ in } H^{rP}(X_P;\mathbb{Z}_2).
	\end{equation*}
\item \textnormal{Area bound.} For every smooth metric $g$ on $M$,
	\begin{equation*}
	\sup_{[a]\in X_P} A_g(F^0_{[a]})\leq C_g P^{(n-2)/n}.
	\end{equation*}
The area counts every sheet with multiplicity, and $C_g$ is independent of $P$.
\end{itemize}
\end{theorem}

\Needspace{6\baselineskip}
\begin{proof}[Proof of Theorem \ref{th:parametric-sweepouts}]
The fold lets us work on one simplex. All three steps use the same family of zero sets and the same final perturbation $Q_a$.

\begin{enumerate}
\item \emph{The upper area bound (\S \ref{subsec:sweepout-area}).}
Lemma \ref{lem_seven-area} constructs the equations on the nested triangulations. It gives a global area bound and a local bound in balls, both valid on an open ball of perturbations. The global estimate gives the required area bound after pulling the sheets back to $M$. The local estimate controls energy and area near the marks in the next step.

\item \emph{The regular fibres and their punctures (\S \ref{subsec:regular-fibres}).}
Within the perturbation ball we impose the conditions of Lemma \ref{lem_marks}. They give conformal charts on the regular fibres, a uniform topology bound and conformal fillings of the ends. The convergence on the regular charts and the local area estimate at the marks together give the flat-continuous cycle map $T$. The resulting cycle map lets us form $T^*\lambda_M$.

\item \emph{Detection of cup powers (\S \ref{subsec:sweepout-cup-powers}).}
Lemma \ref{lem_cup-detection} makes the final choice of $Q_a$ within the area and regularity conditions above. A linear subfamily sweeps out one box and computes $T^*\lambda_M=t^r$, where $t$ generates $H^1(X_P;\mathbb Z_2)$. Hence $(T^*\lambda_M)^P=t^{rP}\ne0$.
\end{enumerate}

The coefficient choices are independent of $g$. Thus the same family has the area bound \eqref{eqn_seed-area}, the stated conformal domains and cycle map, and the detected power \eqref{eqn_seven-cup}. Its maximal area bounds $b_{P,P}(g)$ in Section \ref{sec:width}.
\end{proof}

\emph{Folding the triangulation.}
Fix $P\geq1$, set $m=rP$ and write $X=X_P$. The equations on the folded simplex will be linear in $a\in\mathbb R^{m+1}$, so their zero sets are indexed by $[a]\in X$. We fold the original triangulation once and then work on refinements of its common image.
\begin{enumerate}
\item \emph{Colour the vertices.} We barycentrically subdivide a finite smooth triangulation of $M$ and colour each vertex by the dimension of the face it represents. Every $n$-simplex has one vertex of each colour.
\item \emph{Map each simplex to the same tile.} We send the vertices in colour order to the vertices of $K=\{1\geq x_1\ge\cdots\geq x_n\ge0\}\subset\mathbb{R}^n$ and extend affinely on each simplex. The maps agree along faces and give a fold $f:M\to K$. The inverse map of each tile is smooth up to its boundary and bi-Lipschitz in a fixed background metric. Adjacent tiles have opposite orientation signs.
\end{enumerate}

\Needspace{12\baselineskip}
\subsection{The upper area bound}\label{subsec:sweepout-area}

The final polynomial degree grows with $P$. A degree bound on all of $K$ would therefore be too costly for the global estimate. We use graph bounds on the coarser simplices wherever the affine approximation has controlled rank and use the polynomial degree on the pieces left over. Both estimates must leave room for the final perturbation used in Sections \ref{subsec:regular-fibres} and \ref{subsec:sweepout-cup-powers}.

\begin{lemma}\label{lem_seven-area}
Let $P\ge1$ and let $K$, $m$ and $X$ be as above.

Then there are continuous piecewise polynomial equations $F_a:K\to\mathbb{R}^r$ depending linearly on $a\in\mathbb{R}^{m+1}$. Their regular zero sets $S_a$ in the interiors of the finest $n$-simplices satisfy
	\begin{equation}\label{eqn_seven-area}
	\begin{aligned}
		\sup_{[a]\in X}\mathcal H^2(S_a)&\leq C_n P^{(n-2)/n},\\
		\sup_{[a]\in X}\mathcal H^2(S_a\cap B_\rho(z))&\leq C_{n,P}\rho^2 \qquad(z\in\mathbb{R}^n,\ \rho>0).
	\end{aligned}
	\end{equation}
Both bounds hold on an open ball of final polynomial perturbations. The global constant $C_n$ is independent of $P$.
\end{lemma}

\begin{proof}
Claim \ref{clm:area-graph} estimates the area on one simplex with controlled linear part. Claim \ref{clm:area-rank} bounds how many simplices at each scale can fail that condition, so we know how many pieces to count at the next scale. Claim \ref{clm:area-degree} treats the remaining finest simplices and supplies the local bound in balls.

We set $N=\lceil P^{1/n}\rceil$, $h_j=(2^jN)^{-1}$ and $D=2m+1$. We take $J$ to be the least nonnegative integer such that $4^{-J}D^r\le1$. At level $j$ we cut $K$ by the hyperplanes $x_i=kh_j$ and $x_i-x_l=kh_j$ for $k\in\mathbb{Z}$ and $i<l$. On each grid cube these cuts order the fractional parts of the rescaled coordinates. The triangulations are nested and respect $\partial K$. Each simplex has diameter at most $\sqrt n h_j$ and, by equality of the simplex volumes at each level, has $2^n$ children.

\begin{claim}[Area on a simplex with controlled linear part]\label{clm:area-graph}
Let $\sigma$ be a level-$j$ simplex and fix $|a|=1$. Suppose that $F_a$ differs on $\sigma$ from an affine map with linear part $L$ by a map of Lipschitz constant at most $\delta_j/2$, where the least singular value of $L$ is at least $\delta_j>0$. Then the zero set in $\sigma$ is a Lipschitz graph over a subset of $\ker L$ and has area at most $C_n h_j^2$.
\end{claim}

\begin{proof}[Proof of Claim \ref{clm:area-graph}]
We put $V=\ker L$, a two-plane since $r=n-2$. For two zeros $x,y\in\sigma$, we use the Lipschitz error to bound the difference of the affine map at $x$ and $y$. Hence
	\begin{equation*}
	\delta_j|\operatorname{proj}_{V^\perp}(x-y)|\leq |L(x-y)|\leq \tfrac12\delta_j|x-y|.
	\end{equation*}
It follows that $|\operatorname{proj}_V(x-y)|\ge(\sqrt3/2)|x-y|$. Projection onto $V$ is injective on the zero set, with inverse of Lipschitz constant at most $2/\sqrt3$. Its image lies in a disk of radius $\sqrt n h_j$, which gives the area bound.
\end{proof}

\begin{claim}[Affine approximations on the nested triangulations]\label{clm:area-rank}
Let $K$ carry the nested triangulations of levels $0,\ldots,J$ constructed above.

Then there are maps $F^j_a$ and thresholds $\delta_j>0$ with the following properties.
\begin{itemize}
\item Each $F^j_a$ is continuous on $K$, affine on each level-$j$ simplex and linear in $a$.
\item For each $|a|=1$ and each level $j$, at most $C_nP$ simplices are bad. A simplex $\sigma$ is bad if $s_r(L^j_{\sigma,a})<\delta_j$, where $L^j_{\sigma,a}$ is the linear part of $F^j_a$ on $\sigma$.
\item There is an open ball of polynomial families $Q_a$ of degree at most $D$, linear in $a$, such that each final map $F_a=F^J_a+Q_a$ satisfies
	\begin{equation*}
	\operatorname{Lip}((F_a-F^j_a)|_\sigma)\leq\delta_j/2
	\end{equation*}
on every level-$j$ simplex $\sigma$ for every $|a|=1$.
\end{itemize}
In particular, Claim \ref{clm:area-graph} applies to $F_a$ on every good simplex.
\end{claim}

\begin{proof}[Proof of Claim \ref{clm:area-rank}]
\leavevmode
\begin{enumerate}
\item \emph{Choose simplices whose linear parts can be varied independently.}
At a fixed level, at most $2^n n!$ simplices meet a vertex. We can therefore colour the simplices with $O_n(1)$ colours so that simplices of the same colour have disjoint vertex sets. We assign an $\mathbb{R}^r$-valued linear function of $a$ to each vertex and interpolate affinely. For fixed $|a|=1$ we can prescribe the vertex values arbitrarily. Thus we can choose the matrices $L^j_{\sigma,a}$ independently on any collection of simplices of one colour.

\item \emph{Bound the number of bad simplices for each parameter.}
In the space of $r\times n$ matrices, rank loss has codimension $n-r+1=3$. Fix $b=\lfloor m/3\rfloor+1$ simplices of one colour. Simultaneous rank loss on these simplices has codimension at least $3b$ in the product of the coefficient space with $S^m$. Its semialgebraic projection to coefficient space has codimension at least $3b-m>0$. A generic choice of coefficients avoids all these finitely many projections.

For each such collection of $b$ simplices, the largest of their least singular values is now positive at every $a\in S^m$. Its minimum on $S^m$ is positive. We choose $\delta_j>0$ smaller than these finitely many minima. Colours with fewer than $b$ simplices impose no condition. At most $b-1$ simplices per colour are bad for any one parameter, giving the bound $C_nP$.

\item \emph{Construct the maps while preserving the earlier estimates.}
For each stage $1\leq l\leq J+1$, we require
	\begin{equation*}
	\sup_{|a|=1}\|d(F^l_a-F^{l-1}_a)\|_{L^\infty(K)}<2^{j-l-1}\delta_j \qquad(0\leq j<l).
	\end{equation*}
We take the differential on simplex interiors.

\begin{samepage}
We make the choices in the following order.
\begin{enumerate}
\item \emph{Initial level.} We choose the vertex coefficients of $F^0$ outside the exceptional sets at level zero, then choose $\delta_0$ by the preceding compactness argument.
\item \emph{Refinement.} For $l=1,\ldots,J$, the map $F^{l-1}$ is already affine on each level-$l$ simplex. We choose generic vertex data close enough to those of $F^{l-1}$ that $F^l$ satisfies the finitely many strict bounds above. Then we choose $\delta_l$ for $F^l$.
\item \emph{Polynomial perturbation.} At stage $J+1$ we set $F^{J+1}_a=F^J_a+Q_a$. The same bounds hold on an open coefficient ball about the zero polynomial family, since the right-hand sides are positive.
\end{enumerate}
\end{samepage}

We set $F=F^{J+1}$ and sum the bounds for $l>j$. Integrating along segments crossing the subfaces and passing by continuity to segments in their boundaries gives $\operatorname{Lip}((F_a-F^j_a)|_\sigma)\le\delta_j/2$ on each closed level-$j$ simplex.
\end{enumerate}
\end{proof}

\begin{claim}[Area on a finest simplex]\label{clm:area-degree}
Let $\sigma$ be a finest simplex, let $[a]\in X$, and let $B_\rho(z)\subset\mathbb{R}^n$ be a ball. Then the regular zero set in $\operatorname{int}\sigma\cap B_\rho(z)$ has area at most $C_nD^r\rho^2$.
\end{claim}

\begin{proof}[Proof of Claim \ref{clm:area-degree}]
On $\sigma$ the equations have degree at most $D$. Almost every affine $r$-plane meets the regular zero set transversely. Each such intersection is a simple zero of the complexified polynomial system restricted to the plane. Any finite list of simple zeros persists under a sufficiently small perturbation of the coefficients. A generic perturbation has at most $D^r$ zeros by projective B\'ezout, so the same bound holds for the original transverse intersections even if the complex zero set has other components of positive dimension.
The invariant measure of the affine $r$-planes meeting $B_\rho(z)$ is $c_n\rho^2$. Integrating the intersection bound by Crofton's formula gives the area estimate.
\end{proof}

\begin{enumerate}
\item \label{step:area-local}\emph{Sum the local bounds.}
For $F_a$ from Claim \ref{clm:area-rank}, we sum the estimate of Claim \ref{clm:area-degree} over all finest simplices to obtain the local bound in \eqref{eqn_seven-area}. Their number and $D$ depend only on $n$ and $P$, so the same local constant works for every parameter and every perturbation in the open ball.

\item \label{step:area-scales}\emph{Count each region at the first scale with a graph bound.}
For fixed $[a]$, we stop counting descendants as soon as a simplex is good. Figure \ref{fig:area-scales} shows how we count the good simplices and continue below the bad ones. There are at most $C_nN^n$ simplices at level zero. At each later level a simplex still under consideration has a bad parent. Claim \ref{clm:area-rank} bounds their number by $C_nP$, so there are at most $2^n C_nP$ children to consider at that level. At most $C_nP$ bad simplices remain at level $J$.

We use Claim \ref{clm:area-graph} on the good simplices and Claim \ref{clm:area-degree} with $\rho=\sqrt n h_J$ on the remaining bad simplices. This gives
	\begin{equation*}
	\begin{aligned}
		\mathcal H^2(S_a)&\leq C\left(N^nh_0^2+P\sum_{j=1}^J h_j^2+PD^rh_J^2\right)\\
		&\leq C\left(N^{n-2}+PN^{-2}\right)\leq CP^{(n-2)/n}.
	\end{aligned}
	\end{equation*}
The sum is geometric since $h_j=2^{-j}/N$. The last term uses $D^rh_J^2\leq N^{-2}$, and $N=\lceil P^{1/n}\rceil$ gives the exponent. This proves the global bound in \eqref{eqn_seven-area} throughout the same open ball.

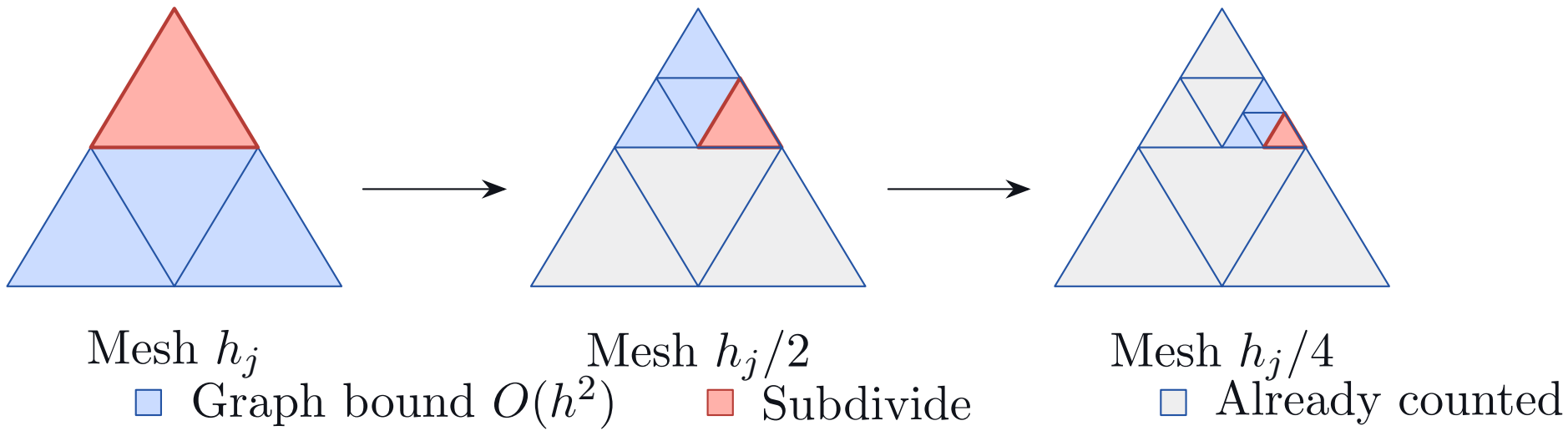
\begin{figure}[H]
\centering
\begin{tikzpicture}[x=1cm,y=1cm, every node/.style={text=MDENeutralInk,font=\small},line cap=round,line join=round]
\foreach \level/\panx/\meshlabel in {0/0/{Mesh \(h_j\)},1/4.15/{Mesh \(h_j/2\)},2/8.30/{Mesh \(h_j/4\)}} {
  \begin{scope}[xshift=\panx cm]
    \coordinate (A) at (0,0);
    \coordinate (B) at (2.65,0);
    \coordinate (C) at (1.325,2.20);
    \coordinate (P) at ($(A)!.5!(B)$);
    \coordinate (Q) at ($(A)!.5!(C)$);
    \coordinate (R) at ($(B)!.5!(C)$);
    \ifnum\level=0
      \fill[MDEBlue!40] (A)--(B)--(C)--cycle;
      \fill[MDECoral!58] (C)--(Q)--(R)--cycle;
    \else
      \fill[MDENeutralInk!7] (A)--(B)--(C)--cycle;
      \fill[MDEBlue!40] (C)--(Q)--(R)--cycle;
      \coordinate (U) at ($(C)!.5!(Q)$);
      \coordinate (V) at ($(C)!.5!(R)$);
      \coordinate (W) at ($(Q)!.5!(R)$);
      \ifnum\level=1
        \fill[MDECoral!58] (R)--(V)--(W)--cycle;
      \else
        \fill[MDENeutralInk!7] (C)--(Q)--(R)--cycle;
        \fill[MDEBlue!40] (R)--(V)--(W)--cycle;
        \coordinate (X) at ($(R)!.5!(V)$);
        \coordinate (Y) at ($(R)!.5!(W)$);
        \coordinate (Z) at ($(V)!.5!(W)$);
        \fill[MDECoral!58] (R)--(X)--(Y)--cycle;
        \draw[MDEBlueInk] (X)--(Y)--(Z)--cycle;
        \draw[MDECoralInk,thick] (R)--(X)--(Y)--cycle;
      \fi
      \draw[MDEBlueInk] (U)--(V)--(W)--cycle;
      \ifnum\level=1
        \draw[MDECoralInk,thick] (R)--(V)--(W)--cycle;
      \fi
    \fi
    \draw[MDEBlueInk] (A)--(B)--(C)--cycle (P)--(Q)--(R)--cycle;
    \ifnum\level=0
      \draw[MDECoralInk,thick] (C)--(Q)--(R)--cycle;
    \fi
    \node[anchor=north] at (1.325,-.2) {\meshlabel};
  \end{scope}
}
\draw[-{Stealth[length=2mm]},MDENeutralInk] (2.82,.77)--(3.96,.77);
\draw[-{Stealth[length=2mm]},MDENeutralInk] (6.98,.77)--(8.11,.77);
\filldraw[fill=MDEBlue!40,draw=MDEBlueInk] (1.02,-1.02) rectangle ++(.20,.20);
\node[anchor=west] at (1.31,-.92) {Graph bound \(O(h^2)\)};
\filldraw[fill=MDECoral!58,draw=MDECoralInk] (5.55,-1.02) rectangle ++(.20,.20);
\node[anchor=west] at (5.83,-.92) {Subdivide};
\filldraw[fill=MDENeutralInk!7,draw=MDEBlueInk] (9.14,-1.02) rectangle ++(.20,.20);
\node[anchor=west] at (9.42,-.92) {Already counted};
\end{tikzpicture}
\caption{Schematic of three successive levels. At each mesh we count the blue simplices using the graph bound and subdivide the coral simplices. The grey simplices were counted at a coarser scale.}\label{fig:area-scales}
\end{figure}
\end{enumerate}

Pullback to the finitely many original tiles multiplies area by at most a constant depending on $M,g$. The choice of $Q_a$ in Lemma \ref{lem_marks} ensures that the intersections with facets have zero area.
\end{proof}

\subsection{The regular fibres and their punctures}\label{subsec:regular-fibres}

The area estimate concerns sheets on individual tiles. To use harmonic replacement we must assemble those sheets into conformal domains. To detect cup powers we also need the filled fibres to define a flat-continuous family of cycles.

We stratify $K$ by the open faces of its finest triangulation. A zero on an $s$-face is exceptional if $s<r$ or if the differential of $F_a$ restricted to the face has rank less than $r$. We mark every exceptional zero and every zero on the $r$-skeleton.

\begin{lemma}\label{lem_marks}
Let $Q_a$ range over the open ball of final perturbations in Lemma \ref{lem_seven-area}.

Then we can choose $Q_a$ so that the folded family has the following properties.
\begin{itemize}
\item Each fibre has finitely many marks.
\item The regular complements form a smooth submersion $\pi:\mathcal{R}\to X$ onto its image, with a smooth vertical conformal structure. A choice of representative $a$ orients each fibre.
\item For fixed $P$ the numbers of components, handles and ends are uniformly bounded.
\item Every end fills as a conformal puncture with continuous evaluation in $M$.
\end{itemize}
\end{lemma}

\Needspace{10\baselineskip}
\begin{proof}
Claim \ref{clm:fibre-marks} isolates the points where the regular charts can fail. Claim \ref{clm:fibre-charts} matches conformal coordinates across the remaining facets. Claim \ref{clm:fibre-topology} gives an annular end for each link circle at a mark and bounds the topology uniformly. On these annuli the local area estimate gives zero capacity, which identifies the ends as conformal punctures.

\begin{claim}[Finiteness of the marks]\label{clm:fibre-marks}
Let $Q_a$ range over the open ball of perturbations in Lemma \ref{lem_seven-area}. Then we can choose $Q_a$ so that every open face contains at most $m$ exceptional zeros for each $[a]\in X$. The marked set is closed in the folded incidence and has finite fibres.
\end{claim}

\begin{proof}[Proof of Claim \ref{clm:fibre-marks}]
\leavevmode
\begin{enumerate}
\item \emph{Count the constraints at one exceptional point.}
For $s\geq r$, vanishing imposes $r$ conditions on a first jet and rank loss imposes at least $s-r+1$ more. For $s<r$, vanishing alone has codimension $r\geq s+1$. In either case an exceptional jet has codimension at least $s+1$.

\item \emph{Interpolate the jets at distinct points.}
Set $q=m+1$. At fixed $a\ne0$, the coefficients of $Q_a$ prescribe independent first jets at $q$ distinct points. For each point we take the product of $q-1$ squared affine forms, one vanishing at each other point and all nonzero at the chosen point. An affine multiple then realises any first jet there and vanishes to second order at the other points. Its degree is at most $2q-1=D$. A nonzero coordinate of $a$ suffices in each target component.

\item \emph{Exclude too many exceptional points on any face.}
Varying the points on one face and the parameter $[a]$ costs $qs+m$ dimensions. The semialgebraic set of coefficients admitting $q$ exceptional zeros on that face thus has codimension at least $q(s+1)-qs-m=1$. We choose coefficients in the prescribed open ball outside these sets for all faces. The additional marks are regular zeros on $r$-faces, isolated by the inverse function theorem and finite by semialgebraicity. Each mark has finitely many preimages under the fold.

At an unmarked zero an $r$-minor tangent to its face is nonzero. On every incident face of higher dimension the same minor agrees there and remains nonzero nearby, also for nearby parameters. The unmarked complement is therefore open.
\end{enumerate}
\end{proof}

\begin{claim}[Conformal charts across facets]\label{clm:fibre-charts}
Let $\pi$ be the projection on the regular complement of the folded incidence for the perturbation in Claim \ref{clm:fibre-marks}. Then $\pi$ has local product charts with conformal fibre coordinate. A representative $a$ orients each fibre, and replacing $a$ by $-a$ changes the orientation by $(-1)^r$. The evaluation varies continuously in $C^0\cap W^{1,2}$ on compact fibre disks in these charts.
\end{claim}

\begin{proof}[Proof of Claim \ref{clm:fibre-charts}]
\leavevmode
\begin{enumerate}
\item \emph{Match the regular sheets and their orientations.}
An unmarked zero lies in a simplex interior or on an open facet. In the interior the analytic implicit function theorem gives a family of sheets with their induced Euclidean metrics. At a facet, an invertible tangential $r$-minor gives analytic graphs on the two sides over a common arc coordinate $s$ and a signed transverse coordinate. The orientation of $M$ and the ordered differentials orient each sheet. The tangential minor agrees on the arc and the outward directions are opposite, so the boundary orientations cancel. At an original fold we use the opposite orientation signs of the inverse tile maps. Negating $a$ negates all $r$ differentials.

\item \emph{Choose conformal coordinates with the same trace.}
We use the same analytic coordinate $s$ on the arc for both graphs, depending analytically on a local representative of $[a]$. With the induced Euclidean metric on each graph, we solve
	\begin{equation*}
	\Delta u= 0, \qquad u|_{\mathrm{arc}}=s, \qquad \partial_\nu u|_{\mathrm{arc}}=0.
	\end{equation*}
The graph and its metric extend analytically past the arc. The arc is noncharacteristic, so the Cauchy--Kowalevski theorem gives a solution analytic also in the parameter. A local harmonic conjugate $v$ is constant along the arc by the Neumann condition. We normalise it to zero there. Since $du=ds$ along the tangent, $u+iv$ is a conformal coordinate. We choose conjugate signs so that the oriented sheets occupy opposite half-disks. The same construction on an interior analytic arc gives interior conformal coordinates.

\item \label{step:fibre-chart-transport}\emph{Glue the charts and compare the nearby maps.}
On overlapping oriented charts the holomorphic transitions on the two half-disks have the same real boundary value $\tilde s\circ s^{-1}$. Schwarz reflection identifies their analytic extensions, which depend smoothly on the parameter. A change of orientation conjugates the coordinate. Thus the charts define a smooth vertical conformal structure over $X$, with $\pi$ given by projection. The evaluation is continuous across the fixed real axis, and its one-sided first derivatives vary continuously up to the axis. On compact fibre disks this gives uniform convergence of the maps and $L^2$ convergence of their weak first derivatives.
\end{enumerate}
\end{proof}

\begin{claim}[Topology of the regular fibres]\label{clm:fibre-topology}
Let $P$ be fixed and let the regular fibres be those of Claim \ref{clm:fibre-charts}. Then the numbers of components, handles and ends of the regular fibres are uniformly bounded. Each end has an annular neighbourhood and its evaluation tends to a single marked point of $M$.
\end{claim}

\begin{proof}[Proof of Claim \ref{clm:fibre-topology}]
In the finite simplex model the folded incidence
	\begin{equation*}
	\{([a],x)\in X\times M : F_a(f(x))=0\}
	\end{equation*}
is compact and semialgebraic. We triangulate the fibre with the marks as vertices. A small punctured star of a mark is the product of its link with an open interval. Each nonempty link is a disjoint union of circles, since the regular complement is a surface without boundary and hence every link vertex has degree two. Each circle gives an annular end tending to the mark. An isolated zero has empty link and contributes no area. Removing these stars leaves a compact surface with boundary, so the fibre has finite type.

The regular complement is semialgebraic, and Hardt's triviality theorem for its projection to $X$ gives finitely many fibre homeomorphism types \cite{Hardt}. This bounds the topology uniformly.
\end{proof}

\begin{claim}[Conformal type of the ends]
Let an annular end of a regular fibre be as in Claim \ref{clm:fibre-topology}. Then it has zero capacity relative to an outer boundary circle and is conformally a puncture.
\end{claim}

\begin{proof}
\leavevmode
\begin{enumerate}
\item \emph{Use the local area bound to make a cutoff of small energy.}
Let $x_*$ be the limiting mark from Claim \ref{clm:fibre-topology} and put $\rho(x)=|f(x)-f(x_*)|$ on the end. Since $f^{-1}(f(x_*))$ is finite, we choose an annular tail whose closure meets this finite set only at $x_*$. Its smooth outer boundary lies in $\{\rho>R\}$ for some $R>0$. For $0<u<R/2$, let $\eta$ be zero on $\{\rho\leq u\}$, one on $\{\rho\geq R\}$ and linear in $\log\rho$ between these sets. This cutoff is one near the outer circle and zero sufficiently far along the end.

In the sheet metric $|d\rho|\le1$ almost everywhere. On $v\le\rho\le2v$ inside the transition region we have $|d\eta|\leq 1/(v\log(R/u))$. On each tile the annulus has area at most $C_{n,P}v^2$ by \eqref{eqn_seven-area}. The seams have area zero, so conformal invariance of Dirichlet energy allows us to sum in the sheet metrics. Summing over $O(\log(R/u))$ dyadic annuli and absorbing the number of tiles of the fixed triangulation into the constant gives
	\begin{equation}\label{eqn_capacity}
	\int |d\eta|^2\leq \frac{C_{n,P}}{\log(R/u)} \qquad (0<u<R/2).
	\end{equation}
\item \emph{Identify the conformal end.}
With $R$ fixed the end has zero capacity. By the classification of doubly connected Riemann surfaces, a tail with a smooth outer boundary circle is conformally a round annulus $\{s<|z|<1\}$ with $0\leq s<1$ and the end at the inner boundary. If $s>0$, its capacity is $2\pi/\log(1/s)$, by the Dirichlet principle applied to the logarithmic harmonic function. Thus $s=0$.
\end{enumerate}
\end{proof}

We fill each end by its conformal puncture and assign it the limiting value in $M$ from Claim \ref{clm:fibre-topology}. This extends the evaluation continuously on a finite union of closed Riemann surfaces.
\end{proof}

\emph{The filled fibres and their cycle map.}
We now compare the slice currents at a parameter where the fibre can change topology. Regular charts compare the pieces away from the marks. The local area bound controls all the pieces near the marks, including sheets with no counterpart in the limiting regular fibre.

\begin{enumerate}
\item \label{step:seed-fixed-domain}\emph{Associate a cycle to a filled fibre.}
Denote the evaluation by $F^0:\mathcal{R}\to M$. It has finite energy on each fibre by metric comparison on the tiles. The punctures have zero capacity by \eqref{eqn_capacity}, so the filled maps lie in $C^0\cap W^{1,2}$.

On a fixed closed oriented surface $S$, a $C^0\cap W^{1,2}$ map $f:S\to M$ defines an integral cycle $T_f(\omega)=\int_S f^*\omega$ of mass at most $A_g(f)$. We approximate $f$ by smooth maps in a Euclidean embedding and project to $M$ by nearest-point projection. The approximations converge uniformly and strongly in $W^{1,2}$. The two-dimensional minors converge in $L^1$, so the areas converge and the smooth image cycles converge weakly to $T_f$. By the area formula the approximating cycles have bounded mass and zero boundary. Integral-current compactness and lower semicontinuity of mass give the assertion \cite{Federer}.

This also gives flat continuity on a fixed domain. For any uniformly and strongly $W^{1,2}$ convergent sequence, the minors give weak convergence. Every subsequence has a flat-convergent subsequence by the mass bound, and its limit is the current of the limiting map.

We apply this to each oriented filled component and denote the sum of its currents modulo two by $T_{[a]}$. Step \ref{step:area-scales} of Lemma \ref{lem_seven-area}, summed over the inverse tile maps, bounds the area of every parametrised sheet with multiplicity.
	\begin{equation}\label{eqn_seed-area}
	\sup_{[a]\in X} A_g(F^0_{[a]})\leq C_g P^{(n-2)/n}.
	\end{equation}
\item \label{step:seed-small-balls}\emph{Control the pieces near the marks uniformly.}
Fix $P$ and let $[a_j]\to[a]$. Choose unit representatives $a_j\to a$ so that the orientations in Claim \ref{clm:fibre-charts} are consistent. Given $\eta>0$, we cover the projections of the finitely many marks of the limiting fibre by balls $B_i=B_{\rho_i}(z_i)$ in $K$. In the conformal sheet metric the reference energy over the inverse images of $\bigcup_i 2B_i$ is bounded by the sheet area times a uniform derivative bound for the inverse tile maps. Step \ref{step:area-local} of Lemma \ref{lem_seven-area} bounds this energy by $C_{g,n,P}\sum_i(2\rho_i)^2$ on every fibre. We choose the radii to make this at most $\eta$. This bounds all sheets in the balls, including components that disappear in the limit.

\item \label{step:seed-regular-convergence}\emph{Compare the remaining pieces in regular charts.}
The part of the limiting incidence outside $\bigcup_i B_i$ is compact and regular. We cover it by finitely many open product charts from Claim \ref{clm:fibre-charts} whose closures lie in larger such charts. They also cover the corresponding part of every sufficiently close fibre. Otherwise compactness of the incidence would give a limit of uncovered points outside the open balls on the limiting fibre, inside one of the open charts. This also shows that if the limiting regular fibre is empty, all nearby incidence lies in the balls.

We choose a continuous cutoff on $K$ equal to zero on $\bigcup_i B_i$ and one off $\bigcup_i 2B_i$ and pull it back by the fold. On its support a partition of unity in the larger charts reduces the integrals to fixed coordinate disks. The reference conformal coordinates and local orientations agree under transport. By Claim \ref{clm:fibre-charts}, step \ref{step:fibre-chart-transport}, the maps converge strongly in $C^0\cap W^{1,2}$. Products of two strongly convergent $L^2$ derivatives converge in $L^1$, giving convergence of energy densities, area Jacobians and pullbacks of smooth two-forms. The cutoff, partition weights and continuous target weights converge uniformly there, so the integrals with cutoff converge.

Step \ref{step:seed-small-balls} bounds the discarded contributions by a constant times $\eta$. We first let $j\to\infty$ with the balls fixed and then let $\eta\downarrow0$. This proves continuity of reference energy and weighted area and weak convergence of the oriented currents. The same argument works after smooth target composition, whose derivative is bounded on $M$.

\item \emph{Pass from weak to flat convergence.}
The oriented currents have bounded mass and zero boundary. Integral-current compactness on $M$ gives flat-convergent subsequences, and the weak limit from step \ref{step:seed-regular-convergence} identifies every such limit with the current of the limiting fibre. Hence the full sequence converges in flat norm. Reduction modulo two removes the dependence on local representatives and gives a continuous cycle map $T:X\to\mathcal{Z}_2(M;\mathbb{Z}_2)$.
\end{enumerate}

\Needspace{9\baselineskip}
\subsection{Detection of cup powers}\label{subsec:sweepout-cup-powers}

The flat-continuous map $T$ lets us pull the sweepout class back to projective space. To compute the pullback we will retain a single box by a collapse supported in its interior.

Write $\lambda_{S^n}$ for the fundamental sweepout class of the round sphere. It pairs to one with the parameter sphere corresponding to $[S^n]$ under Almgren's isomorphism \cite{Alm,LMN}. For a smooth degree-one map $c:M\to S^n$ constant off a ball, set $\lambda_M=(c_\#)^*\lambda_{S^n}$. The Hopf degree theorem makes any two such maps homotopic. A smooth homotopy induces a homotopy of pushforwards on flat cycles, so $\lambda_M$ is independent of the ball.

\begin{lemma}[Cup powers of the sweepout class]\label{lem_cup-detection}
Let $P\ge1$, set $X_P=\mathbb{RP}^{rP}$ and let $t$ generate $H^1(X_P;\mathbb{Z}_2)$.

Then we can choose the perturbation in Lemmas \ref{lem_seven-area} and \ref{lem_marks} so that the cycle map $T:X_P\to\mathcal{Z}_2(M;\mathbb{Z}_2)$ satisfies
	\begin{equation}\label{eqn_detect}
	T^*\lambda_M= h=t^r.
	\end{equation}
In particular, $(T^*\lambda_M)^k\ne0$ for $1\leq k\leq P$, and
	\begin{equation}\label{eqn_seven-cup}
	(T^*\lambda_M)^P= t^{rP}\ne0 \quad\text{ in }H^{rP}(X_P;\mathbb{Z}_2).
	\end{equation}
\end{lemma}

\begin{proof}
It suffices to pair $T^*\lambda_M$ with a linear $\mathbb{RP}^r\subset X_P$, which generates $H_r(X_P;\mathbb{Z}_2)$. Claim \ref{clm:cup-box} produces the box for this subfamily. Claim \ref{clm:cup-fundamental} identifies the fillings of the collapsed disk family with Almgren's fillings, giving the required pairing.

\begin{claim}[A box swept out by disks]\label{clm:cup-box}
Let $\mathbb{RP}^r\subset X_P$ be a linear projective subspace. Then we can choose the perturbation and product coordinates on a box $D^2\times D^r$ inside a single tile so that the slice at $y\in D^r\subset\mathbb{RP}^r$ meets the box in $D^2\times\{y\}$. The other parameters of this subfamily miss the box.
\end{claim}

\begin{proof}[Proof of Claim \ref{clm:cup-box}]
\leavevmode
\begin{enumerate}
\item \emph{Arrange full rank and a transverse kernel map.}
In the interior of a finest simplex the restricted equations are $B(x)a=0$, where $B(x)$ is an $r\times(r+1)$ matrix. We fix an interior point $x_*$. The coefficients of $Q_a$ prescribe $B(x_*)$ and $dB_{x_*}$ independently. Full rank of $B(x_*)$ is open and dense. Once its kernel is spanned by $a_*$, surjectivity of $\xi\mapsto dB_{x_*}(\xi)a_*$ is also open and dense. These choices are compatible with the open perturbation ball and the exclusion of the lower-dimensional exceptional sets in Claim \ref{clm:fibre-marks}.

\item \emph{Use the kernel map as the box projection.}
Near $x_*$ each point belongs to the unique slice $b(x)=\ker B(x)\in\mathbb{RP}^r$. For a local lift $a(x)$ with $a(x_*)=a_*$, differentiation gives
	\begin{equation*}
	B(x_*)da_{x_*}(\xi)= -dB_{x_*}(\xi)a_*.
	\end{equation*}
Since $B(x_*)$ induces an isomorphism $\mathbb{R}^{r+1}/\mathbb{R} a_*\to\mathbb{R}^r$, the derivative of $b$ is onto. The submersion theorem gives the required box, with $b$ the projection onto $D^r$. \qedhere
\end{enumerate}
\end{proof}

We choose $c$ constant off a ball in the interior of this box. By Claim \ref{clm:cup-box}, the collapsed family on $\mathbb{RP}^r$ is zero outside the open parameter disk. It factors through $\mathbb{RP}^r\to D^r/\partial D^r=S^r$. This quotient has mod-two degree one. It remains to compute the class swept out on $S^r$.

\begin{claim}[Fundamental class of the disk family]\label{clm:cup-fundamental}
Let $D^2\times D^r$ be the box of Claim \ref{clm:cup-box} and let $c:M\to S^n$ be a smooth degree-one collapse constant off a ball in its interior. Then under Almgren's isomorphism the based family $y\mapsto c_\#[D^2\times\{y\}]$ on $D^r/\partial D^r$ represents $[S^n]\in H_n(S^n;\mathbb{Z}_2)$.
\end{claim}

\Needspace{17\baselineskip}
\begin{proof}[Proof of Claim \ref{clm:cup-fundamental}]
\leavevmode
\begin{enumerate}
\item \emph{Sweep out the box by product chains.}
We choose bi-Lipschitz cubical coordinates on the parameter disk. For each cell $e$ of a cubical subdivision, we take the mod-two chain $G(e)=c_\#[D^2\times e]$. The collapse kills $\partial D^2\times e$, so $\partial G(e)=G(\partial e)$. Figure \ref{fig:box-product-chains} shows the boundary calculation along one parameter line. The chains vanish on boundary cells and agree with the given cycles at vertices. Their sum over the top cells is the image of the relative fundamental chain of the box, hence represents $[S^n]$ by the degree of $c$.

\begin{figure}[H]
\centering
\begin{tikzpicture}[x=1cm,y=1cm, every node/.style={text=MDENeutralInk,font=\small},line cap=round,line join=round]
\draw[MDEBlueInk,thick] (.4,-3.15)--(1.95,-3.15);
\draw[MDECoralInk,thick] (1.95,-3.15)--(3.5,-3.15);
\foreach \pos/\i in {.4/0,1.95/1,3.5/2}
  \fill[MDENeutralInk] (\pos,-3.15) circle (1.5pt) node[above=3pt] {$y_{\i}$};
\node[below] at (1.175,-3.25) {$e_1$};
\node[below] at (2.725,-3.25) {$e_2$};
\draw[-{Stealth[length=2mm]},MDENeutralInk] (3.85,-3.15)--(4.82,-3.15);
\begin{scope}[shift={(5.4,-3.15)}]
  \fill[MDEBlue!40] (0,-.64) rectangle (2.5,.64);
  \fill[MDECoral!58] (2.5,-.64) rectangle (5,.64);
  \draw[MDENeutralInk] (0,.64)--(5,.64) (0,-.64)--(5,-.64);
  \filldraw[fill=MDEBlue!40,draw=MDEBlueInk,thick] (0,0) ellipse [x radius=.17,y radius=.64];
  \filldraw[fill=MDEGold!75,draw=MDEGoldInk,thick] (2.5,0) ellipse [x radius=.17,y radius=.64];
  \filldraw[fill=MDECoral!58,draw=MDECoralInk,thick] (5,0) ellipse [x radius=.17,y radius=.64];
  \foreach \pos/\i in {0/0,2.5/1,5/2}
    \node[above=3pt] at (\pos,.64) {$D^2\times\{y_{\i}\}$};
  \node at (1.2,0) {$D^2\times e_1$};
  \node at (3.7,0) {$D^2\times e_2$};
  \draw[MDENeutralInk] (2.5,-.64)--(2.5,-.91);
  \node[below] at (2.5,-.91) {The common disc cancels modulo two};
\end{scope}
\end{tikzpicture}
\caption{Product chains along one parameter line. The collapse kills the lateral boundary, and the gold disc over $y_1$ cancels modulo two in the boundary of the sum. Adapted from Guth \cite[Figure~5]{Guth}.}\label{fig:box-product-chains}
\end{figure}
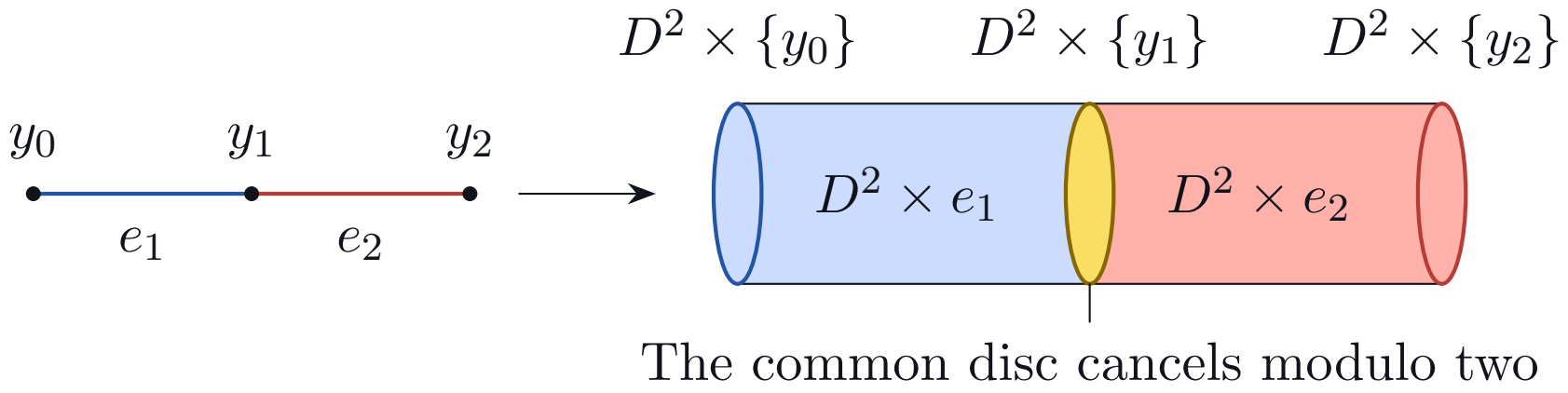

\item \emph{Compare with Almgren's isoperimetric fillings.}
Following the chain-map construction in Guth \cite[\S~1]{Guth}, we compare the explicit product chains with Almgren's isoperimetric fillings $A(e)$ on the same subdivision \cite{Alm}. The boundary identities are $\partial A(e)=A(\partial e)$ and $\partial G(e)=G(\partial e)$. Both collections are small on positive-dimensional cells. As the mesh tends to zero, the product chains have mass $o(1)$ uniformly on positive-dimensional cells by the area formula. On an edge, $G(e)$ already fills the difference of the endpoint cycles with mass $o(1)$, so the flat-isoperimetric choice $A(e)$ has mass $o(1)$ as well. Induction using the isoperimetric inequality then gives the same bound for $A(e)$ on higher-dimensional cells.

We build a chain homotopy by setting $H=0$ at the vertices and on boundary cells. Inductively, $G(e)+A(e)+H(\partial e)$ is a cycle of mass $o(1)$, since each cell has at most $2r$ faces. When $2+\dim e<n$, the isoperimetric inequality gives a filling $H(e)$ of mass $o(1)$. In dimension $n$ the cycle itself vanishes by constancy once its mass is less than $\vol(S^n)$. Summing over the top cells cancels the contributions from interior faces. Thus the two sums give the same fundamental class.
\end{enumerate}
\end{proof}

\emph{Recover the cup powers on projective space.}
Let $q:\mathbb{RP}^r\to S^r$ be the parameter quotient and $\Phi:S^r\to\mathcal{Z}_2(S^n;\mathbb{Z}_2)$ the collapsed family of Claim \ref{clm:cup-fundamental}. The degree of $q$ and the computed fundamental class give
	\begin{equation*}
	\langle T^*\lambda_M,[\mathbb{RP}^r]\rangle=\langle\Phi^*\lambda_{S^n},q_*[\mathbb{RP}^r]\rangle=\langle\Phi^*\lambda_{S^n},[S^r]\rangle=1.
	\end{equation*}
Thus $T^*\lambda_M=t^r$. Since $H^*(X_P;\mathbb{Z}_2)=\mathbb{Z}_2[t]/(t^{rP+1})$, we obtain $h^k=t^{rk}\ne0$ for every $1\leq k\leq P$.
\end{proof}

\Needspace{8\baselineskip}
\section{Parametric widths and conformal preparation}\label{sec:width}

The family in Section \ref{sec:fold} gives one candidate with bounded maximal area. To minimise this maximum, we allow deformations that preserve the detected class and restrictions that retain the chosen cup power. This defines an area width. Harmonic replacement decreases Dirichlet energy, so we prepare near-width families by choosing conformal structures whose energies are uniformly close to their areas.

\subsection{Deformations of the sweepout and the area widths}

Fix $P\ge1$ and let $F^0$ be the family of Section \ref{sec:fold}, with cycle map $T$ and class $h=T^*\lambda_M=t^r$ from \eqref{eqn_detect}. A disk used for harmonic replacement lies in the regular part of a fibre. We allow homotopies of the evaluation on $\mathcal{R}$ which agree with $F^0$ off a compact subset common to all times and vary continuously in $C^0\cap W^{1,2}$ with parameter and time in regular fibre charts. Let $\mathcal F_P$ consist of the families obtained from $F^0$ by such homotopies and their finite concatenations. Each map extends over the punctures by the original evaluation.

\begin{lemma}[Deformations of the cycle map]\label{lem_width-deformations}
Let $F\in\mathcal F_P$ and let an admissible deformation join $F^0$ to $F$.

Then the deformation has the following properties.
\begin{itemize}
\item The induced mod-two cycle maps form a flat homotopy, so $(T^F)^*\lambda_M=h$.
\item The reference energy and the area weighted by any continuous function on the target vary continuously with parameter and time.
\item The induced cycles have no concentration of mass, also after composition of the maps with a fixed smooth target map.
\end{itemize}
\end{lemma}

\begin{proof}
The whole fibre may change topology during transport in parameter space. The region supporting the deformation has a fixed local model because it stays in the regular family.

\begin{enumerate}
\item \emph{Transport a subsurface enclosing the deformation.}
Write $F_{y,t}$ for the homotopy and let $K\subset\mathcal{R}$ be a compact set containing its support for all $t$. At a fixed parameter $x$, we enclose $K\cap\pi^{-1}(x)$ in the interior of a compact smooth subsurface $Q_x$ of the regular fibre, allowing several components. We lift the coordinate vector fields of a base chart near $Q_x$ and an exterior collar of its boundary. Their successive local flows transport the subsurface and collar to $Q_y$ and its collar for nearby $y$. Compactness gives a common time of existence.

A slightly smaller interior of $Q_x$ still contains the support on this fibre. Its transported interiors contain $K\cap\pi^{-1}(y)$ for every sufficiently close $y$. Otherwise points of $K$ outside them would converge to a point of $K\cap\pi^{-1}(x)$, where the union of these interiors is an open neighbourhood. The same compactness argument applies if the fibre misses $K$ altogether.

\item \label{step:width-double}\emph{Put the difference of currents on the double.}
The two maps agree outside $Q_y$ and on a collar of $\partial Q_y$ at every time. We choose orientations locally in the parameter. On $Q_y\cup_{\partial Q_y}(-Q_y)$ we use $F_{y,t}$ on the first copy and $F_y^0$ on the second. Agreement on the collar gives matching traces. Transport puts the resulting maps $w_{y,t}$ on a fixed closed surface, with strong $C^0\cap W^{1,2}$ continuity on the two halves.

Writing $T_f$ for the oriented current induced by a map $f$, the opposite orientations and cancellation outside $Q_y$ give
	\begin{equation*}
	T_{w_{y,t}}=T_{F_{y,t}}-T_{F_y^0}.
	\end{equation*}
The fixed-domain flat continuity proved for the filled fibres in Subsection \ref{subsec:regular-fibres}, step \ref{step:seed-fixed-domain}, applies to this difference. We add the seed current and reduce modulo two to obtain a flat homotopy. Consequently
	\begin{equation*}
	(T^F)^*\lambda_M=T^*\lambda_M=h.
	\end{equation*}

\item \label{step:width-noconc}\emph{Control area throughout the homotopy.}
On the transported subsurface, strong convergence gives continuity of reference energy and weighted area. Outside the subsurface the maps agree with $F^0$. We use the small balls and regular charts from the proof of continuity of the filled fibres, steps \ref{step:seed-small-balls} and \ref{step:seed-regular-convergence} of Subsection \ref{subsec:regular-fibres}. These arguments apply after a fixed smooth composition on the target.

The parametrised area measures therefore vary weakly continuously. Each is atomless because the weak differential vanishes almost everywhere on the inverse image of a point. If shrinking balls carried a fixed positive area, we pass to convergent parameters, times and centres. Each closed ball of positive radius about the limiting centre then contains the shrinking balls for all sufficiently large indices. Weak convergence gives at least that much limiting area in every such closed ball, giving an atom. Since the cycle mass on a ball is bounded by parametrised area there, there is no concentration of mass.
\end{enumerate}
\end{proof}

The cup-power condition comes from the cycle-space widths \cite[\S~2.6]{LMN}. Here $P$ fixes the seed family. By Lemma \ref{lem_width-deformations}, step \ref{step:width-double}, a deformation preserves the pullback class. The admissibility condition on a restriction to $Y$ asks whether its $k$-th power survives there. Equation \eqref{eqn_seven-cup} ensures that the seed on the full parameter space qualifies for every $k\leq P$.

\begin{definition}\label{def:width}
Fix a triangulation of $X_P$. The parametric area width of order $k$ in this family is
	\begin{equation}\label{eqn_width}
	b_{k,P}(g)= \inf_{\substack{F\in\mathcal F_P,Y\subset X_P\\h^k|_Y\ne0}}\max_{y\in Y} A_g(F_y), \qquad 1\leq k\leq P.
	\end{equation}
Here $Y$ ranges over subcomplexes of iterated barycentric subdivisions of $X_P$. The parameter cohomology has coefficients in $\mathbb{Z}_2$.
\end{definition}

A lower bound must hold for every admissible pair. A degree-one collapse sends each such pair to a family detecting the same cup power on the sphere.

\begin{lemma}[Comparison with the sphere]\label{lem_small-mass}
Let $k\ge1$, let $Y$ be a finite simplicial complex, and let $\Phi:Y\to\mathcal{Z}_2(S^n;\mathbb{Z}_2)$ be flat-continuous with no concentration of mass. Suppose that $\Phi^*(\lambda_{S^n}^k)\ne0$.

Then for the unit round metric
	\begin{equation*}
	\sup_{y\in Y}\mathbf M(\Phi(y))\geq \omega_k^2(S^n)\geq c_n k^{(n-2)/n}.
	\end{equation*}
Here $\omega_k^2$ is the $k$-width for two-cycles, and $c_n>0$ depends only on $n$.
\end{lemma}

\begin{proof}
Since $H_i(S^n;\mathbb{Z}_2)=0$ for $2\leq i<n$, the class in the definition of $\omega_k^2$ is $\lambda_{S^n}$ \cite[\S~2.5]{LMN}. To use the cubical definition, write $u$ for barycentric coordinates in the simplex on the vertices of $Y$. The map $u\mapsto u/\max_i u_i$ identifies $Y$ with the union of cube faces having a coordinate fixed at one and support in a simplex of $Y$. Its inverse is $v\mapsto v/\sum_i v_i$.

This reparametrisation preserves detection, flat continuity and the absence of concentration of mass. The first inequality follows from the definition of the spherical width. The second is the Gromov--Guth lower bound \cite[Theorem~1]{Guth}, in the spherical form of \cite[Theorem~2.8]{LMN}.
\end{proof}

\Needspace{12\baselineskip}
\begin{proposition}[Bounds and metric dependence of the widths]\label{prop:width-bounds}
Let $M$ be as in Section \ref{sec:fold} and let $g$ be a smooth metric on $M$.

Then the widths have the following properties.
\begin{itemize}
\item There are constants $c_g,C_g>0$, independent of $k$ and $P$, such that
	\begin{equation*}
	c_g k^{(n-2)/n}\leq b_{k,P}(g)\leq b_{P,P}(g)\leq C_g P^{(n-2)/n} \qquad(1\leq k\leq P).
	\end{equation*}
\item For fixed $P$ the widths are nondecreasing in $k$.
\item Each $b_{k,P}$ is continuous in the metric.
\end{itemize}
\end{proposition}

\Needspace{5\baselineskip}
\begin{proof}
\leavevmode
\begin{enumerate}
\item \emph{Use the seed family for the upper bound.}
By Lemma \ref{lem_cup-detection} and \eqref{eqn_seven-cup}, the undeformed pair $(F^0,X_P)$ is admissible for $b_{P,P}(g)$ in Definition \ref{def:width}. Its maximal area is bounded by \eqref{eqn_seed-area}. Therefore
	\begin{equation*}
	b_{P,P}(g)\leq \max_{y\in X_P}A_g(F_y^0)\leq C_gP^{(n-2)/n}.
	\end{equation*}
For $k\ge2$, $h^k|_Y\ne0$ implies $h^{k-1}|_Y\ne0$ by the cup-product identity. Thus $b_{k-1,P}(g)\leq b_{k,P}(g)$.

\item \emph{Test every competitor on the sphere.}
Take a smooth degree-one collapse $c:(M,g)\to S^n$ supported in a ball. By the definition of $\lambda_M$ and Lemma \ref{lem_width-deformations}, every admissible $(F,Y)$ satisfies
	\begin{equation*}
	(c_\# T^F|_Y)^*(\lambda_{S^n}^k)=\bigl((T^F|_Y)^*\lambda_M\bigr)^k=h^k|_Y\ne0.
	\end{equation*}
The collapsed family is flat-continuous with no concentration of mass by the same lemma, including its composition assertion in step \ref{step:width-noconc}. Lemma \ref{lem_small-mass} and the area formula give
	\begin{equation*}
	c_n k^{(n-2)/n}\leq \sup_{y\in Y}\mathbf M(c_\#T_y^F)\leq \operatorname{Lip}_g(c)^2\max_{y\in Y} A_g(F_y).
	\end{equation*}
The estimate applies to every competitor, so we take the infimum and obtain $b_{k,P}(g)\geq c_g k^{(n-2)/n}$ with $c_g=c_n/\operatorname{Lip}_g(c)^2$.

\item \emph{Compare the same families in two metrics.}
The competitors in Definition \ref{def:width} are metric-independent. If $\mathrm e^{-\tau}g\leq g'\leq\mathrm e^\tau g$, the same factors compare the two-dimensional area densities. We take maxima and then infima to obtain
	\begin{equation*}
	\mathrm e^{-\tau} b_{k,P}(g)\leq b_{k,P}(g')\leq\mathrm e^\tau b_{k,P}(g).
	\end{equation*}
\end{enumerate}
\end{proof}

\subsection{Conformal structures with energy close to area}

We prepare the sweepout for the pull-tight argument of Section \ref{sec:replace} by choosing conformal structures with energy close to area, as in Zhou's work on fixed domains \cite[Theorem~3.7]{ZhouGenus}. An immersed patch has the conformal structure of its pullback metric. At rank loss we need an approximation to that choice, and across topology changes we need choices that fit together on the regular family. The maps stay fixed during this preparation, so their areas are fixed.

\begin{lemma}[Conformal preparation]\label{lem_prep}
Let $F\in\mathcal F_P$ and let $\delta>0$.

Then there is a vertical conformal structure on $\mathcal{R}$, equal to the reference structure outside a compact subset, smooth along fibres and continuous locally in the fibrewise smooth topology, with
	\begin{equation}\label{eqn_EA}
	A_g(F_x)\leq E_x(F_x)<A_g(F_x)+\delta \qquad(x\in X_P).
	\end{equation}
Here $E(u)=\tfrac12\int|du|^2$ denotes Dirichlet energy.
\end{lemma}

\begin{proof}
We first approximate area by energy on one fibre. The strict inequality persists on nearby fibres and is preserved when we average their energy densities.

\begin{claim}[Approximation on one fibre]\label{clm:width-fibre-energy}
Let $x\in X_P$ for the family $F$ in Lemma \ref{lem_prep}, and let $\delta>0$. Then there is a smooth conformal structure on the regular fibre, equal to the reference structure off a compact set, for which $E_x(F_x)<A_g(F_x)+\delta/2$.
\end{claim}

\begin{proof}[Proof of Claim \ref{clm:width-fibre-energy}]
\leavevmode
\begin{enumerate}
\item \emph{Choose bounded distortion at every rank.}
Write $G=(F_x)^*g$ in a reference orthonormal frame. A positive symmetric matrix $B$ of determinant one gives energy density $\tfrac12\tr(BG)$. The arithmetic--geometric mean inequality bounds this density below by $\sqrt{\det G}$, the area density. To approach this bound even at points of rank loss, take an eigenframe of $G$ with eigenvalues $a\geq b\ge0$ and give $B$ eigenvalues $t^{-1},t$. For $N\ge1$ take $t=\min\{N,\sqrt{a/b}\}$ if $a>b>0$, $t=N$ if $a>b=0$, and $t=1$ if $a=b$. The resulting energy density satisfies
	\begin{equation*}
	\tfrac12(a/t+bt)\downarrow \sqrt{ab} \qquad (N\to\infty)
	\end{equation*}
and is bounded by the reference energy density $\tfrac12(a+b)$. At rank one the energy density is $a/(2N)$ and the area density is zero.

\item \emph{Truncate on a compact core.}
Write $B_N$ for the tensor of the previous step and $\mu$ for the reference area measure. We choose a compact subsurface $K$ of the regular fibre whose complement has reference energy less than $\delta/8$, and put $B=B_N$ on $K$ and $B=I$ off $K$. On $K$ the energy density of $B_N$ decreases to $\sqrt{\det G}$ as $N\to\infty$ and is bounded by the integrable reference density $\tfrac12\tr G$. By dominated convergence we fix $N$ with
	\begin{equation*}
	\int_K\bigl(\tfrac12\tr(B_NG)-\sqrt{\det G}\bigr)\,\mathrm{d}\mu<\delta/8.
	\end{equation*}
Off $K$ the excess is at most the reference energy, hence less than $\delta/8$. The measurable tensor $B$ has determinant one and satisfies $B\leq NI$.

\item \emph{Smooth the tensor and normalise its determinant.}
We cover a compact neighbourhood $K'$ of $K$ by finitely many charts with local reference orthonormal frames, and take a partition of unity $\zeta_1,\ldots,\zeta_l$ subordinate to these charts with $\sum_i\zeta_i=1$ on $K'$. Put $\zeta_0=1-\sum_i\zeta_i$. We mollify the matrix entries of $B$ in the frame of the $i$-th chart with a standard mollifier $\varphi_\theta$ of scale $\theta$, and set
	\begin{equation*}
	B^\theta=\zeta_0I+\sum_{i=1}^l\zeta_i\,(B\ast\varphi_\theta)_i.
	\end{equation*}
This is smooth and equal to $I$ off a compact neighbourhood of $K'$. At each point it is an average of positive symmetric matrices of determinant one and norm at most $N$, including the averages in the mollification. Concavity of $\sqrt{\det}$ on positive $2\times2$ matrices gives $\det B^\theta\geq1$. Hence the normalised tensor $\widehat B^\theta=B^\theta/\sqrt{\det B^\theta}$ is smooth, has determinant one and has energy density at most that of $B^\theta$.

For a sequence $\theta_m\to0$, we have $B^{\theta_m}\to B$ almost everywhere. Moreover, $\tfrac12\tr(B^{\theta_m}G)\leq\tfrac N2\tr G$. Dominated convergence gives convergence of the energies of $B^{\theta_m}$ to that of $B$. We fix $m$ so that the energy of $\widehat B^{\theta_m}$ exceeds that of $B$ by less than $\delta/4$. The total excess is then less than $\delta/8+\delta/8+\delta/4=\delta/2$, and $\widehat B^{\theta_m}$ defines the required conformal structure.
\end{enumerate}
\end{proof}

\begin{enumerate}
\item \emph{Extend a good choice to nearby fibres.}
Relative to the reference density, the tensor from Claim \ref{clm:width-fibre-energy} is a positive self-adjoint endomorphism of determinant one. We extend its compactly supported trace-free logarithm in local reference orthonormal frames using cutoffs and a partition of unity, and exponentiate. The correction to reference energy is supported on a compact set and varies continuously by strong $C^0\cap W^{1,2}$ continuity there. By Lemma \ref{lem_width-deformations}, reference energy and area are continuous as well. Hence the excess stays below $\delta$ on a neighbourhood of $x$.

\item \emph{Average the energy tensors and normalise.}
We take a finite cover by these neighbourhoods and a subordinate partition of unity $\psi_i$ on $X_P$. The local energy tensors $B_i=\sqrt{\det\gamma_i}\,\gamma_i^{-1}$ are contravariant tensor densities, so $B=\sum_i\psi_i B_i$ is defined also under changes of orientation. In dimension two, concavity gives
	\begin{equation*}
	\sqrt{\det B}\geq\sum_i\psi_i\sqrt{\det B_i}=1.
	\end{equation*}

Thus normalising to $B/\sqrt{\det B}$ can only decrease the energy of this average. For any parameter $x$, the weights are constant on its fibre, and the local choices with $\psi_i(x)>0$ each give excess less than $\delta$. Their weighted average does as well. The normalised tensor gives the asserted regularity and agrees with the reference structure outside the union of the finitely many compact supports.
\end{enumerate}
\end{proof}

If an admissible pair $(F,Y)$ has maximal area less than $b_{k,P}(g)+\delta$, Definition \ref{def:width} and \eqref{eqn_EA} give
	\begin{equation*}
	b_{k,P}(g)\leq\max_{y\in Y}E_y(F_y)<b_{k,P}(g)+2\delta.
	\end{equation*}
Section \ref{sec:replace} uses harmonic replacement to tighten these families and select slices approaching the width.

\section{Harmonic replacement and width realisation}\label{sec:replace}

Section \ref{sec:width} gives sweepouts with maximal energy arbitrarily close to the area width. To find slices that are nearly harmonic, we use the deformation method of Colding and Minicozzi \cite[\S~3]{CM} and Zhou \cite[\S~4]{ZhouGenus}. A definite energy drop on one slice can be used in a family if its disks persist on nearby fibres. Lemma \ref{lem_transport} achieves this by working in compact regular subsurfaces, even when the whole fibre changes topology. When we use several disk collections at one parameter, earlier replacements can change the boundary traces for later ones. Lemma \ref{lem_comparison} bounds the drop tested on the original map by the total Dirichlet energy drop and its square root. Together these facts allow Lemma \ref{lem_select} to select slices approaching the width with vanishing replacement drop.

\subsection{Small-energy disk replacements}

On a single slice we measure the improvement available on a disk by minimising energy with its boundary values fixed. Fix an isometric embedding of $(M,g)$ in Euclidean space. For a domain $D$ write
	\begin{equation*}
	\mathcal{E}(u;D)= \int_D |du|^2=2E(u;D).
	\end{equation*}
This integral depends only on the conformal structure. A coordinate disk $B$ is given by a conformal embedding of a neighbourhood of $\overline{\mathbb{D}}$ sending $\overline{\mathbb{D}}$ onto $B$. Write $tB$ for the image of $\{|z|\leq t\}$.

\emph{Small-energy replacement.}
Let $\tau_g$ be the bound on the $L^2$ difference of boundary derivatives in the annular interpolation lemma \cite[Lemma~3.11]{CM}, and let $C_{\rm tr}$ be the universal constant in the radial trace estimate in the proof of Lemma \ref{lem_comparison}. Choose $\e_0$ below the replacement threshold of \cite[Theorem~3.1 and Corollary~3.4]{CM} and so small that $2C_{\rm tr}\sqrt{\e_0}<\tau_g$. For a finite disjoint collection $\mathcal{B}$ with $\mathcal{E}(u;\cup\mathcal{B})\le\e_0$, let $H_{\mathcal{B}}u$ agree with $u$ outside the disks and minimise energy on each disk with the trace of $u$. The minimisers are continuous up to the boundary, so $H_{\mathcal{B}}u$ is in $C^0\cap W^{1,2}$. Put $H_{0\mathcal{B}}u=u$ and denote the energy drop by
	\begin{equation*}
	D_{\mathcal{B}}(u)= E(u)-E(H_{\mathcal{B}}u).
	\end{equation*}
For one disk we write $D_B$. The drops are nonnegative and add over disjoint disks. If $B'\subset B$, the replacement on $B'$ extends by $u$ to a competitor on $B$, so $D_{B'}(u)\leq D_B(u)$. Energy convexity gives
	\begin{equation}\label{eqn_convex}
	\int |du-dH_{\mathcal{B}}u|^2\leq 4D_{\mathcal{B}}(u).
	\end{equation}
To control the energy on disks used in a later replacement, we use the following bound for any measurable set $A$.
	\begin{equation}\label{eqn_local-energy-increase}
	\mathcal{E}(H_{\mathcal{B}}u;A)\leq \mathcal{E}(u;A)+\mathcal{E}(u;\cup\mathcal{B}).
	\end{equation}
Indeed the maps agree off $\cup\mathcal{B}$, and the new energy on $A\cap\cup\mathcal{B}$ is at most the original energy on $\cup\mathcal{B}$.

\emph{The disk tests on the original map.}
Set $L=\dim X_P+1=m+1=rP+1$ and $s=2^{-L}$. The parameter cover in Lemma \ref{lem_select} has multiplicity at most $L$. The choice of $s$ allows one halving of the test radius for each earlier replacement in Lemma \ref{lem_comparison}. Choose
	\begin{equation*}
	0< \e<\frac{\e_0}{4\cdot3^L}.
	\end{equation*}
We test $u$ on finite disjoint collections $\mathcal{B}$ compactly contained in its regular domain, subject to the two strict bounds
	\begin{equation}\label{eqn_budgets}
	\mathcal{E}(u;\cup\mathcal{B})< \e,\qquad \mathcal{E}(u;C\cap\cup\mathcal{B})<\tfrac18\mathcal{E}(u;C)
	\end{equation}
for every component $C$ meeting a disk. Both bounds concern the original map $u$. The first keeps successive replacements within the small-energy threshold. The second leaves enough energy on each component to verify admissibility on a compact subsurface when we transport the disks. Components of zero energy can be omitted. Set
	\begin{equation*}
	d(u)= \sup_{\mathcal{B}}D_{s\mathcal{B}}(u),
	\end{equation*}
where $\mathcal{B}$ satisfies \eqref{eqn_budgets} and the empty collection is allowed. By \eqref{eqn_convex}, a small $d(u)$ controls the change in gradient for every such test.

\subsection{Transport of disks across singular parameters}

A disk replacement gives a deformation of the sweepout only if the same improvement is available on nearby fibres. However near a singular parameter the whole fibre may change topology, and two components may merge. The disks, however, lie in compact regular subsurfaces which can be transported. Hence we choose each subsurface to contain enough energy to satisfy the componentwise bound, even after merging. We reconstruct the conformal coordinates on these subsurfaces then this gives the neighbourhoods of admissible replacements used in Lemma \ref{lem_select}.

\begin{lemma}[Persistence of an energy drop]\label{lem_transport}
Let $F\in\mathcal F_P$ carry the conformal structures of Lemma \ref{lem_prep}. Let $\mathcal{B}_x$ satisfy \eqref{eqn_budgets} and suppose $D_{s\mathcal{B}_x}(F_x)>d_0$.

Then its conformal disk embeddings extend continuously over a neighbourhood of $x$ and the extended collections satisfy the same strict inequalities. After shrinking the neighbourhood, their union has compact closure in $\mathcal{R}$.
\end{lemma}

\begin{proof}
\leavevmode
\begin{enumerate}
\item \emph{Transport compact subsurfaces containing the disks and enough energy.}
For each component $C$ meeting the collection, we enclose slightly enlarged copies of the disks in a connected compact subsurface $Q_C$ with smooth boundary. By exhaustion and the strict componentwise bound in \eqref{eqn_budgets}, we can choose it so that
	\begin{equation*}
	\mathcal{E}(F_x;Q_C)>8\sum_{B\subset C}\mathcal{E}(F_x;B).
	\end{equation*}
We lift the base coordinate vector fields near the $Q_C$ and their disjoint collars. Their flows transport these subsurfaces to nearby fibres over a common neighbourhood of $x$.

\item \emph{Recover conformal disks.}
The transported disks have coordinates from the flow, but the conformal structure can vary. On a round disk slightly larger than each original unit disk, we solve the harmonic Dirichlet problem for the pulled-back metric with boundary value $\operatorname{Re}z$. Integrating the Hodge star of the differential gives the harmonic conjugate, normalised to vanish at the centre.

The metrics converge smoothly in the disk coordinates as $y\to x$, so interior elliptic estimates give smooth convergence of the new coordinates to $z$ on a concentric disk of radius greater than one. On that disk, $C^1$ closeness to the identity gives injectivity by integration along segments. The image of its boundary winds once about each point of $\overline{\mathbb{D}}$ by uniform closeness to the identity. The inverse coordinates therefore give conformal embeddings of a neighbourhood of $\overline{\mathbb{D}}$.

\item \label{step:transport-budgets}\emph{Preserve the energy bounds and the drop.}
The maps vary continuously in $C^0\cap W^{1,2}$ in the new coordinates. For the Sobolev assertion, we approximate a fixed map by smooth Euclidean-valued maps and apply the chain rule with the uniform derivative and inverse Jacobian bounds.

The total disk energy stays below $\e$, and continuity of energy on each transported $Q_C(y)$ preserves its strict inequality against the energies of its disks. If several $Q_C(y)$ now lie in the same component $C'$, they are still disjoint. Summing over those subsurfaces gives
	\begin{equation*}
	\mathcal{E}(F_y;C')\geq \sum_{Q_C(y)\subset C'}\mathcal{E}(F_y;Q_C(y))>8\mathcal{E}(F_y;C'\cap\cup\mathcal{B}_y)
	\end{equation*}
on each component meeting a disk. This proves the componentwise bound in \eqref{eqn_budgets} also after a merger. Small-energy replacement on the unit disk is continuous, so $D_{s\mathcal{B}_y}(F_y)>d_0$ nearby. We shrink the parameter neighbourhood so that the transported disks have compact closure in $\mathcal{R}$.
\end{enumerate}
\end{proof}

\emph{Turning off a replacement.}
To confine a replacement to its parameter neighbourhood, we let its radius $r_y$ decrease continuously to zero at the edge of its support. For $r_y>0$, we rescale to $u_y(r_yz)$ on the unit disk, where the minimisers vary continuously in $C^0\cap W^{1,2}$ by \cite[Corollary~3.4]{CM}. We subtract the input, extend the difference by zero using its zero trace and boundary values, and dilate back. Strong continuity of dilations in $W^{1,2}$ and uniform continuity of the zero extension give continuity on the original chart.

As $r_y\to0$, the rescaled inputs converge uniformly to the centre value. Their energies tend to zero by strong local $W^{1,2}$ convergence and absolute continuity of the energy integral. The minimisers therefore converge uniformly to the same constant. On the original chart, \eqref{eqn_convex} bounds the squared $L^2$ change of derivative by $4E(u_y;r_yB)\to0$. Thus the replacement joins continuously to the original map at radius zero, also when the radius depends on homotopy time.

\subsection{Comparison of overlapping replacements}

When disks from two collections overlap, the earlier harmonic replacement may change the boundary trace for the later one. We compare the Dirichlet energy drop on the original map with the total Dirichlet energy drop from the successive replacements. For this comparison we test on a concentric subdisk and use an annulus to match the traces. Energy convexity controls the interpolation error by the square root of the Dirichlet energy drop from the earlier replacement. This adapts the overlap estimate of Colding and Minicozzi \cite[Lemma~3.8]{CM}, and its hyperbolic version in Zhou \cite[Lemma~4.8]{ZhouGenus}, to the conformal disks of Lemma \ref{lem_transport}. Lemma \ref{lem_select} uses this comparison when we perform replacement on all the original disks of a collection with a definite test drop.

\Needspace{6\baselineskip}
\begin{lemma}[Comparison on conformal coordinate disks]\label{lem_comparison}
Let $u$ be a map on a fixed fibre and let $\mathcal{B}_1,\ldots,\mathcal{B}_N$ satisfy the energy bounds \eqref{eqn_budgets} for $u$, with $N\leq L$. For each $j$, we construct $\mathcal A_j$ by choosing a concentric subdisk of each disk in $\mathcal{B}_j$, allowing a disk to be kept whole or omitted. Suppose we have $\mathcal A_i=\mathcal{B}_i$ for some $i$ and let $v_0=u$, set $v_j=H_{\mathcal A_j}v_{j-1}$ and put $\Delta=E(u)-E(v_N)$.

Then
	\begin{equation}\label{eqn_gain}
	D_{s\mathcal{B}_i}(u)\leq \Delta+C_{g,L}\sqrt{\Delta}.
	\end{equation}
The constant is independent of the conformal type and of the disks.
\end{lemma}

\begin{proof}
\leavevmode
\begin{enumerate}
\item \label{step:replacement-energy-budget}\emph{Bound the energy on the disk collections.}
Write $e_j=\max_{1\leq k\leq N}\mathcal{E}(v_j;\cup\mathcal{B}_k)$ and $\Delta_j=E(v_{j-1})-E(v_j)$. By \eqref{eqn_budgets}, $e_0<\e$. If $e_{j-1}<\e_0$, the replacement on $\mathcal A_j$ is defined because $\mathcal{E}(v_{j-1};\cup\mathcal A_j)\leq e_{j-1}$. For each $k$, \eqref{eqn_local-energy-increase} gives
	\begin{equation*}
	\mathcal{E}(v_j;\cup\mathcal{B}_k)\leq\mathcal{E}(v_{j-1};\cup\mathcal{B}_k)+\mathcal{E}(v_{j-1};\cup\mathcal A_j)\leq 2e_{j-1}.
	\end{equation*}
Taking the maximum over $k$ gives $e_j\leq 2e_{j-1}$. Thus $e_j<2^j\e\leq 3^L\e<\e_0$ for $0\leq j\leq N$.

\item \emph{Find a point where the traces agree.}
We write $w=H_{\mathcal A}v$ for an intermediate replacement and let $\mathcal B$ be a following test collection. Each disk in the collections $\mathcal A$ or $\mathcal B$ may be a concentric subdisk of an original disk. In fact, we will show
	\begin{equation}\label{eqn_twodisk}
	D_{\frac12\mathcal B}(v)\leq D_{\mathcal B}(w)+C_g\sqrt{E(v)-E(w)}.
	\end{equation}
First, the half-disks $\tfrac12 B$ contained in a disk $A\in\mathcal A$ give a competitor on $A$ by simultaneous replacement. Their energy drops, when summed over $A$, are at most $E(v)-E(w)$.

For every other $B$ and $1/2<t<1$, the traces of $v$ and $w$ agree at a point of $\partial(tB)$. Indeed, if the circle lay entirely inside one $A$, then on a nonspherical component its bounded Jordan disk in the planar universal cover would also lie in the lift of $A$, giving $\tfrac12 B\subset tB\subset A$. On a sphere the only other possibility is that $A$ contains the opposite side. Then $A\cup tB$ covers the component, although each disk carries less than one eighth of its original energy by \eqref{eqn_budgets}. Thus the circle meets the complement of the interiors of $\mathcal A$, where $v=w$.

\item \emph{Compare the drops on the remaining disks.}
We use the comparison in the proof of \cite[Lemma~3.8, equation~(3.16)]{CM} in the unit coordinate of $B$ and set
	\begin{equation*}
	S_B^2=\mathcal{E}(v;B)+\mathcal{E}(w;B),\qquad T_B^2=\int_B|dv-dw|^2.
	\end{equation*}
By averaging the squared trace bounds by polar integration, we get a common $t\in(1/2,1)$ such that the traces $f,q$ satisfy $\|f'\|_2+\|q'\|_2\leq CS_B$ and $\|f'-q'\|_2\leq C_{\rm tr}T_B$. The latter is at most $2C_{\rm tr}\sqrt{\e_0}<\tau_g$.

We keep $w$ outside $tB$, interpolate from $q$ to $f$ by \cite[Lemma~3.11]{CM}, and fill the inner disk with a dilation of $H_{tB}v$. If we have $f'=q'$ almost everywhere then the point of agreement gives $f=q$ and $H_{tB}v$ fills $tB$ directly. The competitor gives
	\begin{equation*}
	D_{\frac12 B}(v)\leq D_{tB}(v)\leq D_B(w)+C_g S_BT_B.
	\end{equation*}
Here the energy comparison uses $|E(v;tB)-E(w;tB)|\leq CS_BT_B$.

Set $\Delta_{\mathcal A}=D_{\mathcal A}(v)=E(v)-E(w)$. At the $j$-th replacement, $v=v_{j-1}$ and $w=v_j$. The disks in $\mathcal B$ are disjoint subdisks of disks in one of the original collections $\mathcal{B}_k$. Using $e_{j-1},e_j<\e_0$ and energy convexity \eqref{eqn_convex}, we obtain
	\begin{equation*}
	\begin{aligned}
		\sum_{B\in\mathcal B}S_B^2&=\mathcal{E}(v;\cup\mathcal B)+\mathcal{E}(w;\cup\mathcal B)\leq e_{j-1}+e_j<2\e_0,\\
		\sum_{B\in\mathcal B}T_B^2&\leq \int |dv-dw|^2\leq 4\Delta_{\mathcal A}.
	\end{aligned}
	\end{equation*}
The half-disks contained in disks of $\mathcal A$ contribute at most $\Delta_{\mathcal A}$ to $D_{\frac12\mathcal B}(v)$. On the remaining half-disks we sum the individual estimates and use Cauchy--Schwarz on $\sum_B S_BT_B$. This gives
	\begin{equation*}
	D_{\frac12\mathcal B}(v)\leq D_{\mathcal B}(w)+\Delta_{\mathcal A}+C_g\sqrt{\e_0\Delta_{\mathcal A}}.
	\end{equation*}
Since $\Delta_{\mathcal A}\leq E(v;\cup\mathcal A)\leq\e_0$, the term $\Delta_{\mathcal A}$ is at most $\sqrt{\e_0}\sqrt{\Delta_{\mathcal A}}$. This proves \eqref{eqn_twodisk} after increasing $C_g$.

\item \label{step:overlap-iterate}\emph{Compare the original test drop with the total Dirichlet energy drop.}
At step $i$ we perform replacement on the original disks in $\mathcal{B}_i$, so $D_{\mathcal{B}_i}(v_{i-1})=\Delta_i$. We apply \eqref{eqn_twodisk} backwards through the $i-1$ intermediate replacements. At step $j$ we halve the radii of the test disks and add an error at most $C_g\sqrt{\Delta_j}$. Since $\sum_j\Delta_j=\Delta$,
	\begin{equation*}
	D_{2^{-(i-1)}\mathcal{B}_i}(u)\leq \Delta_i+C_g\sum_{j<i}\sqrt{\Delta_j}\leq \Delta+C_g\sqrt{L\Delta}.
	\end{equation*}
Now $s=2^{-L}\leq 2^{-(i-1)}$, so monotonicity of the drop under disk enlargement gives \eqref{eqn_gain}.
\end{enumerate}
\end{proof}

\subsection{The selection of a min--max sequence}

Our problem is that the improvements are chosen slice by slice, on different disks. They need to be assembled into a single admissible deformation that still detects the cup product ($h^k$) but with a decrease independent of these choices. In order to achieve this we apply cutoffs to vary the disk radii continuously with the parameter. For each near-width slice, some cutoff equals one. Hence at the end of the deformation, we perform a replacement on the original disks of that collection. The overlap estimate \eqref{eqn_gain} gives us a uniform Dirichlet energy drop even if earlier replacements have changed the boundary traces. If every near-width slice admits the required test drop, the deformed sweepout would then have maximal area below the width. This contradiction therefore identifies a slice of the original sweepout whose test drop is small.

Conformal preparation puts the maximal Dirichlet energy of a near-minimising sweepout within $2\delta$ of its area width. If every slice with energy at least $b-\eta$ admitted a definite replacement drop, we could use disk transport and the overlap estimate to decrease their energies by more than $2\delta$ while preserving the sweepout class. We use the deformation of Colding and Minicozzi \cite[Lemma~3.24 and the proof of Theorem~2.1]{CM} and Zhou \cite[\S~4.3]{ZhouGenus}.

\Needspace{16\baselineskip}
\begin{lemma}[Min--max sequence]\label{lem_select}
Let $b=b_{k,P}(g)$ and let $0<\eta<\min\{1,b/2\}$.

Then there is $\delta>0$, depending only on $\eta$, $g$ and $L$, with the following property. Let $(F,Y)$ be admissible in \eqref{eqn_width} and suppose the following hold.
\begin{itemize}
\item $\max_{y\in Y}A_g(F_y)<b+\delta$.
\item The fibres carry the conformal structures of Lemma \ref{lem_prep} for this $\delta$.
\end{itemize}
Then some $y\in Y$ satisfies
	\begin{equation}\label{eqn_select-slice}
	b-\eta\leq E(F_y)<b+2\delta,\qquad E(F_y)-A_g(F_y)<\delta,\qquad d(F_y)<\eta.
	\end{equation}

Consequently there are slices $u_j$, with conformal structures as in Lemma \ref{lem_prep}, such that
	\begin{equation}\label{eqn_good}
	A_g(u_j)\longrightarrow b,\qquad E(u_j)-A_g(u_j)\longrightarrow0,\qquad d(u_j)\longrightarrow0.
	\end{equation}
\end{lemma}

\begin{proof}
Fix $\eta$ and let $C_{g,L}$ be the constant in \eqref{eqn_gain}. Set
	\begin{equation*}
	\gamma=\frac{\eta^2}{4(1+C_{g,L})^2},\qquad 0<2\delta<\tfrac12\min\{\eta,\gamma\}.
	\end{equation*}

\begin{enumerate}
\item \emph{Identify the slices with energy at least $b-\eta$.}
Let $(F,Y)$ satisfy the hypotheses for this $\delta$. By Definition \ref{def:width} and \eqref{eqn_EA},
	\begin{equation*}
	\begin{aligned}
		b&\leq\max_{y\in Y} A_g(F_y)\leq\max_{y\in Y} E(F_y)<b+2\delta,\\
		0&\leq E(F_y)-A_g(F_y)<\delta\qquad(y\in Y).
	\end{aligned}
	\end{equation*}
The reference energies are continuous by Lemma \ref{lem_width-deformations}, and the correction from the conformal preparation is continuous on its compact regular support by Lemma \ref{lem_prep}. Thus $K_\eta=\{y\in Y:E(F_y)\geq b-\eta\}$ is nonempty and compact. Suppose for contradiction that $d(F_y)\geq\eta$ for every $y\in K_\eta$.

\item \label{step:select-cover}\emph{Transport the disk collections and choose cutoffs.}
For each $x\in K_\eta$, choose a collection $\mathcal{B}_x$ satisfying \eqref{eqn_budgets} with $D_{s\mathcal{B}_x}(F_x)>\eta/2$. Lemma \ref{lem_transport}, step \ref{step:transport-budgets}, extends it to a parameter neighbourhood with the same strict energy bounds and the same lower bound on its Dirichlet energy drop. The transported disks have compact closure in $\mathcal{R}$.

We add $X_P\setminus K_\eta$ to these neighbourhoods and take a finite open refinement of multiplicity at most $L=\dim X_P+1$, as in \cite[Lemma~3.24]{CM}. Choose compact subsets of the refined open sets whose union covers $X_P$. For each refined set contained in a disk neighbourhood, use the corresponding transported collection $\mathcal{B}_i(y)$ and a cutoff $0\leq\chi_i\leq1$ supported in that refined set and equal to one on its compact subset. At most $L$ cutoffs are positive at each parameter. For every $y\in K_\eta$ some $\chi_i(y)=1$, since no set contained in $X_P\setminus K_\eta$ can contain $y$.

\item \label{step:select-homotopy}\emph{Perform harmonic replacements within the sweepout class.}
On each fibre we fix the prepared conformal structure. At time $t\in[0,1]$ we start with $F_y$ and perform harmonic replacements in a fixed order, using the concentric disks $t\chi_i(y)B$ for $B\in\mathcal{B}_i(y)$. We omit the disks for which $t\chi_i(y)=0$. The collections used at each $(t,y)$ satisfy \eqref{eqn_budgets} on the original map $F_y$. Lemma \ref{lem_comparison}, step \ref{step:replacement-energy-budget}, keeps the Dirichlet energy on each collection below the replacement threshold as the earlier collections are used.

The varying-radius argument after Lemma \ref{lem_transport} gives continuity in $C^0\cap W^{1,2}$ as the radii tend to zero and as $(t,y)$ varies. The union of the supports of the finitely many collections has compact closure in $\mathcal{R}$. Hence this is an admissible homotopy in the sense of Section \ref{sec:width}. At its endpoint $F'$ the pair $(F',Y)$ still detects $h^k$ by Lemma \ref{lem_width-deformations}.

\item \label{step:select-decrease}\emph{Bound the maximal area by the Dirichlet energy after replacement.}
Write $\Delta_y=E(F_y)-E(F'_y)$. For $y\in K_\eta$, choose $i$ with $\chi_i(y)=1$ as in step \ref{step:select-cover}. At the endpoint we use the original disks in $\mathcal{B}_i(y)$, so Lemma \ref{lem_comparison}, step \ref{step:overlap-iterate}, gives
	\begin{equation*}
	\eta/2<D_{s\mathcal{B}_i(y)}(F_y)\leq\Delta_y+C_{g,L}\sqrt{\Delta_y}.
	\end{equation*}
If $\Delta_y\leq\gamma$, then $\gamma<1$ and the upper bound is at most $(1+C_{g,L})\sqrt{\gamma}=\eta/2$. Thus $\Delta_y>\gamma$ on $K_\eta$. On $Y\setminus K_\eta$ we have $E(F_y)<b-\eta$, and $\Delta_y\geq0$ since harmonic replacement is Dirichlet energy nonincreasing.

For the deformed maps, the singular values $\sigma_1,\sigma_2$ of $dF'_y$ give $\sigma_1\sigma_2\leq(\sigma_1^2+\sigma_2^2)/2$ almost everywhere in the fixed fibre metric. Integration gives $A_g(F'_y)\leq E(F'_y)$. Hence
	\begin{equation*}
	\begin{aligned}
		A_g(F'_y)&\leq E(F_y)-\Delta_y<b+2\delta-\gamma<b-\gamma/2&&(y\in K_\eta),\\
		A_g(F'_y)&\leq E(F_y)-\Delta_y\leq E(F_y)<b-\eta&&(y\in Y\setminus K_\eta).
	\end{aligned}
	\end{equation*}
It follows that
	\begin{equation*}
	\max_{y\in Y} A_g(F'_y)\leq b-\min\{\gamma/2,\eta\}<b.
	\end{equation*}
By step \ref{step:select-homotopy}, the pair $(F',Y)$ is admissible. Its maximal area is therefore at least $b$ by Definition \ref{def:width}, a contradiction.

\item \emph{Select slices from the original families.}
The contradiction in step \ref{step:select-decrease} gives $y\in K_\eta$ with $d(F_y)<\eta$. The original energy and energy--area bounds give \eqref{eqn_select-slice}. To obtain \eqref{eqn_good}, let $\eta_j\downarrow0$ and choose $\delta_j$ as above. By Definition \ref{def:width} we can choose a competitor with maximal area less than $b+\delta_j$. After conformal preparation, choose a slice $u_j$ satisfying \eqref{eqn_select-slice}. Its area satisfies
	\begin{equation*}
	b-\eta_j-\delta_j\leq A_g(u_j)<b+2\delta_j.
	\end{equation*}
Since $\delta_j<\eta_j$, this gives $A_g(u_j)\to b$, while $E(u_j)-A_g(u_j)<\delta_j$ and $d(u_j)<\eta_j$.
\end{enumerate}
\end{proof}

\subsection{Width realisation}\label{sec:width-realisation}

The slices selected in Lemma \ref{lem_select} realise the full width in the limit. After passing to a subsequence, the limiting components and bubble spheres account for all the energy, including energy that concentrates in a pinching collar or moves down a marked cusp. The same subsequence recovers area against every continuous weight on $M$. A uniform positive lower bound for area against a nonnegative continuous weight supported in an open set forces one of the realising surfaces to meet that set.

\begin{proof}[Proof of Theorem \ref{th:real}]
Section \ref{sec:width} gives the width bounds. Let $u_j$ be the slices in \eqref{eqn_good}.

\begin{enumerate}
\item \emph{Test the original slices.}
Lemma \ref{lem_marks} bounds the number, genera and numbers of punctures of the components. Pass to a subsequence on which these are fixed and each component energy converges. Discard the components of vanishing energy, whose total area is $o(1)$. On each retained component we label the punctures and remove further regular points if needed to make the punctured Euler characteristic negative. Removing points preserves the integrals of energy and area. Every conformal disk compactly contained in a punctured component is also a disk in the original regular fibre.

Choose a common threshold $a>0$ below $\e$ and below one eighth of the limiting $\mathcal E=2E$ on every retained component. For all large $j$, each disk collection on a retained component of total $\mathcal E$-energy less than $a$ then satisfies \eqref{eqn_budgets}. Its summed $s$-replacement drop is bounded by $d(u_j)\to0$. This is \eqref{eqn_appendix-initialtest} with $q=s$.

\item \emph{Recover the width and bound the genus.}
The energy--area excess on every component is at most the total excess in \eqref{eqn_good}. Apply Theorem \ref{thm_appendix-energy} to each retained sequence of components and take a common subsequence. Write $w_l:\Sigma_l\to M$ for the nonconstant limits. They are weakly conformal and harmonic, hence closed branched minimal immersions with energy equal to area. Summing the energy identities gives
	\begin{equation*}
	b_{k,P}(g)=\lim_{j\to\infty}E(u_j)=\sum_l E(w_l)=\sum_l A_g(w_l).
	\end{equation*}
The filled normalisation has total genus at most that of the filled original domain, since it is obtained by pinching curves. Every bubble is a sphere. Thus $G_P$ in \eqref{eqn_identity} can be taken to be the bound on total genus of the original fibres in Lemma \ref{lem_marks}.

\item \emph{Recover the distribution of area.}
On the same subsequence, for every continuous $\chi:M\to\mathbb R$,
	\begin{equation}\label{eqn_weighted-realisation}
	\lim_{j\to\infty}\int\chi(u_j)\,d A_g(u_j)=\sum_l\int\chi(w_l)\,d A_g(w_l).
	\end{equation}
Choose compact pieces of the limit charts with total omitted energy less than $\eta>0$. Theorem \ref{thm_appendix-energy} represents them on disjoint regions of the original slices. Strong $W^{1,2}$ convergence gives $L^1$ convergence of the area Jacobians. The weights converge in measure and are uniformly bounded, so they converge in $L^1$ against the fixed limiting area measure. This gives convergence of the weighted integrals on those pieces, as in \cite[Proposition~A.3]{CM}.

The energy identity bounds the energy on the complement of these regions by $\eta+o(1)$, including the components we discarded. The absolute weighted-area error from the omitted regions on the slices and the limits is at most $\|\chi\|_\infty(2\eta+o(1))$. Letting $\eta$ tend to zero proves \eqref{eqn_weighted-realisation}, which passes the local area bound to a realising surface in Proposition \ref{prop:coincide}.
\end{enumerate}
\end{proof}

\section{Coincident widths and generic density}\label{sec:density}

The two identities from Subsection \ref{sec:width-realisation} answer different geometric questions. The full width identity \eqref{eqn_identity} expresses the width as a sum of areas with covering multiplicities. The weighted identity \eqref{eqn_weighted-realisation} preserves a lower bound on the area carried in a prescribed open set.

We first restrict to slices that carry definite area in a ball. These slices retain the previous cup power by Lemma \ref{lem_local-cup}. When consecutive widths coincide, they give a realisation of the common width meeting the ball (Proposition \ref{prop:coincide}). When the metric increases inside the ball, the area gained there can exceed the gap between consecutive widths (Proposition \ref{prop:bump}). For generic density we use such an increase along a metric path. If the realising surfaces avoid the perturbation, the width stays in the countable area spectrum of a single metric, which forces it to be constant.

\subsection{Local area and width increase}

A degree-one collapse supported in a ball tests how much of the sweepout passes through that ball. If every slice in a subfamily has small area there, the first spherical width rules out detection of $h$ on that subfamily. We then use the relative cup-product argument of Liokumovich and Staffa \cite[Lemma~3.3]{LS} to retain the remaining powers on slices with definite local area.

\begin{lemma}[Restriction to slices meeting a ball]\label{lem_local-cup}
Let $(M,g)$ be a closed, connected, oriented Riemannian manifold of dimension $n\geq4$. Let $B\subset M$ be a ball and let $\chi:M\to[0,1]$ be a smooth function with $\chi=1$ on $B$. Let $c:M\to S^n$ be a smooth map of degree one, constant on $M\setminus B$. Suppose that $(F,Y)$ is a competitor with $h^k|_Y\ne0$ for some $2\leq k\leq P$.

Then some subdivision of $Y$ contains a subcomplex $Y_1$ such that
	\begin{equation*}
	h^{k-1}|_{Y_1}\ne0,\qquad I(y):=\int\chi(F_y)\,d A_g(F_y)>\frac{w_1(S^n)}{4L_c^2}\quad(y\in Y_1).
	\end{equation*}
Here $L_c=\operatorname{Lip}_g(c)$ and $w_1(S^n)=\omega_1^2(S^n)$. This bound is uniform over competitors.
\end{lemma}

\begin{proof}
We put $a_0=w_1(S^n)/(2L_c^2)$. By Lemma \ref{lem_width-deformations}, $I$ is continuous, so $\{I<a_0\}$ and $\{I>a_0/2\}$ form an open cover of $Y$. Take an iterated barycentric subdivision of $X_P$ so fine that each closed vertex star of $Y$ lies in one of these sets. We assign each star to one such set and let $Y_0,Y_1$ be the unions of the assigned stars. Their relative interiors cover $Y$.

\begin{enumerate}
\item \label{step:local-cup-vanishes}\emph{The first power vanishes on the low-area subcomplex.}
Lemma \ref{lem_width-deformations} gives a flat-continuous collapsed family with no concentration of mass. The area formula and the fact that $c$ is constant off $B$ give
	\begin{equation*}
	\mathbf M(c_\#T_y^F)\leq L_c^2 I(y)<\tfrac12 w_1(S^n) \qquad(y\in Y_0).
	\end{equation*}
The pullback of $\lambda_{S^n}$ by the collapsed family is $h$. The bound contradicts Lemma \ref{lem_small-mass} at $k=1$ if $h|_{Y_0}\ne0$. Thus $h|_{Y_0}=0$.

\item \label{step:local-cup-retains}\emph{The other subcomplex retains the previous power.}
Write $h$ for its restriction to $Y$. If $h^{k-1}|_{Y_1}=0$, the exact sequences of the two pairs give lifts $\widetilde h\in H^r(Y,Y_0;\mathbb{Z}_2)$ of $h$ and $\widetilde u\in H^{r(k-1)}(Y,Y_1;\mathbb{Z}_2)$ of $h^{k-1}$, with $r=n-2$. The relative cup product \cite[Lemma~3.3]{LS} gives
	\begin{equation*}
	\widetilde h\smile\widetilde u\in H^{rk}(Y,Y_0\cup Y_1;\mathbb{Z}_2)=0.
	\end{equation*}
Its image in absolute cohomology is $h^k$, a contradiction. Thus $h^{k-1}|_{Y_1}\ne0$ and $I>a_0/2$ on $Y_1$. The exponent drops by one because step \ref{step:local-cup-vanishes} gives vanishing of the single factor $h$ on $Y_0$.
\end{enumerate}
\end{proof}

\Needspace{9\baselineskip}
\begin{proposition}[Increase under a conformal perturbation]\label{prop:bump}
Let $g_0$ be a smooth metric on a closed, connected, oriented $n$-manifold with $n\ge4$. Let $\phi\ge0$ be smooth and positive somewhere, and put $g_1=e^\phi g_0$.

Then there is $\beta=\beta(g_0,\phi)>0$, independent of $P$, such that
	\begin{equation}\label{eqn_bump}
	b_{k,P}(g_1)\geq b_{k-1,P}(g_0)+\beta \qquad(2\leq k\leq P).
	\end{equation}
Consequently, for some $P,k$, $b_{k,P}(g_1)>b_{k,P}(g_0)$.
\end{proposition}

\begin{proof}
\leavevmode
\begin{enumerate}
\item \emph{Gain a fixed amount of area on the restricted family.}
Choose a ball $B\Subset\{\phi>c_0\}$ for some $c_0>0$. Apply Lemma \ref{lem_local-cup} in $g_1$ to every competitor $(F,Y)$, with a degree-one collapse $c$ constant off $B$ and a cutoff $\chi$ supported where $\phi\geq c_0$. The restricted pair $(F,Y_1)$ is admissible for $b_{k-1,P}(g_0)$ because the competitor class is metric-independent and step \ref{step:local-cup-retains} of the lemma gives $h^{k-1}|_{Y_1}\ne0$. On $Y_1$ the two-dimensional area scaling gives
	\begin{equation*}
	A_{g_1}(F_y)-A_{g_0}(F_y)=\int(1-e^{-\phi(F_y)})\,d A_{g_1}(F_y)\ge(1-e^{-c_0})I(y)\ge\beta,
	\end{equation*}
where $\beta=(1-e^{-c_0})w_1(S^n)/(4\operatorname{Lip}_{g_1}(c)^2)>0$ is independent of $P$. We take the maximum on $Y_1$ and the infimum over $(F,Y)$ to obtain \eqref{eqn_bump}.

\item \label{step:bump-gap}\emph{Choose a gap smaller than the area gain.}
As in \cite[Lemma~3.3]{LS}, telescoping the consecutive gaps at $g_0$ gives
	\begin{equation*}
	\min_{2\leq k\leq P}\bigl(b_{k,P}(g_0)-b_{k-1,P}(g_0)\bigr)\le\frac{b_{P,P}(g_0)-b_{1,P}(g_0)}{P-1}\le\frac{b_{P,P}(g_0)}{P-1}.
	\end{equation*}
By \eqref{eqn_block} the last bound is $O_{g_0}(P^{-2/n})$. For large $P$ it is smaller than $\beta$. At an index $k$ attaining the minimum, \eqref{eqn_bump} gives $b_{k,P}(g_1)>b_{k,P}(g_0)$.
\end{enumerate}
\end{proof}

\subsection{Coincident widths and two distinct images}

We use the Lusternik--Schnirelmann argument of Marques and Neves \cite[Theorem~6.1]{MN}. When two consecutive widths agree, the restriction in Lemma \ref{lem_local-cup} still gives a minimising sequence for the common value. The weighted area identity carries the lower bound in the prescribed open set to a realising component.

\begin{proposition}[Coincident widths]\label{prop:coincide}
Let $(N,\hat g)$ be a closed, connected, oriented Riemannian manifold of dimension $n\ge4$. Suppose that $b_{k,P}(\hat g)=b_{k-1,P}(\hat g)=b$ for some $P$ and some $2\leq k\leq P$.

Then for every nonempty open set $U\subset N$ there is a realisation of $b$ as in \eqref{eqn_identity} with a component whose image meets $U$. Consequently the images of the closed branched minimal immersions occurring in realisations of $b$ have dense union in $N$, and infinitely many of them are geometrically distinct.
\end{proposition}

\begin{proof}
We fix a ball $B\Subset U$ and a smooth cutoff $0\le\chi\le1$ supported in $U$ and equal to one on $B$.

\begin{enumerate}
\item \label{step:coincide-restrict}\emph{Restrict at the common width.}
Let $(F_j,Y_j)$ minimise $b_{k,P}(\hat g)$ in the limit. Lemma \ref{lem_local-cup} gives $Z_j\subset Y_j$ and $a>0$ independent of $j$ with
	\begin{equation*}
	\begin{aligned}
		h^{k-1}|_{Z_j}&\ne0,\qquad \int\chi(F_{j,y})\,d A_{\hat g}(F_{j,y})\geq a\quad(y\in Z_j),\\
		b=b_{k-1,P}(\hat g)&\le\max_{y\in Z_j}A_{\hat g}(F_{j,y})\le\max_{y\in Y_j}A_{\hat g}(F_{j,y})\longrightarrow b.
	\end{aligned}
	\end{equation*}
The first inequality in the second line is the width lower bound for the restricted pair. Equality of the widths therefore makes this pair a minimising sequence for $b_{k-1,P}(\hat g)$.

\item \emph{Select slices within the restriction.}
We take $\eta_i\downarrow0$ and choose $0<\delta_i\leq\eta_i$ as in Lemma \ref{lem_select}. From the minimising sequence in step \ref{step:coincide-restrict}, choose $j_i$ with
	\begin{equation*}
	\max_{y\in Y_{j_i}}A_{\hat g}(F_{j_i,y})<b+\delta_i.
	\end{equation*}
We prepare the conformal structures by Lemma \ref{lem_prep} and apply Lemma \ref{lem_select} to $(F_{j_i},Z_{j_i})$. The selected slices $u_i$ satisfy \eqref{eqn_good} and carry $\chi$-weighted area at least $a$ because their parameters belong to $Z_{j_i}$.

\item \label{step:coincide-weighted}\emph{Pass the local area to a realising surface.}
We apply the width realisation in Subsection \ref{sec:width-realisation} to these slices. The full width identity \eqref{eqn_identity} gives their total limiting area, and the weighted identity \eqref{eqn_weighted-realisation} preserves the lower bound in $U$ on the same subsequence.
	\begin{equation*}
	\begin{aligned}
		b&=\sum_l\operatorname{Area}_{\hat g}(w_l),\\
		a&\le\lim_i\int\chi(u_i)\,d A_{\hat g}(u_i)=\sum_l\int\chi(w_l)\,d A_{\hat g}(w_l).
	\end{aligned}
	\end{equation*}
Since $\chi$ is supported in $U$, at least one component meets $U$.
\end{enumerate}
Since $U$ was arbitrary, the union of realising images is dense. A finite union of such images is compact and has zero $n$-dimensional volume, so the images must include infinitely many geometrically distinct ones.
\end{proof}

\begin{lemma}[Prime parametrisations and area]\label{lem_prime-image-area}
Let $w$ be a closed connected branched minimal parametrisation with image $S_i$ and let $A_i=\mathcal H_g^2(S_i)$. Then $w$ factors through a prime parametrisation $f$ of the same image, whose domain may be nonorientable. If the covering degree is $d$, then $\operatorname{Area}_g(w)=dA_i$. The regular points $x$ with $f^{-1}(f(x))=\{x\}$ form an open dense subset of the domain of $f$.
\end{lemma}

\begin{proof}
\leavevmode
\begin{enumerate}
\item \emph{Factor the parametrisation.}
We call a parametrisation prime if every conformal branched covering through which it factors has degree one. We allow changes of local orientation. Every closed branched minimal parametrisation factors through a finite conformal branched cover of a prime parametrisation, allowing a nonorientable quotient \cite{GOR}, \cite[Theorem~1.1 and \S\S~1.1, 4.3]{Sagman}. Let $f$ denote this factor. The area formula for the covering gives $\operatorname{Area}_g(w)=d\operatorname{Area}_g(f)$. To identify $\operatorname{Area}_g(f)$ with $A_i$ we must control the set where distinct local sheets meet.

\item \emph{Show that sheet coincidences have zero area.}
Two disjoint regular patches of a prime map cannot have a common open sheet, since the local change of parametrisation would be conformal or anticonformal and give a covering factor by the same factorisation theorem. Suppose their coincidence set has positive two-dimensional measure. We take a point of density one of that set. The tangent planes of the sheets agree there, since otherwise the coincidence set lies near that point in a $C^1$ curve. We write both sheets as graphs over this plane in normal coordinates. The difference of the graph functions vanishes on a set of density one at the point, so all its derivatives vanish there. Indeed, a smooth function whose lowest-order nonzero Taylor polynomial has degree $m$ is nonzero on a set of positive density at the point.

Subtracting the two minimal surface systems shows that the difference satisfies a linear elliptic system whose principal part is a scalar second-order operator acting diagonally. Strong unique continuation \cite{Aronszajn} makes the two sheets agree on an open set, a contradiction.

\item \emph{Apply the area formula.}
We take a countable basis of embedded patches on the regular domain of $f$. Two disjoint basis patches separate any two distinct regular preimages. The image points with several preimages therefore form a set of zero two-dimensional measure, after including the finitely many branch values. The area formula now gives $\operatorname{Area}_g(f)=A_i$.

It also follows that regular points with unique preimage are dense on the domain, since every open regular patch has positive image area. At any such point a smaller embedded patch has a target neighbourhood disjoint from the image of the complement of the original patch, by compactness. Thus the regular injective points are open as well.
\end{enumerate}
\end{proof}

\begin{proof}[Proof of Theorem \ref{th:existence}]
\leavevmode
\begin{enumerate}
\item \emph{Realise a positive width on an oriented target.}
We work on a connected component. Let $\pi:(N,\hat g)\to(M,g)$ be the identity when $M$ is orientable and its orientation double cover with the pullback metric otherwise. The positive width $b_{1,1}(\hat g)$ gives a nonconstant realising map. Composing with the local isometry $\pi$ preserves weak conformality, harmonicity and parametrised area, and hence gives one closed branched minimal image in $M$. For a map from a nonorientable surface we read the equations on its orientation double cover, which preserves the image.

\item \emph{Use the full width identity to count possible values.}
We follow the counting argument of Marques and Neves \cite[\S~7]{MN}. Suppose $(M,g)$ has only finitely many images $S_1,\ldots,S_m$, with all ratios of their areas $A_i=\mathcal H_g^2(S_i)>0$ rational. This includes the case of a single image. The $A_i$ are positive integer multiples of a common $a_0>0$.

Every connected realising component upstairs projects to a parametrisation of some $S_i$, so its area is a positive integer multiple of $A_i$ by Lemma \ref{lem_prime-image-area}. The full width identity \eqref{eqn_identity} counts all of these contributions. It puts all $P$ widths on $(N,\hat g)$ in $a_0\mathbb N$. By \eqref{eqn_block} their upper bound $C_{\hat g}P^{(n-2)/n}$ is smaller than $Pa_0$ for large $P$. Monotonicity then forces two consecutive widths to coincide.

\item \emph{Localise a component at the repeated width.}
The compact set $\pi^{-1}(S_1\cup\cdots\cup S_m)$ has zero $n$-dimensional volume, so some ball $U\subset N$ misses it. Apply Proposition \ref{prop:coincide} at the repeated width. Step \ref{step:coincide-weighted} of that proof gives a realising component meeting $U$. Its projection meets $M\setminus(S_1\cup\cdots\cup S_m)$, a contradiction.
\end{enumerate}
\end{proof}

\noindent\emph{Remark.} With two images of areas $A,B$ in irrational ratio, the sums $mA+qB$ for nonnegative integers $m,q$ are distinct. Their number below $L$ grows quadratically in $L$, by counting lattice points in the triangle $mA+qB<L$. Even in dimension four, where $b_{P,P}(g)=O(\sqrt P)$, the growth bound alone therefore leaves room for $P$ distinct widths.

\subsection{Generic regularity in a prescribed conformal class}

Fix a smooth ambient metric $g_\ast$ and write $g_\rho=e^{2\rho}g_\ast$. We use the space $\mathcal C(g_\ast)=\{g_\rho:\rho\in C^\infty(M)\}$ with the topology of $C^\infty(M)$ in the coordinate $\rho$. To make the existence of a minimal surface meeting a ball an open condition in this class, we need a prime immersion that persists under conformal perturbation. Proposition \ref{prop:exclude-branch} excludes branch points within the class. Lemma \ref{lem_smooth-metrics} gives nondegeneracy for continuation and self-transversality for the description of the images. The prime factor determines whether a realising map meets the ball, and the original map keeps the multiplicities and genus bound used in the area-spectrum argument.

\begin{proposition}[Branch exclusion in a conformal class]\label{prop:exclude-branch}
Let $M^n$ be closed, with $n\ge4$, and let $g_\ast$ be a smooth metric on $M$.

Then there is a comeagre set of $\rho\in C^\infty(M)$ for which every closed prime conformal harmonic map into $(M,g_\rho)$ is an immersion, allowing nonorientable domains.
\end{proposition}

\begin{proof}
Fix a smooth factor $\rho_0$, set $g=g_{\rho_0}$ and let $f:(S,\gamma)\to(M,g)$ be a prime conformal harmonic map with branch points $p_1,\ldots,p_a$ of orders $m_1,\ldots,m_a$. We regard the labelled branch points as marked points of the domain. Put $b=\sum_i m_i>0$. We seek local equations satisfied by all nearby solutions with these branch orders, whose projection to conformal factors has index smaller than the dimension of the conformal automorphism orbit. The orbit lies in the kernel of the projection, so the index bound makes each genuine branched solution a critical point.

\emph{Energy equations on an orientable domain.}
Suppose that $S$ is orientable.

\begin{enumerate}
\item \emph{Critical points and the Hessian.}
We write $\gamma_\sigma$ for a smooth local slice of conformal structures through $\gamma=\gamma_{\sigma_0}$, and $G$ for the identity component of the conformal automorphism group of the domain at $\sigma_0$. We choose integers $s>\max_i m_i+12$ and $k>s+12$. The variables are an $H^s$ map $u$, a Teichm\"uller parameter $\sigma$ and a scalar factor $\rho\in C^k(M)$ near $\rho_0$. We write $F$ for the derivative in $(u,\sigma)$ of the energy
	\begin{equation*}
	E(u,\sigma,\rho)=\tfrac12\int_S |du|^2_{\gamma_\sigma,g_\rho}\mathrm d\operatorname{vol}_{\gamma_\sigma}.
	\end{equation*}
In a smooth map chart with fixed inner products at the centre, the $H^{s-2}$ component of $F$ is the harmonic map equation up to an invertible change of bundle coordinates. Infinitesimal variations of the conformal structure are represented by Beltrami differentials, that is, $(0,1)$-forms with values in $T^{1,0}S$. Infinitesimal changes of coordinates give the exact differentials $\bar\partial V^{1,0}$. Modulo these, every variation has a unique harmonic representative, characterised by $\bar\partial^*\mu=0$ for the chosen domain metric. We choose the slice with tangent space given by these representatives. At a harmonic map the Teichm\"uller component of $F$ pairs the holomorphic Hopf differential with all these representatives. The integration pairing between holomorphic quadratic differentials and harmonic Beltrami differentials is nondegenerate (taking its real part for real variations). Hence $F=0$ characterises the conformal harmonic maps.

The Hessian $L=D_{(u,\sigma)}F$ at the centre is formally self-adjoint for the fixed pairings. Its map block $L_f$ has scalar Laplace principal symbol. The other blocks are finite dimensional or finite rank with smooth coefficients, so $L$ is Fredholm of index zero.

\item \emph{Differentiability in the maps, factors and marked points.}
For Claim \ref{clm:branch-sard} we use $C^8$ equations. The map $\rho\mapsto g_\rho$ is smooth in $C^k$ by the Banach algebra property of $C^k(M)$. In local coordinates the tension uses at most two spatial derivatives of $u$ and the Christoffel symbols of $g_\rho$ composed with $u$. The $H^{s-2}$ product estimate on the surface applies since $s-2>1$. Eight differentiations of these compositions followed by at most $s-2$ spatial derivatives require at most $1+8+(s-2)$ derivatives of the metric, available since $k>s+12$. The Sobolev chain and product rules give continuous derivatives through order eight into $H^{s-2}$, also when a metric variation replaces a coefficient. The energy derivatives in the finite-dimensional slice involve only first spatial derivatives of $u$ and smooth slice coefficients.

For the moving marked points, $H^s$ embeds continuously into $C^{m_i+8}$ since $s>m_i+12$. Thus $(u,q)\mapsto\partial_z^j u(q)$ is $C^8$ for $j\leq m_i$, including evaluation in a moving point $q$. The implicitly defined marked points and the projected equations below have this same regularity.
\end{enumerate}

\emph{Tangential fields and branch conditions.}
A tangential Jacobi field can arise from a meromorphic domain field whose pole is cancelled by the zero of $df$. The cuspidal cubic in Example \ref{ex:cuspidal-cubic} exhibits such a direction. We count its possible principal parts before imposing the normal branch conditions.

\begin{claim}[Tangential Jacobi fields]\label{clm:branch-kernel}
Let $K_T$ be the space of pairs $(Y,\dot\sigma)\in\ker L$ for which $Y$ is tangent on the regular set.

Then modulo infinitesimal conformal automorphisms, such a pair is determined by at most $m_i$ complex pole coefficients at each $p_i$. In particular,
	\begin{equation}\label{eqn_tangential-dimension}
	\dim_{\mathbb{R}} K_T\leq \dim G+2b.
	\end{equation}
\end{claim}

\begin{proof}[Proof of Claim \ref{clm:branch-kernel}]
\leavevmode
\begin{enumerate}
\item \emph{Extend the tangent plane over the branch.}
We take $(Y,\dot\sigma)\in K_T$. The pair is smooth by elliptic regularity. In an isothermal coordinate centred at $p_i$, the equation $D_{\bar z}f_z=0$ gives
	\begin{equation*}
	f_z= z^{m_i}A_i(z), \qquad A_i(0)\ne0,\qquad \langle A_i,A_i\rangle_g=0.
	\end{equation*}
In a local holomorphic frame for the $(0,1)$ part of the pullback connection, the components of $f_z$ are holomorphic. Their common zeros are isolated of finite order, and factoring out $z^{m_i}$ gives the smooth field $A_i$. The real and imaginary parts of $A_i$ span a smooth extension of the tangent plane through $p_i$, and $\lvert df\rvert$ is comparable to $\lvert z\rvert^{m_i}$.

\item \label{step:linearised-conformality}\emph{Linearise conformality on the regular set.}
We write $Y=df(V)$. A pair in $\ker L$ satisfies linearised conformality. In fact the identity $\partial_{\bar z}\langle f_z,f_z\rangle=2\langle D_{\bar z}f_z,f_z\rangle$, differentiated along the pair in coordinates conformal for the varying structure, shows that its Hopf variation is holomorphic. The term from varying the holomorphic structure acts on the zero Hopf differential. The linearised Teichm\"uller equation annihilates all pairings of this variation with the harmonic representatives of infinitesimal conformal changes introduced above. Nondegeneracy of the pairing forces the Hopf variation to vanish.

Differentiating $f^*g=\lambda\gamma$ on the regular set yields the trace-free equation and its Beltrami form
	\begin{equation*}
	(\mathcal L_V\gamma-\dot\gamma)^0=0,\qquad \bar\partial V^{1,0}=\mu(\dot\sigma),
	\end{equation*}
where $\mu$ represents the infinitesimal change of conformal structure.

\item \emph{Count the principal parts.}
Near $p_i$ we have $V=O(\lvert z\rvert^{-m_i})$. We subtract a smooth local $\bar\partial$-primitive of $\mu(\dot\sigma)$ that depends linearly on $\dot\sigma$. The difference is holomorphic off $p_i$ with a pole of order at most $m_i$. Taking its principal parts gives a real linear map from $K_T$ to $\bigoplus_i\mathbb{C}^{m_i}$. In its kernel $V$ extends smoothly across every marked point. Then $\mu(\dot\sigma)$ is globally $\bar\partial$-exact and hence represents zero in the slice. The remaining $V$ is an infinitesimal conformal automorphism. This proves \eqref{eqn_tangential-dimension}.
\end{enumerate}
\end{proof}

\begin{claim}[Normal derivatives at moving branch points]\label{clm:branch-marks}
Let $f$ be the central map with the prescribed branch profile.

Then we can choose disjoint coordinate disks about its marked points and define the marked points $q_i(u)$ as $C^8$ functions of $u$. The projected equations near the centre hold for every nearby conformal harmonic map of this profile with branch points in the chosen disks. At the centre the fixed-metric derivative of these equations is Fredholm of index $\dim K_T-2(n-2)b$.
\end{claim}

\begin{proof}[Proof of Claim \ref{clm:branch-marks}]
\leavevmode
\begin{enumerate}
\item \emph{Solve for the moving marked points.}
We choose disjoint coordinate disks as above and real target coordinates orthonormal at each $f(p_i)$. Write $T_i$ for the extended plane at $p_i$ and $N_i$ for the fixed projection onto its orthogonal complement in these coordinates. We choose a real covector $ l_i$ such that $ l_i(A_i(0))\ne0$. For $u$ close to $f$ we define $q_i(u)$ near $p_i$ by
	\begin{equation*}
	l_i\big(\partial_z^{m_i} u(q_i(u))\big)= 0.
	\end{equation*}
At $f$ the derivative of this complex equation in the marked point is multiplication by $m_i! l_i(A_i(0))$. The implicit function theorem gives a unique $q_i(u)$ in a smaller disk. At a genuine branch of order $m_i$ all positive-order real derivatives through order $m_i$ vanish, in any smooth coordinates. Thus a genuine solution of the prescribed profile with branch points in these disks has marked points $q_i(u)$, also when its conformal structure varies.

\item \emph{Impose the normal equations and compute the index.}
We project off $K_T$ to allow for the tangential fields counted in \eqref{eqn_tangential-dimension}. To compensate for these directions we impose vanishing of the normal derivatives at the moving marked points. With $P$ the orthogonal projection off $K_T$ for the fixed pairings defining $F$, the equations are
	\begin{equation}\label{eqn_normal-tests}
	PF= 0,\qquad N_i\partial_z^j u(q_i(u))= 0 \qquad(1\leq j\leq m_i,\ 1\leq i\leq a).
	\end{equation}
They hold at every such genuine solution. At the centre the $q_i$-variation makes no contribution to the normal equations. For $j<m_i$ the requisite derivatives vanish. For $j=m_i$ the only surviving coefficient is $m_i!A_i(0)$, which lies in $T_i\otimes\mathbb{C}$. This gives $2(n-2)b$ real equations. With $\rho$ fixed the derivative of \eqref{eqn_normal-tests} is Fredholm of index $\dim K_T-2(n-2)b$, since projection adds $\dim K_T$ to the index of $L$ and the added target is finite dimensional.
\end{enumerate}
\end{proof}

\emph{Independence of the equations.}
To obtain a local solution manifold with this index, we need surjectivity in all variables. A functional annihilating the derivative has a field component and multipliers for the normal jet tests. Metric variations on isolated sheets force the field to be tangent. The following claim rules out nonzero jet multipliers for such a field.

\begin{claim}[Vanishing of the normal jet multipliers]\label{clm:branch-symbol}
Let $Y$ be a distributional field tangent on the punctured part of an isothermal disk about a marked point. Suppose $L_fY$ is the sum of a smooth field and the adjoint sources of the normal jet tests in \eqref{eqn_normal-tests}. Then all the jet multipliers at that marked point vanish.
\end{claim}

\begin{proof}[Proof of Claim \ref{clm:branch-symbol}]
\leavevmode
\begin{enumerate}
\item \emph{Identify the leading point source.}
Suppose the highest nonzero multiplier at this marked point has order $j\ge1$. In the chosen coordinates its principal term in $L_fY$ is $H_j(\partial)\delta_0$, up to sign, where $H_j$ is a nonzero homogeneous harmonic polynomial with coefficients in $T_i^\perp$. Indeed the real and imaginary symbols of $\partial_z^j$ are, up to constants, the real and imaginary parts of $(\xi_1-i\xi_2)^j$, and are linearly independent for $j\ge1$. Derivatives falling on smooth frame or density factors have lower order. All other singular terms at this marked point are derivatives of $\delta_0$ of order at most $j-1$.

\item \emph{Use tangency to constrain the normal source.}
Let $N(z)$ be the smooth orthogonal projection onto the normal complement of the extended plane. For $0<\e<1$, elliptic regularity in two dimensions gives $Y\in H^{1-j-\e}_{\rm loc}$ because $\partial^j\delta_0\in H^{-1-j-\e}_{\rm loc}$. The distribution $NY$ is supported at the marked point. By the structure theorem for point-supported distributions it is a finite sum of derivatives of $\delta_0$. A nonzero term of highest order $d$ requires Sobolev exponent strictly less than $-1-d$, by the Fourier transform. Thus $NY$ has order at most $j-2$, and is zero if $j=1$.

\item \emph{Compare the highest-order symbols.}
The commutator $[L_f,N]$ has order at most one since the principal symbol of $L_f$ is scalar. Hence $[L_f,N]Y\in H^{-j-\e}_{\rm loc}$, which contains every lower-order point source above and no nonzero point source of order $j$. We compare the terms of order $j$ in $L_f(NY)=N L_fY+[L_f,N]Y$. In the isothermal coordinate the principal symbol of $L_f$ at the marked point is a nonzero scalar times $\lvert\xi\rvert^2 I$, and $N(0)H_j=H_j$. It follows that
	\begin{equation*}
	H_j(\xi)= \lvert\xi\rvert^2 Q_{j-2}(\xi)
	\end{equation*}
for a homogeneous vector polynomial $Q_{j-2}$, interpreted as zero for $j=1$. A harmonic homogeneous polynomial of degree $j$ on the unit circle has only frequencies $\pm j$, whereas $Q_{j-2}$ has frequencies of modulus at most $j-2$. This contradicts $H_j\ne0$. Thus there is no such multiplier at the marked point.
\end{enumerate}
\end{proof}

\begin{claim}[Surjectivity of the projected equations]\label{clm:branch-submersion}
Let $f$ be the central map of Claim \ref{clm:branch-marks} with projected equations \eqref{eqn_normal-tests}.

Then the derivative of these equations in the map, domain conformal structure and ambient conformal factor is a split surjection at the centre. The zero set is locally a Banach manifold, and its projection to $C^k(M)$ is Fredholm of index $I=\dim K_T-2(n-2)b$.
\end{claim}

\begin{proof}[Proof of Claim \ref{clm:branch-submersion}]
\leavevmode
\begin{enumerate}
\item \label{step:branch-isolated-sheet}\emph{Test the cokernel field on isolated sheets.}
We consider a continuous functional annihilating the derivative of \eqref{eqn_normal-tests} in all variables and pull its first component back by $P$ to obtain a pair $(Y,\eta)$, with $Y$ a distributional field and $\eta$ a Teichm\"uller covector, which annihilates $K_T$. The remaining components are the real and imaginary normal derivative multipliers.

Testing the map variable gives the distributional equation for $L_fY$ with a smooth term from $\eta$ and derivatives of point masses at the marked points. Elliptic regularity makes $Y$ smooth away from the marked points.

By Lemma \ref{lem_prime-image-area}, the regular injective points of $f$ form an open dense set. At any such point we choose a target neighbourhood meeting only its embedded local sheet.

We vary $\rho$ by $\rho_0+t\phi$, so the metric derivative is $2\phi g$. In tubular coordinates $(x,\nu)$ on this sheet, take $\phi(x,\nu)=\langle W(x),\nu\rangle_g$ times a smooth cutoff equal to one along the support of the compactly supported normal field $W$. This gives $\phi\circ f=0$ and $d\phi|_{N_f}=\langle W,\cdot\rangle_g$ along the patch. Thus the mixed Teichm\"uller derivative vanishes. The derivative of the energy in the $\phi$ direction is $\int_S(\phi\circ u)|du|^2\,dA_{\gamma_\sigma}$. Since $\phi\circ f=0$, differentiating in the map direction and pairing with $Y$ gives
	\begin{equation*}
	\int_S \lvert df\rvert^2\,d\phi(Y)\,d A_\gamma= 0.
	\end{equation*}
The source support of the variation avoids the marked points. Hence $Y$ is tangent on this patch and, by density and continuity, on the entire regular set.

\item \emph{Eliminate the jet multipliers and the remaining pair.}
Claim \ref{clm:branch-symbol} now gives vanishing of all the normal multipliers. We are left with $L^*(Y,\eta)=0$. By elliptic regularity and self-adjointness this is a smooth pair in $\ker L$. It belongs to $K_T$ by tangency and annihilates $K_T$, hence vanishes.

\item \emph{Obtain a Fredholm projection to conformal factors.}
Write $A$ for the fixed-factor derivative of \eqref{eqn_normal-tests} in $(u,\sigma)$ and $B$ for its derivative in $\rho$. The range of $A$ is closed with finite codimension. The preceding argument shows that the images of smooth $\phi$ under $B$ span the cokernel of $A$. Choose finitely many such functions that map to a basis. Their span, together with a closed complement of $\ker A$ in the $(u,\sigma)$ variables, gives a bounded right inverse of $(A,B)$.

The implicit function theorem gives a local Banach manifold of zeros with tangent space $\{(v,\phi):Av+B\phi=0\}$ at the centre. For the projection $\pi$ to $\rho$, the kernel of $D\pi$ is $\ker A$, and its range is the kernel of the surjective map $\phi\mapsto [B\phi]\in\operatorname{coker}A$. Thus $D\pi$ has the index of $A$. The same description applies in a smaller neighbourhood by openness of the Fredholm and split surjection conditions, with the index computed in Claim \ref{clm:branch-marks}.
\end{enumerate}
\end{proof}

\emph{Criticality at a genuine branched solution.}

By Claims \ref{clm:branch-kernel} and \ref{clm:branch-submersion},
	\begin{equation*}
	I= \dim K_T-2(n-2)b \leq \dim G-2(n-3)b.
	\end{equation*}

At a nearby genuine solution, conformal reparametrisation gives a local orbit in the fibre of $\pi$ over the fixed factor, keeping the marked points in their disks. The orbit has dimension $\dim G$. Immersion on an open set gives a stabiliser with zero Lie algebra, and the dimension of the conformal automorphism group is constant over the Teichm\"uller space of the domain. Since $b>0$ and $n\ge4$, the kernel of the metric projection has dimension greater than its index. Each genuine branched solution in the chart is therefore critical for the metric projection.

\emph{Nonorientable domains.}
On the orientation cover each branch has two lifts. Their Laurent coefficients and normal jets are conjugate, so each downstairs branch contributes one set of conditions. We prove surjectivity using metric variations on an isolated sheet of the downstairs map, where the two lifted contributions are linked by the deck involution.

\begin{claim}[Branch conditions on a nonorientable domain]\label{clm:branch-descent}
Let $S$ be nonorientable and let $G_S$ be the identity component of its conformal automorphism group.

Then in the variables descending to $S$ the tangential kernel has dimension at most $\dim G_S+2b$, and each downstairs marked point of order $m_i$ imposes $2(n-2)m_i$ real normal derivative conditions.
\end{claim}

\begin{proof}[Proof of Claim \ref{clm:branch-descent}]
\leavevmode
\begin{enumerate}
\item \emph{Restrict the equations to descending variables.}
Let $\pi_S:\widetilde S\to S$ be the orientation cover with deck involution $\iota$. We lift the conformal structure and write $\tilde f=f\circ\pi_S$. Then $\iota$ is fixed-point-free and antiholomorphic. Maps and variations on $S$ identify with the invariant maps and fields upstairs. On complex tensors we use the real involution given by pullback and conjugation whenever pullback interchanges types. We use invariant inner products and map charts, so that averaging with the involution projects onto the descending variables. The downstairs energy is half the upstairs energy. In particular the two lifts of a local variation contribute with the same sign.

To choose the conformal slice, we take an invariant representative of the lifted conformal metric and use harmonic Beltrami differentials. The decomposition of a tangent to the space of conformal structures into a harmonic Beltrami differential and $\bar\partial V^{1,0}$ commutes with $\iota$ by uniqueness of the harmonic projection. For an invariant tangent we average the vector field to make it invariant, and choose it uniquely perpendicular to the conformal vector fields. Small invariant harmonic Beltrami coefficients give invariant conformal structures.

For $D V=(\mathcal L_V\tilde\gamma)^0$ in the invariant representative $\tilde\gamma$, the gauge equation uses $D^*D$ on the orthogonal complement of $\ker D$. Its inverse commutes with $\iota$. In the local slice theorem the coordinate change on this complement is unique, so for invariant input it commutes with $\iota$ and descends. Thus the tangent space of the downstairs slice is exactly the invariant real part of the upstairs slice.

The real Hopf--Beltrami pairing restricts nondegenerately. For an invariant quadratic differential its pairing with any Beltrami differential equals its pairing with the average. Thus the restricted equations detect conformality, and the kernel satisfies linearised conformality. The restricted Hessian has the same scalar elliptic principal symbol in each lifted disk. Including the finite-dimensional slice block, it is self-adjoint and Fredholm of index zero downstairs, since its kernel and cokernel identify by elliptic regularity.

\item \emph{Count the paired principal parts.}
Write $K_T$ for the tangential kernel in the descending variables. Above $p_i$ we choose disjoint disks $D_i^+,D_i^-=\iota D_i^+$ with coordinates related by $z_-\circ\iota=\overline{z_+}$. For a tangential pair the lifted real field $V$ defined by $\tilde Y=d\tilde f(V)$ on the regular set is invariant. We choose the local $\bar\partial$-primitive on $D_i^+$ and its conjugate on $D_i^-$. The pole coefficients of $V^{1,0}$ on the two disks are conjugate, so the principal parts at this pair of lifts contribute at most $m_i$ complex coefficients.

If they vanish at every marked point, $V$ extends as an invariant smooth field. Its $\bar\partial$ is exact in the descending variables, so the slice component vanishes and $V$ generates a downstairs conformal automorphism. This gives $\dim_{\mathbb{R}}K_T\le\dim G_S+2b$.

\item \emph{Impose one set of normal conditions for each pair.}
We solve for the moving marked point on $D_i^+$ by the scalar implicit equation of Claim \ref{clm:branch-marks}. Equivariance determines the other marked point as its $\iota$-image. We take the real covector and normal projection on the second disk to be those on the first in the same target coordinates. The normal jets on $D_i^-$ are then conjugate to those on $D_i^+$. We impose one set of $2(n-2)m_i$ real equations, on $D_i^+$ alone, and project the descending Euler--Lagrange equation off $K_T$.
\end{enumerate}
\end{proof}

\begin{claim}[The metric projection on a nonorientable domain]
Let $S$ be nonorientable and use the descending equations of Claim \ref{clm:branch-descent} with $\rho\in C^k(M)$.

Then these equations are submersive at the centre. Their local projection to conformal factors has index at most $\dim G_S-2(n-3)b$, and every genuine solution of the prescribed profile in its chart is critical.
\end{claim}

\begin{proof}
\leavevmode
\begin{enumerate}
\item \emph{Test the descending cokernel.}
Let a real functional annihilate the derivative in the descending variables. In the isolated-sheet test of Claim \ref{clm:branch-submersion}, step \ref{step:branch-isolated-sheet}, we use a regular injective point of the downstairs prime map. We use the same scalar variation $\rho_0+t\phi$, supported near the isolated sheet. Its mixed energy pairings on the two lifted patches are equal by invariance under the deck involution. Arbitrary normal differentials of $\phi$ therefore force the descending field $Y$ to be tangent there. Density gives tangency on the entire regular set.

At a marked point any smooth map variation supported in $D_i^+$ extends to an invariant variation by reflection on $D_i^-$ and zero elsewhere. Testing with these variations gives the same distributional equation on $D_i^+$ as in the orientable case, since the downstairs pairing is half the upstairs integral and each jet is imposed only once. Claim \ref{clm:branch-symbol} applies on $D_i^+$ and eliminates every normal multiplier there.

With the multipliers gone, the restricted adjoint equation makes the pair smooth, tangential and orthogonal to $K_T$. It must vanish. As in Claim \ref{clm:branch-submersion}, smooth conformal factors span the cokernel of the fixed-factor derivative. This gives a split surjection and a Fredholm projection to $C^k(M)$ of index at most $\dim G_S-2(n-3)b$.

\item \emph{Compare the index with the automorphism orbit.}
At each genuine solution the metric fibre contains the orbit of the downstairs conformal automorphisms. Its stabiliser has zero Lie algebra because $df$ is injective on the regular set. The orbit dimension is locally constant for fixed nonorientable surface type. It is three for the projective plane by round uniformisation, one for the Klein bottle since on its flat torus cover the linear part of the deck involution is a reflection fixing one translation direction, and zero when the cover has genus at least two. The orbit gives $\dim G_S$ independent kernel vectors. Since $b>0$ and $n\ge4$, this exceeds the index. Every genuine solution of the prescribed profile is thus a critical point of the metric projection, also for a nonorientable domain.
\end{enumerate}
\end{proof}

\emph{Critical values among smooth conformal factors.}
To obtain a category statement in the smooth topology, we take finite-dimensional slices in the target $C^k(M)$ spanned by smooth functions.

\begin{claim}[Critical values in the smooth topology]\label{clm:branch-sard}
Let $\pi$ be a $C^8$ Fredholm map of index $I\leq6$ from a second-countable Banach manifold to an open subset of $C^k(M)$.

Then its critical values in $C^\infty(M)$ form a meagre set in the smooth topology.
\end{claim}

\begin{proof}[Proof of Claim \ref{clm:branch-sard}]
\leavevmode
\begin{enumerate}
\item \emph{Reduce to finite dimensions.}
At a point of the domain let $B'$ be the range of $D\pi$. The images of smooth functions are dense in the finite-dimensional quotient $C^k(M)/B'$, so they span it. Lifting a basis gives a complement $H\subset C^\infty(M)$ and the splitting $C^k(M)=B'\oplus H$. The $B'$-component of $\pi$ is a submersion. The implicit function theorem gives local coordinates in which
	\begin{equation*}
	\pi(y,z)= y+\psi(y,z), \qquad \psi(y,z)\in H,\quad z\in\mathbb{R}^{\dim H+I},
	\end{equation*}
up to translation in the target. Surjectivity of $D\pi$ is equivalent to surjectivity of $D_z\psi$. On a product of closed balls contained in this chart the critical values form a closed set in the target. In fact convergence of values gives convergence of the $y$-coordinates, and the closed $z$-ball is compact. The limiting point in the product is critical because the nonsurjectivity of $D_z\psi$ is a closed condition.

\item \emph{Apply Sard in smooth factor directions.}
At a smooth critical value in this set we hold $y$ fixed and add arbitrarily small functions in $H$. Sard's theorem for $z\mapsto\psi(y,z)$ gives values avoiding the critical image of this slice, since its differentiability is $C^8$ and the dimension difference is $I\le6$. These perturbations are arbitrarily small in $C^\infty(M)$ because $H$ is finite dimensional and spanned by smooth functions. The critical values of the product thus meet $C^\infty(M)$ in a closed set with empty interior. Second countability gives countably many charts and a countable cover by such products in each chart. This proves meagreness in $C^\infty(M)$.
\end{enumerate}
\end{proof}

\emph{Count the local exceptional sets.}
For each fixed surface and profile, the genuine smooth marked solutions lie in the second-countable product of the Sobolev map space, the conformal slice, $C^k(M)$ and the configuration space of the marked points. We take a countable subcover by the neighbourhoods constructed above. The closed surface types and finite profiles are countable, and the domain conformal structures have a countable atlas. The projection has index at most six in every chart. Claim \ref{clm:branch-sard} therefore makes the set of smooth factors admitting a prime branched map meagre.
\end{proof}

\begin{example}[The cuspidal cubic]\label{ex:cuspidal-cubic}
A tangential Jacobi field annihilating the target-metric variations need not be induced by a smooth infinitesimal conformal automorphism when the map has branch points. Consider the following family of holomorphic maps to $\mathbb{CP}^2$ with its Fubini--Study metric:
	\begin{equation*}
	f_t([s:u])= [s^3:su^2+2ts^3:u^3+3ts^2u], \qquad t\in\mathbb{R}.
	\end{equation*}
The three entries have no common zero. In the affine coordinate $z=u/s$, the map is $(z^2+2t,z^3+3tz)$. The central map $f_0$ is injective. Away from the cusp its affine image determines $z$ by the ratio of its coordinates, and infinity is its only point over $[0:0:1]$. At infinity the second target coordinate in the chart with third homogeneous coordinate one is $s/u$ for $t=0$. Thus $z=0$ is the only branch and has order one.

All $f_t$ are conformal harmonic. The derivative $X=\partial_t f_t|_{t=0}$ is therefore a smooth Jacobi field, with affine expression $X(z)=(2,3z)$. It is nonzero at $0$, whereas $df_0(W)(0)=0$ for every smooth infinitesimal reparametrisation $W$. Off $0$, $X=df_0(V)$ for the real conformal vector field with complex velocity $V(z)=1/z$. This field is smooth at infinity, where its velocity in $w=1/z$ is $-w^3$.

Let $h$ be any smooth symmetric target tensor. The derivative of the Dirichlet energy in the metric direction $h$ is the integral of the density
	\begin{equation*}
	e_h(f)=\tfrac12|df|^2_{\gamma,h}\mathrm d\operatorname{vol}_\gamma.
	\end{equation*}
Here $|df|^2_{\gamma,h}$ denotes the contraction of $f^*h$ with $\gamma^{-1}$, which need not be nonnegative for a general metric variation. On the punctured sphere, conformal covariance under the local flow of $V$ gives
	\begin{equation*}
	\left.\frac{d}{dt}\right|_0 e_h(f_t)= \mathcal L_V e_h(f_0)=d\big(\iota_V e_h(f_0)\big).
	\end{equation*}
In a smooth coordinate at the cusp, $e_h(f_0)=O(|z|^2)\,dx\,dy$. The boundary integral on $|z|=r$ is $O(r^2)$ because $|V|=O(r^{-1})$. The differentiated density on the left extends smoothly over the cusp. Stokes' theorem and $r\downarrow0$ give zero for the mixed derivative of energy in $X$ and $h$, hence $\langle D_gF[h],X\rangle=0$ for every $h$. The sphere has no Teichm\"uller directions. Thus the meromorphic tangential directions must be retained in the presence of branching; compare \cite[Lemma~5.2.2]{Moore}. In Proposition \ref{prop:exclude-branch} we account for them through their principal parts in \eqref{eqn_tangential-dimension}.
\end{example}

\Needspace{9\baselineskip}
\begin{lemma}[Genericity in a conformal class]\label{lem_smooth-metrics}
Let $M$ be a closed smooth manifold of dimension $n\ge4$ and let $g_\ast$ be a smooth metric on $M$.

Then there is a comeagre set $\mathcal G_{\rm reg}\subset\mathcal C(g_\ast)$ for which every closed prime conformal harmonic map, including those with nonorientable domains, has the following properties.
\begin{itemize}
\item It is an immersion.
\item It is nondegenerate modulo reparametrisation.
\item It is strongly self-transverse.
\end{itemize}
\end{lemma}

\begin{proof}
By Proposition \ref{prop:exclude-branch} it suffices to treat prime immersions. We use normal graphs to work modulo reparametrisation. Scalar conformal variations on isolated sheets fill the cokernel of the normal Jacobi operator. Once this operator is invertible, they also give the normal velocities needed for self-transversality.

\begin{enumerate}
\item \emph{Write the equation in a normal graph.}
Fix a smooth factor $\rho_0$ and a prime minimal immersion $f:S\to(M,g)$ for $g=g_{\rho_0}$. We use its real normal bundle $N_f$. We write any nearby smooth immersion as a $g$-normal graph $f_V$ after reparametrising. The normal exponential map is a local diffeomorphism near each point of the zero section. We apply its inverse near the original source point on each sheet. These local inverses agree by uniqueness and give a change of source points $C^1$-close to the identity, hence a diffeomorphism of $S$.

We write $\mathcal H(V,\rho)$ for the mean-curvature vector of $f_V$ in $g_\rho$ and identify it with a section of $N_f$ by parallel transport and projection. The identification of the normal fibres is invertible near $(0,\rho_0)$. We take $V\in H^s(S;N_f)$ with $s>12$ and $\rho\in C^k(M)$ with $k>s+12$. In a graph chart the equation uses at most two spatial derivatives of $V$ and one of $g_\rho$. Smoothness of $\rho\mapsto g_\rho$ and the Sobolev product and composition estimates in Proposition \ref{prop:exclude-branch} give a $C^8$ map into $H^{s-2}(S;N_f)$. Its derivative in $V$ at $(0,\rho_0)$ is the normal Jacobi operator $J_f$, self-adjoint and elliptic of index zero.

\item \label{step:generic-normal-metric}\emph{Fill the Jacobi cokernel within the conformal class.}
Let $U\subset S$ be the points whose images have a unique preimage. By Lemma \ref{lem_prime-image-area} and its proof, $U$ is open and has full measure. For $g_t=g_{\rho_0+t\phi}$, the conformal mean-curvature formula on a two-dimensional immersion gives
	\begin{equation*}
	\begin{aligned}
		H_{g_t}(f)&=e^{-2t\phi\circ f}\bigl(H_g(f)-2t((\nabla_g\phi)\circ f)^\perp\bigr),\\
		D_\rho\mathcal H(0,\rho_0)[\phi]&=-2((\nabla_g\phi)\circ f)^\perp.
	\end{aligned}
	\end{equation*}
Here $H_g$ is the trace of the second fundamental form. Every compactly supported smooth normal field on $U$ is of the form $2((\nabla_g\phi)\circ f)^\perp$. We split the field by a partition of unity on isolated embedded patches and take $\phi(y,\nu)=\tfrac12\langle w(y),\nu\rangle_g$ for each piece $w$ in tubular coordinates, with a cutoff supported in the isolated target neighbourhood.

A functional annihilating the range of $J_f$ is represented by a smooth normal Jacobi field, by self-adjointness and elliptic regularity. If it also annihilates the $\rho$-derivatives, the freely prescribed normal derivatives of $\phi$ force it to vanish on $U$, hence everywhere. The range of $J_f$ is closed with finite codimension, so finitely many smooth functions $\phi$ span its cokernel under $D_\rho\mathcal H$. As in Claim \ref{clm:branch-submersion}, this gives a split surjection. The zero set of $\mathcal H$ is a local Banach manifold whose projection to $C^k(M)$ has the index of $J_f$, namely zero.

\item \emph{Exclude degeneracy among smooth factors.}
At a smooth zero, the kernel of the derivative of the projection to $\rho$ is the normal Jacobi space of $f_V$. Indeed, the fixed-factor graph variations identify with normal variations along $f_V$ modulo tangential fields. A nonzero Jacobi field makes the projection critical because its index is zero. For each domain type the smooth pairs $(\rho,f)$ lie in a second-countable space, so countably many such neighbourhoods suffice. Claim \ref{clm:branch-sard} shows that the factors admitting a degenerate prime immersion form a meagre subset of $C^\infty(M)$.

\item \emph{Identify the Jacobi fields for the two-variable energy.}
Let $(Y,\dot\sigma)$ be a Jacobi pair for the two-variable energy at a conformal minimal immersion $f:(S,\gamma)\to(M,g)$, with $f^*g=\lambda\gamma$ and $\lambda>0$. We choose a variation $(f_t,\gamma_t)$ representing the pair.

Linearised conformality (Claim \ref{clm:branch-kernel}, step \ref{step:linearised-conformality}) gives the trace-free equation in $\gamma$
	\begin{equation*}
	\left(\left.\frac{d}{dt}\right|_0f_t^*g-\lambda\dot\gamma\right)^0=0.
	\end{equation*}
Thus $\widehat\gamma_t=\lambda^{-1}f_t^*g$ and $\gamma_t$ have the same first-order conformal variation. The linearised tension for $(f_t,\widehat\gamma_t)$ is also zero, by conformal covariance of the tension and $\tau_\gamma(f)=0$. Writing $H_g$ for the trace of the second fundamental form, we have $\tau_{\widehat\gamma_t}(f_t)=\lambda H_g(f_t)$. Taking its normal derivative yields
	\begin{equation*}
	0=\left(\left.D_t\tau_{\widehat\gamma_t}(f_t)\right|_0\right)^\perp=\lambda J_f(Y^\perp).
	\end{equation*}
The tangential part of $Y$ reparametrises $f$ to first order. The normal Jacobi operator $J_f$ is invertible, so $Y^\perp=0$. Claim \ref{clm:branch-kernel} with no marks then leaves precisely the infinitesimal conformal automorphisms.
\end{enumerate}

\emph{Continuation and self-transversality.}
At a smooth prime immersion with $\ker J_f=0$, the implicit function theorem for $\mathcal H$ gives a unique continuation $f_{g_\rho}$ in the normal graph, up to reparametrisation. Nondegeneracy and an isolated embedded patch persist on a smaller neighbourhood of $\rho_0$. Along $\rho=\rho_0+t\phi$, write $V_\phi$ for the initial normal velocity. Differentiating $\mathcal H=0$ gives
	\begin{equation*}
	J_f V_\phi=2((\nabla_g\phi)\circ f)^\perp.
	\end{equation*}
We use these velocities to move the sheets independently at a multiple point.

\begin{enumerate}
\setcounter{enumi}{4}
\item \emph{Obtain independent velocities at a multiple point.}
On the closed surface $S$, ellipticity, self-adjointness and nondegeneracy give an isomorphism $J_f:H^2(S;N_f)\to L^2(S;N_f)$. Since $U$ is open and has full measure, $C^\infty_c(U;N_f)$ is dense in $L^2$. By the isolated-sheet metric variations in step \ref{step:generic-normal-metric}, every such section is $J_f V_\phi$ for a smooth $\phi$, so the velocities $V_\phi$ are dense in $H^2$.

For distinct $x_1,\ldots,x_l\in S$, evaluation from $H^2(S;N_f)$ to $\bigoplus_{i=1}^l (N_f)_{x_i}$ is continuous by the two-dimensional Sobolev embedding and surjective by smooth sections supported near the individual points. The evaluations of the $V_\phi$ form a dense linear subspace of this finite-dimensional target, hence fill it. This gives independent normal velocities even when all $f(x_i)$ coincide. The argument uses the real normal bundle and applies equally on a nonorientable $S$.

\item \emph{Apply parametric transversality.}
Let $S^{(l)}$ be the space of ordered $l$-tuples of distinct points of $S$, for $l\ge2$. We fix a background distance on $S$ and let $K_j\subset S^{(l)}$ consist of tuples with pairwise distances at least $1/j$. At each tuple in $K_j$ mapped to the diagonal $\Delta\subset M^l$ by $f^{\times l}$, we choose finitely many functions $\phi$ whose velocities span the normal values just described. Moving the $x_i$ supplies all tangential directions. The derivative of evaluation in the conformal-factor and point variables is therefore surjective at the tuple.

The coincidence set in $K_j$ is compact. Surjectivity is open, so finitely many such choices span a space $E\subset C^\infty(M)$ for which
	\begin{equation*}
	(\phi,\mathbf x)\longmapsto (f_{g_{\rho_0+\phi}})^{\times l}(\mathbf x)
	\end{equation*}
is a submersion near every coincidence in $\{0\}\times K_j$. On the compact remainder of $K_j$ the image stays away from $\Delta$ for all sufficiently small $\phi\in E$. The evaluation is therefore transverse to $\Delta$ on a product of neighbourhoods of $0$ and $K_j$ in $E$ and $S^{(l)}$. On this finite-dimensional family the metrics depend smoothly on the parameters and the target point. The graph equation and elliptic regularity give the differentiability required for parametric transversality. Equivalently, we can solve the graph equation in Sobolev spaces of arbitrarily high order, using elliptic invertibility and uniqueness to identify the continuations. Parametric transversality gives arbitrarily small $\phi\in E$ for which the slice evaluation is transverse to $\Delta$ throughout $K_j$. Smallness in the finite-dimensional space $E$ gives smallness in $C^\infty(M)$.

\item \emph{Pass to a comeagre set of factors.}
The argument applies at every smooth $\rho$ in the continuation neighbourhood. For fixed $l,j$, failure of transversality at a tuple in $K_j$ is relatively closed by compactness and $C^1$ continuity of the continuation. The conformal perturbations give it empty interior in the smooth factor topology.

Second countability of the space of smooth pairs $(\rho,f)$ gives a countable cover by continuation charts for each domain type. The $K_j$ exhaust $S^{(l)}$. The exceptional sets over all $l,j$, charts and closed surface types form a meagre subset of $C^\infty(M)$.
\end{enumerate}

We intersect the three comeagre sets of factors. The image of their intersection under $\rho\mapsto g_\rho$ is $\mathcal G_{\rm reg}$.
\end{proof}

\subsection{The area spectrum and generic density}

Following Irie, Marques and Neves \cite[Proposition~3.1]{IMN}, we make a conformal perturbation supported in a ball. If the realising surfaces avoid the ball, the full width identity expresses the width as a sum of areas in the initial metric. We arrange regularity at rational times within $\mathcal C(g_\ast)$. To control the entire path, Lemma \ref{lem_spectrum} keeps the limits of the resulting sums in that same metric's countable spectrum, using the uniform area and genus bounds.

\begin{lemma}[Countability and limits of area sums]\label{lem_spectrum}
Let $g\in\mathcal G_{\rm reg}$ and let $\mathcal A(g)$ be the set of finite sums of areas of closed branched minimal immersions in $(M,g)$.

Then $\mathcal A(g)$ has the following properties.
\begin{itemize}
\item It is countable.
\item For any fixed bounds on total area and total genus, the closure of the sums realised within those bounds on orientable domains lies in $\mathcal A(g)$. The prime quotients of the realising maps may be nonorientable.
\end{itemize}
\end{lemma}

\begin{proof}
We count prime areas first, then use the energy identity to take limits of sums with bounded area and genus.

\begin{claim}[Countability of prime areas]
Let $g\in\mathcal G_{\rm reg}$. Then there are at most countably many prime minimal immersions up to reparametrisation, allowing all closed domain types.
\end{claim}

\begin{proof}
We fix a smooth closed domain, give its smooth immersions the $C^\infty$ topology, and take the quotient by smooth reparametrisations. The immersion space is second countable, and the quotient is second countable because the quotient map is open.

At a prime minimal immersion the normal Jacobi operator is invertible by Lemma \ref{lem_smooth-metrics}. In a $C^{2,\alpha}$ normal slice, $0<\alpha<1$, the implicit function theorem for the mean-curvature equation then gives local uniqueness at the fixed metric. We can reparametrise any sufficiently $C^\infty$-close immersion to lie in that slice, so the prime minimal immersions form a discrete subset of the smooth quotient. They are countable there, and there are only countably many closed domain types.
\end{proof}

By Lemma \ref{lem_prime-image-area}, the areas of branched covers are integer multiples of prime areas. Finite sums from this countable set give a countable $\mathcal A(g)$.

For limits we work on the original orientable domains, where the genus bound is available even when a prime quotient is nonorientable.

\begin{claim}[Compactness of bounded area sums]\label{clm:bounded-area-limits}
Let $g$ be a fixed smooth ambient metric and let a sequence of area sums of closed branched minimal immersions from orientable domains converge. Suppose their total area and total genus are uniformly bounded. Then the limit is a finite sum of areas of closed branched minimal immersions in the same metric.
\end{claim}

\begin{proof}[Proof of Claim \ref{clm:bounded-area-limits}]
\leavevmode
\begin{enumerate}
\item \emph{Fix the component types.}
Monotonicity gives a uniform positive lower bound for the area of each nonconstant summand. The total area bound therefore bounds the number of summands, and the total genus bound restricts their genera to a finite list. Pass to a subsequence with a fixed number of summands of fixed orientable genera. The empty sum has limit zero.

\item \label{step:spectrum-energy-identity}\emph{Recover the limiting sum in the same metric.}
Remove three distinct points from each sphere and one from each torus to obtain stable marked domains of fixed type. The restricted maps still satisfy $E(u_j)=A_g(u_j)$. For sufficiently small $a$, the map on each shrunken test disk is harmonic with energy below the threshold of \cite[Theorem~3.1]{CM}, so it minimises energy with its own trace. Thus \eqref{eqn_appendix-initialtest} holds with zero drop for any fixed $q\in(0,1)$. We apply Theorem \ref{thm_appendix-energy} to each sequence of components and take a common subsequence.

The energy identity \eqref{eqn_appendix-identity} includes the spheres formed at points, in node collars and at the added punctures. All the limit maps are weakly conformal and harmonic. Summing their areas over the finitely many sequences gives the required limit in the same metric.

\end{enumerate}
\end{proof}

We apply Claim \ref{clm:bounded-area-limits} at $g$. Its limiting sum belongs to $\mathcal A(g)$, as required.
\end{proof}

\begin{proof}[Proof of Theorem \ref{th:density}]
We work first on a connected component with its prescribed class $\mathcal C(g_\ast)$. Fix a nonempty open ball $U\subset M$ and let $\mathcal O_U\subset\mathcal C(g_\ast)$ consist of metrics admitting a nondegenerate prime minimal immersion meeting $U$.

\emph{Openness.}
The implicit function theorem in the normal graph of Lemma \ref{lem_smooth-metrics} continues such an immersion to nearby metrics. Nondegeneracy, a somewhere-injective patch and intersection with $U$ persist, also for a nonorientable domain. Thus $\mathcal O_U$ is relatively open.

\emph{Density.}
Let $\pi:N\to M$ be the identity in the orientable case and the orientation double cover otherwise, and choose an orientation on $N$. Write $B_{k,P}(g)=b_{k,P}(\pi^*g)$. Proposition \ref{prop:width-bounds} gives continuity in $g$.

Suppose a nonempty relatively open set $\mathcal V\subset\mathcal C(g_\ast)$ is disjoint from $\mathcal O_U$. We construct a path in $\mathcal V$ along which one width increases and show that avoidance of $U$ forces that width to be constant.

\begin{claim}[A conformal path with distinct endpoint widths]\label{clm:width-path}
Let $\mathcal V\subset\mathcal C(g_\ast)$ be nonempty, relatively open and disjoint from $\mathcal O_U$.

Then $\mathcal V$ contains a path $g_t=e^{t\phi}g_0$, $0\leq t\leq1$, with $\phi\in C_c^\infty(U)$ and $g_q\in\mathcal G_{\rm reg}$ at every rational time. For some fixed $k,P$ we have $B_{k,P}(g_1)>B_{k,P}(g_0)$.
\end{claim}

\begin{proof}[Proof of Claim \ref{clm:width-path}]
\leavevmode
\begin{enumerate}
\item \emph{Choose a perturbation that stays in the open set.}
Write $\widetilde{\mathcal V}$ for the open set of factors of metrics in $\mathcal V$. Choose $\rho_\ast\in\widetilde{\mathcal V}$ and a convex neighbourhood $W$ of zero in $C^\infty(M)$ with $\rho_\ast+W+W\subset\widetilde{\mathcal V}$. Choose nonzero $\phi\in C_c^\infty(U)$ with $\phi\ge0$ and $\phi/2\in W$. For each $\rho_0\in\rho_\ast+W$ the path $\rho_0+t\phi/2$ stays in $\widetilde{\mathcal V}$.

\item \emph{Arrange regularity at the rational times.}
For every rational $q\in[0,1]$, translation by $q\phi/2$ is a homeomorphism of $C^\infty(M)$. The inverse image of the comeagre set of regular factors is therefore comeagre. By Baire's theorem we choose $\rho_0\in\rho_\ast+W$ in the intersection of these inverse images over all rational times, including zero. With $g_0=g_{\rho_0}$ this gives $g_q\in\mathcal G_{\rm reg}$ along the path $g_t=g_{\rho_0+t\phi/2}=e^{t\phi}g_0$ in $\mathcal V$.

\item \emph{Fix a width that increases.}
Since $\pi^*g_1=e^{\phi\circ\pi}\pi^*g_0$ and $\phi\circ\pi$ is positive somewhere, Proposition \ref{prop:bump}, step \ref{step:bump-gap}, gives $k,P$ such that $B_{k,P}(g_1)>B_{k,P}(g_0)$. We fix this pair for the entire path. We use genericity only for the metrics $g_q$ on $M$.
\end{enumerate}
\end{proof}

\begin{claim}[Realisation in one metric]\label{clm:rational-area-sums}
Let $g_t$ and the pair $k,P$ be as in Claim \ref{clm:width-path}. Then at every rational time $q$ the width $B_{k,P}(g_q)$ is a sum of areas in $(M,g_0)$ realised on orientable domains. Their total genus is at most $G_P$, and the sums are bounded uniformly in $q$.
\end{claim}

\begin{proof}[Proof of Claim \ref{clm:rational-area-sums}]
\leavevmode
\begin{enumerate}
\item \emph{Project the realisation and use genericity downstairs.}
For rational $q$, we realise $b_{k,P}(\pi^*g_q)$ on $N$ by the maps $w_{q,l}:\Sigma_{q,l}\to N$ of Theorem \ref{th:real}. The projection $\pi$ is a local isometry, so $\bar w_{q,l}=\pi\circ w_{q,l}$ is a branched minimal immersion in $(M,g_q)$ with the same domain and parametrised area. We factor $\bar w_{q,l}$ through a prime map by Lemma \ref{lem_prime-image-area}. Its prime quotient may be nonorientable. Lemma \ref{lem_smooth-metrics}, applied to $g_q$ on $M$, gives a nondegenerate prime immersion in either case.

If the prime image met $U$, then $g_q$ would belong to $\mathcal O_U$. Hence $\bar w_{q,l}$ avoids $U$, since it has the same image as its prime factor.

\item \label{step:width-sums-fixed-metric}\emph{Measure the full width in the initial metric.}
Since $\operatorname{supp}\phi\subset U$, the metrics $g_q$ and $g_0$ agree on a neighbourhood of each image. The maps $\bar w_{q,l}$ on the original orientable domains are thus branched minimal immersions also for $g_0$. The full width identity \eqref{eqn_identity} gives
	\begin{equation*}
	\begin{aligned}
		B_{k,P}(g_q)&=\sum_l\operatorname{Area}_{\pi^*g_q}(w_{q,l})=\sum_l\operatorname{Area}_{g_0}(\bar w_{q,l}),\\
		\sum_l\operatorname{genus}(\Sigma_{q,l})&\leq G_P.
	\end{aligned}
	\end{equation*}
These sums retain the covering multiplicities. Their areas are bounded uniformly by continuity along the compact metric path.
\end{enumerate}
\end{proof}

\begin{claim}[The width stays in one countable spectrum]\label{clm:path-area-spectrum}
Let $g_t$ and $k,P$ be as in Claim \ref{clm:width-path}, and let $t\in[0,1]$. Then $B_{k,P}(g_t)\in\mathcal A(g_0)$.
\end{claim}

\begin{proof}[Proof of Claim \ref{clm:path-area-spectrum}]
For fixed $t$ we take rationals $q_j\to t$. Claim \ref{clm:rational-area-sums}, step \ref{step:width-sums-fixed-metric}, realises the values $B_{k,P}(g_{q_j})$ in the single metric $g_0$ on orientable domains with uniformly bounded total area and total genus at most $G_P$. Proposition \ref{prop:width-bounds} gives convergence of these sums, so the energy identity in Claim \ref{clm:bounded-area-limits}, step \ref{step:spectrum-energy-identity}, gives
	\begin{equation*}
	B_{k,P}(g_t)=\lim_{j\to\infty} B_{k,P}(g_{q_j})\in\mathcal A(g_0).
	\end{equation*}
This supplies the area sum at an irrational time using only the rational-time realisations.
\end{proof}

Claim \ref{clm:width-path} gives $g_0\in\mathcal G_{\rm reg}$, so Lemma \ref{lem_spectrum} makes $\mathcal A(g_0)$ countable. By Claim \ref{clm:path-area-spectrum}, this set contains the image of the continuous width along the entire path. The image is an interval, and a countable interval is a point. This contradicts the strict endpoint increase in Claim \ref{clm:width-path}. Thus $\mathcal O_U$ is dense in $\mathcal C(g_\ast)$.

\emph{Density and intersections.}
We intersect $\mathcal G_{\rm reg}$ with the relatively open dense sets $\mathcal O_U$ for a countable basis of balls. For every metric in this comeagre subset of $\mathcal C(g_\ast)$ the prime images have dense union. If only finitely many met some open ball, their union would be compact and have zero $n$-dimensional volume. A smaller open ball would miss all of them, contradicting density. Every nonempty open set therefore meets infinitely many distinct prime images.

Strong self-transversality determines the intersections of these prime immersions.
\begin{itemize}
\item For $n\ge5$, the locus of ordered double points off the diagonal has expected dimension $4-n<0$. It is empty and the compact immersion is an embedding.
\item For $n=4$, the same locus is discrete. Local injectivity and compactness keep it away from the diagonal, so it is finite. Evaluation at three distinct source points is transverse to the diagonal of $M^3$ by Lemma \ref{lem_smooth-metrics}. The inverse image has expected dimension $6-2n<0$ and is empty. Thus all self-intersections are transverse double points.
\end{itemize}

Finally, $M$ has finitely many connected components. The factor space $C^\infty(M)$ is the product of the smooth factor spaces of the restrictions of $g_\ast$ to these components. The coordinate projections are open and onto, so the preimage of each component's comeagre set is comeagre. Their intersection gives the conclusion on all components.
\end{proof}

\appendix
\section{Energy identity on punctured surfaces}\label{app:energy}

The disk tests control local convergence. To recover the full energy, we must also account for point concentrations, the middle of each pinching collar and the part of each marked cusp that escapes the limiting compact sets. The same estimate applies after rescaling a disk or translating a conformal cylinder. We use the bubble-tree argument of Colding and Minicozzi \cite[Appendix~B.6]{CM} and Zhou's analysis of degenerating domains \cite[\S~5.2.3]{ZhouGenus}.

Fix a closed Riemannian target $(M,g)$ and an isometric embedding in $\mathbb{R}^N$. We write $E(v;U)=\tfrac12\int_U|dv|^2$ and use the replacement drop $D_B$ of Section \ref{sec:replace}. For a conformal coordinate disk $B=\phi(\overline{\mathbb{D}})$, the disk $tB$ means $\phi(t\overline{\mathbb{D}})$. All disk collections below are finite and have disjoint closed disks.

\begin{theorem}[Energy identity]\label{thm_appendix-energy}
Let $S_j$ be closed connected Riemann surfaces of fixed genus $h$ with sets $P_j$ of $m$ distinct labelled points, where $2h-2+m>0$. Let $v_j:S_j\setminus P_j\to M$ be $C^0\cap W^{1,2}$ maps, with Sobolev norms measured using the complete finite-area hyperbolic metrics in the punctured conformal classes. Assume the following.
\begin{itemize}
\item $\sup_j E(v_j)<\infty$ and $E(v_j)-A_g(v_j)\to0$.
\item For some $a>0$ and $0<q<1$,
	\begin{equation}\label{eqn_appendix-initialtest}
	\sup_{\mathcal B}\sum_{B\in\mathcal B}D_{qB}(v_j)\longrightarrow0,
	\end{equation}
where $\mathcal B$ ranges over conformal disk collections compactly contained in $S_j\setminus P_j$ with $2E(v_j;\cup\mathcal B)<a$.
\end{itemize}

\Needspace{12\baselineskip}
Then, after passing to a subsequence, the marked conformal domains have a nodal limit. There are weakly conformal harmonic maps on its normalisation components filled at the nodes and marks, and finitely many nonconstant weakly conformal harmonic spheres. We write $w_l$ for all of these maps. They have the following properties.
\begin{itemize}
\item \textnormal{Energy identity.} The energies satisfy
	\begin{equation}\label{eqn_appendix-identity}
	\lim_{j\to\infty}E(v_j)=\sum_l E(w_l).
	\end{equation}
Constant components contribute zero.
\item \textnormal{Convergence on the components and bubbles.} The maps converge strongly in $W^{1,2}$ on compact subsets of their charts away from the special points. We can exhaust the distinct limiting maps by compact subsets represented on pairwise disjoint parts of the approximating surfaces.
\end{itemize}
\end{theorem}

\subsection{Replacement on a larger concentric disk}

The hypothesis gives control at the fixed shrink factor $q$. The cylinder estimate below tests a prescribed fraction of a round disk, so we first transfer the drop bound to any fixed shrink $t$. The error term in Lemma \ref{lem_appendix-radius} is relative to the energy of the parent disk. This allows us to sum over disjoint disks using a single total energy budget, regardless of the size of the collection.

\begin{lemma}[Changing the disk radius]\label{lem_appendix-radius}
Let $(M,g)$ be the closed target.

Then there is $\e_*>0$, depending only on $M$, with the following property.

For every fixed $q,t\in(0,1)$ and $\eta>0$, there is $C=C(M,q,t,\eta)$ such that every $u\in C^0\cap W^{1,2}(B;M)$ of energy at most $\e_*$ on a round disk $B$ satisfies
	\begin{equation}\label{eqn_appendix-radius}
	D_{tB}(u)\leq \eta E(u;B)+C\sup_{D\Subset B}D_{qD}(u).
	\end{equation}
Here $D$ ranges over round disks and all shrinks are concentric in the given coordinate.
\end{lemma}

\begin{proof}
\leavevmode
\begin{enumerate}
\item \emph{Approximate by local harmonic replacements.}
We choose $\e_*$ below the small-energy interior regularity threshold \cite{SU} and with $2\e_*\leq\e_0$ for the replacement threshold in Section \ref{sec:replace}. Since $\mathcal{E}=2E$, small-energy replacements are unique and energy convexity applies \cite[Theorem~3.1 and Corollary~3.4]{CM}. By conformal invariance we take $B=\mathbb{D}$. If \eqref{eqn_appendix-radius} fails for fixed $q,t,\eta$, take $C=i$ to obtain maps $u_i$ of energy $0<e_i=E(u_i;\mathbb{D})\leq\e_*$ with
	\begin{equation}\label{eqn_appendix-fail}
	D_{t\mathbb{D}}(u_i)>\eta e_i,\qquad \sup_{D\Subset\mathbb{D}}D_{qD}(u_i)/e_i\longrightarrow0.
	\end{equation}
The second bound follows from $D_{t\mathbb{D}}(u_i)\leq e_i$. We pass to a subsequence with $e_i\to e$.

For each fixed $D\Subset\mathbb{D}$ the replacement $h_{i,D}=H_{qD}u_i$ has energy at most $e_i$ on $qD$ and the same trace there as $u_i$. Energy convexity \cite[Theorem~3.1]{CM} and the zero-trace Poincar\'e inequality give
	\begin{equation}\label{eqn_appendix-close}
	\|h_{i,D}-u_i\|_{W^{1,2}(qD)}^2\leq C_D D_{qD}(u_i)=o(e_i).
	\end{equation}
Small-energy regularity gives $\sup_K|dh_{i,D}|\leq C_{K,D}\sqrt{e_i}$ on each $K\Subset qD$ \cite{SU}. Such interior disks cover $\mathbb{D}$.

\item \emph{Positive limiting energy.}
If $e>0$, diagonal extraction using interior regularity and \eqref{eqn_appendix-close} gives strong $W^{1,2}_{\rm loc}$ convergence of $u_i$ to a harmonic map $u$. In particular, we have strong convergence on a neighbourhood of $t\overline{\mathbb{D}}$ and convergence of the traces on $\partial(t\mathbb{D})$.

The minimisers on $t\mathbb{D}$ are bounded in $W^{1,2}$. By Rellich compactness a weak limit is $M$-valued and has trace $u$ on $\partial(t\mathbb{D})$. The harmonic map $u$ has energy at most $\e_*$ and minimises with that trace by \cite[Theorem~3.1]{CM}. Lower semicontinuity gives
	\begin{equation*}
	E(u;t\mathbb{D})\leq\liminf_i E(H_{t\mathbb{D}}u_i;t\mathbb{D}),\qquad E(u_i;t\mathbb{D})\longrightarrow E(u;t\mathbb{D}).
	\end{equation*}
Thus $D_{t\mathbb{D}}(u_i)\to0$, contradicting \eqref{eqn_appendix-fail}.

\item \emph{Vanishing limiting energy.}
If $e=0$, we divide by $\sqrt{e_i}$ to retain the scale of the drop. Let $m_i$ be the Euclidean mean of $u_i$ on $\mathbb{D}$ and put $U_i=(u_i-m_i)/\sqrt{e_i}$. These maps are bounded in $W^{1,2}(\mathbb{D};\mathbb{R}^N)$ by Poincar\'e. On $qD$ set $H_{i,D}=(h_{i,D}-m_i)/\sqrt{e_i}$. By \eqref{eqn_appendix-close}, $\|H_{i,D}-U_i\|_{W^{1,2}(qD)}\to0$. Their gradients are locally bounded, and in the Euclidean embedding their equations are
	\begin{equation*}
	\Delta H_{i,D}=\sqrt{e_i}\mathrm{II}_{h_{i,D}}(\nabla H_{i,D},\nabla H_{i,D}),
	\end{equation*}
with the convention $\Delta h=\mathrm{II}_h(\nabla h,\nabla h)$. The right-hand sides tend locally uniformly to zero. Interior elliptic estimates and the local $L^2$ bounds give $C^1$ compactness on smaller disks. After a diagonal subsequence, $U_i$ converges strongly in $W^{1,2}_{\rm loc}$ to a Euclidean harmonic map $U$.

We normalise the replacement on $t\mathbb{D}$ by the same $m_i,\sqrt{e_i}$. Its gradient is bounded in $L^2$ and its difference from $U_i$ has zero trace. The normalised replacements are thus bounded in $W^{1,2}(t\mathbb{D})$ and their weak limit has the trace of $U$. The Euclidean Dirichlet principle and lower semicontinuity give
	\begin{equation*}
	\limsup_i D_{t\mathbb{D}}(u_i)/e_i\leq E(U;t\mathbb{D})-E(U;t\mathbb{D})=0,
	\end{equation*}
which again contradicts \eqref{eqn_appendix-fail}.
\end{enumerate}
\end{proof}

\begin{corollary}[Collections of disks]\label{cor:appendix-disks}
Let $v_j$ satisfy the hypotheses of Theorem \ref{thm_appendix-energy}, let $0<\kappa<\min\{a/2,\e_*\}$, and let $t\in(0,1)$.

Then there are $\omega_j(t)\to0$ such that every conformal disk collection $\mathcal B$ with $E(v_j;\cup\mathcal B)\leq\kappa$ satisfies
	\begin{equation}\label{eqn_appendix-collections}
	\int |dv_j-dH_{t\mathcal B}v_j|^2\leq4\sum_{B\in\mathcal B}D_{tB}(v_j)\leq\omega_j(t).
	\end{equation}
The same bounds hold in any conformally embedded subdomain by composition of the disk charts.
\end{corollary}

\begin{proof}
We apply Lemma \ref{lem_appendix-radius} in each unit disk coordinate and choose one subdisk approximating the supremum in each parent disk. The selected subdisks are disjoint and their total energy is at most $\kappa$, so they form one admissible collection for \eqref{eqn_appendix-initialtest}. The estimate \eqref{eqn_appendix-initialtest} bounds their summed $q$-drops by an error tending to zero uniformly over the parent collections.

We let the approximation errors tend to zero. The limsup of the supremum of $\sum_B D_{tB}(v_j)$ is at most $\eta\kappa$ for every $\eta>0$. Letting $\eta\downarrow0$ gives convergence to zero, and energy convexity on each $tB$ gives the gradient bound in \eqref{eqn_appendix-collections}.
\end{proof}

\subsection{Energy on a long conformal cylinder}

A long cylinder can carry positive total energy while the energy on every window of fixed length tends to zero. To rule out this loss we compare the axial and angular energies. Small replacement error forces the angular part to be small by the cylinder estimate of Colding and Minicozzi. The vanishing energy--area excess forces the two parts to balance. The cylinder estimate requires a relative replacement error, which we obtain on a subcylinder carrying a fixed positive amount of energy.

Write $Z_I=I\times(\mathbb{R}/2\pi\mathbb{Z})$ in flat coordinates $(s,\theta)$. The exponential coordinate identifies $Z_{(a,b)}$ with the annulus $e^a<|z|<e^b$. Energy, area and the disk tests are conformally invariant. Thus the Euclidean disks in \cite[Definition~B.18]{CM} can be tested using Corollary \ref{cor:appendix-disks}.

\begin{lemma}[Vanishing energy on a neck]\label{lem_appendix-neck}
Let $Z_{I_j}$ be conformally embedded cylinders in the domains of Theorem \ref{thm_appendix-energy}, with $|I_j|\to\infty$. Write $v_j$ also for the pulled-back maps.

Then there is a constant $c_0>0$ such that $E(v_j;Z_{I_j})\to0$ under either of the following hypotheses.
\begin{itemize}
\item For every fixed $L>0$ the energy tends to zero uniformly over windows of length $L$,
	\begin{equation}\label{eqn_appendix-windows}
	\sup_{J\subset I_j,\ |J|=L}E(v_j;Z_J)\longrightarrow0.
	\end{equation}
\item The two end strips of every fixed length have vanishing energy, and the total energy satisfies
	\begin{equation*}
	\limsup_j E(v_j;Z_{I_j})<c_0.
	\end{equation*}
\end{itemize}
\end{lemma}

\begin{proof}
We fix $\kappa$ as in Corollary \ref{cor:appendix-disks} and $0<\delta<1/14$, and use the constants $ l,\e_2$ from \cite[Proposition~B.1]{CM}. Let $\nu>0$ be the constant in \cite[Proposition~B.19]{CM} for this $\delta$.

\begin{enumerate}
\item \emph{Choose a cylinder with positive limiting energy.}
In the first case, suppose along a subsequence that $E(v_j;Z_{I_j})\geq d>0$. Choose $0<c<\min\{d,\kappa,\e_2\}$. By continuity of the energy integral in the upper endpoint there is an interval $J_j\subset I_j$ with $E(v_j;Z_{J_j})=c$. Its length tends to infinity by \eqref{eqn_appendix-windows}.

In the second case we take $0<c_0<\min\{\kappa,\e_2\}$. If the energy fails to vanish, we pass to a subsequence with $E(v_j;Z_{I_j})\to c\in(0,c_0)$ and put $J_j=I_j$.

In either case we trim less than $ l$ from one end to obtain a cylinder $C_j$ of length $(m_j+6) l$ with $m_j$ a positive integer. The trimmed strip and the two end strips of $C_j$ of length $3 l$ have energy $o(1)$, by \eqref{eqn_appendix-windows} in the first case and the end-strip hypothesis in the second. In particular $E(v_j;C_j)\to c>0$ and is eventually less than $\min\{\kappa,\e_2\}$.

\item \emph{Obtain the relative disk test.}
Take any finite disjoint collection of closed round disks $B_i$ in the annulus representing $C_j$. Let $h_i$ be the energy minimiser on $\tfrac18 B_i$ with the trace of $v_j$. The concentric disks $\tfrac12 B_i$ lie compactly in the annulus even when a parent disk touches an end. Their total energy is at most $E(v_j;C_j)<\kappa$, and their $\tfrac14$-shrinks are exactly $\tfrac18 B_i$. Corollary \ref{cor:appendix-disks} bounds their summed gradient error by $\omega_j(1/4)$. Since the cylinder energy tends to $c>0$, for all large $j$,
	\begin{equation*}
	\sum_i\int_{\tfrac18 B_i}|\nabla v_j-\nabla h_i|^2\leq \omega_j(1/4)\leq 2\nu^2 E(v_j;C_j)=\nu^2\int_{C_j}|\nabla v_j|^2.
	\end{equation*}
The bound is uniform over the collections and is exactly $\nu$-almost-harmonicity in \cite[Definition~B.18]{CM}.

\item \emph{Compare angular energy with almost conformality.}
We translate $C_j$ to $[-(m_j+3) l,3 l]\times S^1$. \cite[Proposition~B.19]{CM} bounds the angular energy after removing the two end strips. Restoring them and the trimmed strip costs $o(1)$, so
	\begin{equation}\label{eqn_appendix-angular}
	\int_{Z_{J_j}}|\partial_\theta v_j|^2\leq7\delta\int_{Z_{J_j}}|\nabla v_j|^2+o(1)=14\delta c+o(1).
	\end{equation}
The area density is $|\partial_s v_j\wedge\partial_\theta v_j|$, giving
	\begin{equation*}
	\tfrac12\int_{Z_{J_j}}(|\partial_s v_j|-|\partial_\theta v_j|)^2\leq E(v_j;Z_{J_j})-A_g(v_j;Z_{J_j})\leq E(v_j)-A_g(v_j)\longrightarrow0.
	\end{equation*}
Cauchy--Schwarz and the bounded total energy show that the integrals of $|\partial_s v_j|^2$ and $|\partial_\theta v_j|^2$ differ by $o(1)$. Their sum tends to $2c$, so the angular integral tends to $c$. This contradicts \eqref{eqn_appendix-angular} since $14\delta<1$.
\end{enumerate}
\end{proof}

\subsection{Extraction on the normalisation and the ends}

On the normalisation we rescale about point concentrations. On the parts of collars and cusps that escape the normalisation, we translate fixed-length windows to locate concentrations. Lemma \ref{lem_appendix-neck} accounts for the regions between the resulting limits.

\begin{proof}[Proof of Theorem \ref{thm_appendix-energy}]
We pass to a subsequence on which $E(v_j)$ converges. Marked Deligne--Mumford compactness gives a nodal limit. After reparametrisation the hyperbolic metrics converge smoothly on compact subsets of its normalisation away from the nodes and marks. Each pinched geodesic lies in an embedded conformal cylinder of length tending to infinity, whose ends exhaust the corresponding ends of the normalisation \cite[\S~5.1]{ZhouGenus}. Each labelled mark gives a separate punctured-disk end. We take the identifications near these marks so that the complex structures converge smoothly across the filled marked points, as in \cite[\S~4.5, Remark~4.1 and Theorem~4.2]{BEHWZ}.

On compact subsets of the punctured normalisation the injectivity radius is bounded below, so we can choose smoothly converging conformal charts, for example centred Poincar\'e disks. On rescaled disks and translated cylinders we use flat conformal coordinates. Corollary \ref{cor:appendix-disks} applies in all these charts.

\begin{claim}[Compactness away from point concentrations]\label{clm:app-local}
Let $\kappa$ be as in Corollary \ref{cor:appendix-disks}, let $0<b_0<\kappa$, and let the conformal charts exhaust a punctured normalisation component, a rescaled plane or a translated cylinder.

Then a subsequence has limiting energy measure
	\begin{equation*}
	\mu=\tfrac12|dw|^2\,d A+\sum_{x\in\mathcal P}m_x\delta_x,
	\end{equation*}
where $\mathcal P$ is finite and $m_x\geq b_0$. Away from $\mathcal P$ the maps converge strongly in $W^{1,2}_{\rm loc}$ to $w$. The limit is weakly conformal and harmonic and extends across the points of $\mathcal P$ and the punctures of the domain.
\end{claim}

\begin{proof}[Proof of Claim \ref{clm:app-local}]
\leavevmode
\begin{enumerate}
\item \emph{Locate the concentration points.}
We pass to a local weak limit $\mu$ of the energy measures. There are only finitely many atoms of mass at least $b_0$ by the total energy bound. At every other point we choose a continuity disk of $\mu$-mass below $\kappa$. The corresponding disks eventually satisfy the energy budget of \eqref{eqn_appendix-collections}.

\item \emph{Obtain strong convergence off the atoms.}
On the shrunken disk, \eqref{eqn_appendix-collections} and the zero-trace Poincar\'e inequality give a vanishing $W^{1,2}$ difference between $v_j$ and its harmonic replacement. Interior regularity gives compactness of the replacements on a still smaller disk. We use diagonal extraction on these disks to obtain strong local convergence to a harmonic map away from the atoms and identify $\mu$ there, as in \cite[Lemma~B.15]{CM}.

\item \emph{Extend the conformal harmonic limit.}
The energy--area excess tends to zero on these disks because its density is nonnegative and its total integral tends to zero. Strong convergence gives weak conformality. We use finite-energy removability to extend across the atoms and the punctures, including the ends of the rescaled plane or cylinder \cite[Theorem~3.6]{SU}.
\end{enumerate}
\end{proof}

\begin{claim}[Energy at a concentration point]\label{clm:app-point}
Let $x$ be an atom of mass $m$ in Claim \ref{clm:app-local}.

Then after passing to a subsequence, rescaling about $x$ produces finitely many nonconstant weakly conformal harmonic spheres whose energies sum to $m$. The annuli separating successive rescalings have energy tending to zero.
\end{claim}

\begin{proof}[Proof of Claim \ref{clm:app-point}]
The rescaling of \cite[Appendix~B.6, Steps~2--4]{CM} separates the atom into a sphere map and smaller atoms. To iterate, we need a uniform decrease in the atom mass and an energy identity at each rescaling.

\begin{enumerate}
\item \emph{Choose a disk that captures most of the atom.}
In a chart centred at $x=0$, we diagonalise over pairs of continuity disks with radii tending to zero and ratio tending to infinity. This gives $\rho_j\downarrow0$ and $k_j\to\infty$ such that both $B_{\rho_j/k_j}(0)$ and $B_{2\rho_j}(0)$ carry energy tending to $m$. Fix $0<\xi<\min\{b_0/4,c_0/4\}$, with $c_0$ from Lemma \ref{lem_appendix-neck}.

Among disks centred in $\overline B_{\rho_j/2}(0)$ with energy at least $m-\xi$, we take a disk of least radius $r_j$ with centre $y_j$. Continuity of the energy integral in the centre and radius gives attainment and energy exactly $m-\xi$. The disk about $0$ gives $r_j\leq\rho_j/k_j$. The selected disk meets $B_{\rho_j/k_j}(0)$ because the annulus between the two continuity disks carries $o(1)$ energy. Thus $|y_j|\leq2\rho_j/k_j$.

\item \emph{Rescale and bound the new atom masses.}
The change of coordinates $z\mapsto y_j+r_jz$ preserves the conformal disk test. Claim \ref{clm:app-local} gives a sphere map $w$, possibly constant, and a limiting measure $\mu'$ on the rescaled plane. Testing on rescaled disks of radius less than one about any new atom, minimality of $r_j$ bounds its mass by $m-\xi$. The energy outside the selected disk and inside $B_{2\rho_j}(0)$ is at most $\xi+o(1)<b_0$. Hence every new atom lies in $\overline B_1(0)$.

\item \emph{Show that the separating annulus has vanishing energy.}
We choose $R_j\to\infty$ slowly so that $R_jr_j=o(\rho_j)$ and the energy in the rescaled $B_{R_j}(0)$ tends to $\mu'(\mathbb{C})$. By diagonalising over continuity radii and their multiples by $e^k$, $k\in\mathbb N$, we also ensure that the energy on every fixed logarithmic strip beyond $R_j$ tends to zero.

The annulus $B_{\rho_j/2}(y_j)\setminus\overline B_{R_jr_j}(y_j)$ has energy at most $\xi+o(1)$ and conformal length tending to infinity. Its inner end strips have vanishing energy by the choice of $R_j$. For large $j$ its outer end strips lie in $B_{2\rho_j}(0)\setminus B_{\rho_j/k_j}(0)$ by the bound on $|y_j|$ and likewise have vanishing energy. The second case of Lemma \ref{lem_appendix-neck} gives vanishing energy on this annulus. The outer disk carries energy tending to $m$, so we obtain
	\begin{equation*}
	m=\mu'(\mathbb{C})=E(w)+\sum_{x'}\mu'(\{x'\}),
	\end{equation*}
where $x'$ ranges over the new atoms.

\item \emph{Iterate at the new atoms.}
Each rescaling produces finitely many atoms and the mass drops by at least $\xi$ along each edge, even when $w$ is constant. Thus the rescaling tree has finite depth and finitely many vertices. Summing the identities gives precisely the sum of the energies of the nonconstant spheres.
\end{enumerate}
\end{proof}

\begin{claim}[Energy on a long cylinder]\label{clm:app-collar}
Let $Z_{I_j}$ be conformally embedded cylinders as in Lemma \ref{lem_appendix-neck}, of lengths tending to infinity. Suppose the two end strips of every fixed length have energy tending to zero.

Then after passing to a subsequence, the limiting energy of $Z_{I_j}$ is the sum of the energies of finitely many harmonic spheres, possibly an empty sum. The spheres arise from translated cylinder limits and from point concentrations on those limits. Between the extracted regions the energy tends to zero.
\end{claim}

\begin{proof}[Proof of Claim \ref{clm:app-collar}]
If \eqref{eqn_appendix-windows} holds, Lemma \ref{lem_appendix-neck} gives the empty sum. Otherwise we locate the windows on which energy persists and account for the intervals between them.

\begin{enumerate}
\item \emph{Translate a window of positive energy.}
On a subsequence, some interval of fixed length carries energy bounded below by a positive constant. Its centre $s_j$ recedes from both ends of $I_j$ by the end-strip hypothesis. We translate $s_j$ to zero. The translated cylinders exhaust $\mathbb{R}\times S^1$, and translation preserves the disk test. Claim \ref{clm:app-local} gives a harmonic map extending across both ends to a sphere, together with finitely many point masses. Strong convergence on a larger compact window would contradict the energy lower bound if the map were constant and there were no atoms. Claim \ref{clm:app-point} accounts for each atom.

\item \emph{Bound the number of translated limits.}
Each limit contains an atom or a nonconstant harmonic sphere. Its energy is therefore at least $\min\{b_0,e_{\rm sph}\}>0$. The energy gap $e_{\rm sph}$ follows from the small-energy gradient bound \cite{SU} on a finite coordinate cover of the round sphere. At sufficiently small energy the image lies in a strictly convex normal ball. Subharmonicity of squared distance from its centre then forces the map to be constant.

We select another centre sequence whenever a window of fixed length retains positive energy along a subsequence at distances tending to infinity from both ends and all the existing centres. A sufficiently large fixed window about each centre captures at least half the uniform energy lower bound in the limit. Any finite collection of these fixed windows is eventually disjoint. The total energy bound therefore forces the selection to stop after finitely many steps.

\item \emph{Account for the complementary cylinders.}
We choose windows about the selected centres with radii tending slowly to infinity. By diagonal exhaustion through levels of zero boundary mass their energies converge to the full masses of the translated limiting measures. The mutual distances of the windows and their distances from the ends can still tend to infinity.

On each complementary interval \eqref{eqn_appendix-windows} holds. A window violating it would either stay within bounded distance of an original end, contrary to the end-strip hypothesis, or have a centre receding from the ends and all the selected centres. The latter would allow another translated limit. Lemma \ref{lem_appendix-neck} now gives vanishing energy on each of the finitely many complementary cylinders.
\end{enumerate}
\end{proof}

\begin{enumerate}
\item \emph{Match the marked cusp coordinates.}
In a limiting holomorphic disk coordinate $z=x+iy$ centred at a mark, the pulled-back complex structures converge smoothly on the filled disk. Choose smooth compatible metrics $h_j$ for these structures converging to the Euclidean metric. For example, average the Euclidean metric with its pullback by the complex structure. Solve the $h_j$-harmonic Dirichlet problem with boundary values $x$. The solutions $f_j$ converge smoothly to $x$ on smaller disks by elliptic regularity. The one-form $*_{h_j}df_j$ is closed, so it has a primitive $g_j$ with $g_j(0)=0$. The coordinates $z_j=f_j-f_j(0)+ig_j$ are holomorphic for the varying structures. On a smaller fixed disk, $C^1$ convergence to $z$ gives injectivity and ensures that the images contain a common neighbourhood of zero. In particular, when $s=-\log|z|$ and $s_j=-\log|z_j|$, we have $s_j\to s$ uniformly on every fixed compact annulus. Thus a fixed strip in the $s_j$ coordinate lies in any slightly larger limiting strip for all large $j$.

\item \emph{Choose cuts far out on the normalisation.}
Let $\mu$ be the limiting energy measure given by Claim \ref{clm:app-local} on the punctured normalisation. At stage $p$ choose a cut on every end tending to infinity with $p$, beyond all its atoms and far enough out that the tail starting one conformal unit before the cut has $\mu$-mass less than $1/p$. Use continuity circles for the cut and for the boundaries of a compact strip that starts before the cut and extends more than $p$ units beyond it. At a marked end the corresponding $p$-unit strip in the approximating surface lies in this larger strip by the matched coordinates. At a node the matching follows from the conformal collar coordinates. For fixed $p$, measure convergence on the larger strip bounds the energy on each approximating $p$-unit strip by $2/p$ for all large $j$. The compact surfaces on the core side of the cuts have energies converging to the $\mu$-mass of the corresponding limiting cores. Indeed, their boundaries lie between arbitrarily close continuity circles about the chosen cuts, and the limiting boundaries have zero $\mu$-mass.

Choose $p=p(j)\to\infty$ slowly enough that these bounds hold on all ends, the core energies differ from their stage-$p$ limits by $o(1)$, and the cuts on opposite ends of each node collar are at conformal distance tending to infinity. Then the core energies tend to the total mass of $\mu$, and the strips of every fixed length immediately beyond the cuts have vanishing energy.

\item \emph{Truncate each marked cusp.}
Write $[a_j,\infty)\times S^1$ for the part of a marked cusp beyond its core cut in the $s_j$ coordinate. For this individual map, finite energy lets us choose $b_j>a_j+2j$ so that
	\begin{equation*}
	E(v_j;Z_{(b_j-j,\infty)})<1/j.
	\end{equation*}
The retained cylinder $[a_j,b_j]\times S^1$ has length tending to infinity, and every strip of fixed length at its far end has vanishing energy. The discarded tail $s_j>b_j$ also has energy tending to zero. Together with the bounds at the core cuts, this verifies both end-strip hypotheses of Claim \ref{clm:app-collar} on the retained cusp cylinders and the middles of the node collars.

\item \emph{Sum the energy and separate the limit charts.}
The cut cores, middle collars and retained cusp cylinders partition each surface up to boundary circles and the finitely many discarded tails. Claim \ref{clm:app-point} recovers the atoms on the cores, and Claim \ref{clm:app-collar} recovers the energy on every retained cylinder. Adding their identities gives \eqref{eqn_appendix-identity}.

Compact representatives of the limit maps can be taken inside their respective regions. In each rescaling, child chart compacts lie in shrinking disks omitted from parent compacts. Different translated windows are disjoint, and the core cuts eventually enclose every fixed compact set of the punctured normalisation. Since the extraction is finite, this gives the disjoint representatives in the theorem.
\end{enumerate}
\end{proof}

\end{document}